\documentclass[12pt]{amsart}
\usepackage{mathrsfs}
\usepackage{amsfonts}
\usepackage{amssymb}
\usepackage{array}
\usepackage{amsfonts, amscd, amsmath, mathrsfs, amssymb, amsthm, amsxtra, bbding, epsfig, graphicx, latexsym, url, mathbbol, bbold}
\usepackage[papersize={8.4in,11.2in},textwidth=16.6cm,textheight=22.5cm,centering]{geometry}
\usepackage{enumerate}
 \usepackage{caption} 
 \usepackage{enumitem}
 \usepackage{dsfont}
\usepackage{graphicx}
\usepackage{tikz}
\usepackage{float} 
\usepackage{graphicx}
\usepackage{bm}

\usepackage{xcolor}
\definecolor{cite}{rgb}{0.00,0.60,1.00}
\definecolor{url}{rgb}{1.00,0.10,0.80}
\definecolor{link}{rgb}{0.00,0.00,1.00}
\usepackage[colorlinks,linkcolor=link,urlcolor=url,citecolor=cite,pagebackref,breaklinks]{hyperref}

\hypersetup{
pdfstartpage=1,
pdfstartview=FitH}

\DeclareFontFamily{U}{mathx}{\hyphenchar\font45}
\DeclareFontShape{U}{mathx}{m}{n}{
      <5> <6> <7> <8> <9> <10>
      <10.95> <12> <14.4> <17.28> <20.74> <24.88>
      mathx10
      }{}
\DeclareSymbolFont{mathx}{U}{mathx}{m}{n}
\DeclareMathAccent{\widecheck}{\mathalpha}{mathx}{"71}

\numberwithin{equation}{section}

\allowdisplaybreaks

\newtheorem{theorem}{Theorem}[section]
\newtheorem{lemma}{Lemma}[section]

\newtheorem{definition}{Definition}[section]
\newtheorem{proposition}{Proposition}[section]

\newtheorem{corollary}{Corollary}[section]

\makeatletter
\newcounter{roem}
\renewcommand{\theroem}{\Roman{roem}}

\newcommand{\c@org@eq}{}
\let\c@org@eq\c@equation
\newcommand{\org@theeq}{}
\let\org@theeq\theequation

\newcommand{\setroem}{
\let\c@equation\c@roem
 \let\theequation\theroem}

\newcommand{\setarab}{
\let\c@equation\c@org@eq
\let\theequation\org@theeq}
\makeatother

\newtheorem*{claim*}{Claim}

\theoremstyle{theorem}

\newtheorem{remark}{Remark}[section]

\newcommand{\ud}{\mathrm{d}}

\newcommand{\Li}{\mathrm{Li}}

\newcommand{\LD}{L_\Delta}

\newcommand{\epsV}{e_V}
\newcommand{\one}{\mathbf{1}_{(0,1)}}

\DeclareMathOperator*{\Res}{Res}
\DeclareMathOperator{\Mod}{mod}

\renewcommand{\bmod}[1]{\,(\Mod{ #1})}

\newcommand{\bC}{\mathbf{C}}

\newcommand{\bN}{\mathbf{N}}

\newcommand{\bR}{\mathbf{R}}
\newcommand{\bZ}{\mathbf{Z}}
\newcommand{\bH}{\mathbf{H}}

\newcommand{\cC}{\mathcal{C}}

\newcommand{\cF}{\mathcal{F}}

\newcommand{\cM}{\mathcal{M}}

\newcommand{\fS}{\mathfrak{S}}

\def\le{\leqslant}
\def\leq{\leqslant}
\def\ge{\geqslant}
\def\geq{\geqslant}

\usepackage{graphicx}
\usepackage{tikz}

\newcommand{\n}{N}
\newcommand{\m}{M}

\newcommand{\dd}{\Delta}
\newcommand{\llll}{\mathfrak{L}}
\newcommand{\ind}{\mathbf{1}}

\DeclareMathOperator{\sgn}{sgn}

\begin{document}

\title{The fourth moment of character sums}

\begin{abstract}
We obtain an asymptotic formula for the fourth moment of character sums modulo $p$, with a power-saving error term when $p^{\delta}\le N\le p^{1-\delta}$ for any $0<\delta<1/2$. In particular, we show that
\[\frac{1}{p-1}\sum_{\chi\neq\chi_0}\Big\vert\sum_{n\le N}\chi(n)\Big\vert^4\sim\frac{12}{\pi^2}N^2\log\min\big\{N,\frac{p}{N}\big\}.\]
The main term describes the transition as $N$ crosses the square-root threshold $p^{1/2}$. This extends the range covered by earlier results of Ayyad--Cochrane--Zheng and Shi. Our approach begins with smoothed mixed fourth moments, and combines sums of Kloosterman sums from the spectral theory of automorphic forms with an explicit analysis of
the main-term coefficients through a sequence of integral transformations.
\end{abstract}

\author{Qixiang Shen}

\address{School of Mathematics and Statistics, Xi'an Jiaotong University, Xi'an 710049, China}

\email{qxshen@yeah.net}

\author{Ping Xi}

\address{School of Mathematics and Statistics, Xi'an Jiaotong University, Xi'an 710049, China}
\address{Institute of Pure Mathematics, Xi'an Jiaotong University, Xi'an 710049, China}

\email{pingxi.cn@gmail.com, ping.xi@xjtu.edu.cn}

\maketitle

\setcounter{tocdepth}{1}
\tableofcontents

\section{Introduction}

\subsection{Main results}

Let $p$ be a large prime and $N<p$ a positive integer. We consider the fourth moment of character sums
\begin{align}\label{eq:fS(N)}
\fS(N)=\frac{1}{p-1}\sum_{\chi\neq\chi_0} \Big|\sum_{n\le N} \chi(n)\Big|^4,
\end{align}
where $\chi $ runs over all non-trivial Dirichlet characters modulo $p$. The square-root cancellation philosophy suggests that $\fS(N)\ll N^{2+\varepsilon}$
for any $\varepsilon>0.$ This is in fact the case as shown by Ayyad, Cochrane and Zheng \cite{ACZ96}. More precisely, they proved that
\begin{align*}
\fS(N)\ll N^2\log^2p.
\end{align*}
See Lemma \ref{lm:upper bounds of character sums}  below for a general estimate. On the other hand, Montgomery and Vaughan \cite{MV79} proved for each $k\in\bZ^+$ that
\begin{align*}
\frac{1}{p-1}\sum_{\chi\neq\chi_0} \max_N\Big|\sum_{n\le N} \chi(n)\Big|^{2k}\ll p^k.
\end{align*}

From the orthogonality of Dirichlet characters, it follows that
\begin{align}\label{eq:SN n1n2 equiv n3n4}
\fS(N)=\fS_1(N)-\frac{[N]^4}{p-1},
\end{align}
where
\begin{align}\label{eq:S_1 N}
\fS_1(N)=\#\{(n_1,n_2,n_3,n_4)\in[1,N]^4: n_1n_2\equiv n_3n_4\bmod p\}.
\end{align}
Note that the congruence equation in (\ref{eq:S_1 N}) becomes a Diophantine equation $n_1n_2=n_3n_4$ if $\n\le\sqrt{p}$, in which case Ayyad, Cochrane and Zheng \cite{ACZ96} proved an asymptotic formula for $\fS_1(N),$ giving
\begin{align}\label{eq:zheng}
\fS(N)=\frac{12}{\pi^2}N^2\log N+\Big(C_{ACZ}-\frac{N^2}{p}\Big)N^2+O(N^{19/13}\log^{7/13}N).
\end{align}
Here
\begin{align}\label{eq:def of C_ACZ}
    C_{ACZ}:=\frac{2}{\pi^2}\Big(12\gamma-\frac{36}{\pi^2}\zeta'(2)-3\Big)-2,
\end{align}
where $\gamma=0.57721\ldots$ is Euler's constant, and $\zeta'(s)$ is the derivative of the Riemann zeta function.
Shi \cite{Ss08} associated the error term of $\fS(N)$ with the Dirichlet divisor problem. Using Huxley's bound \cite{Hu03} on the mean value of the divisor function, which was the strongest available at that time, she improved the error term to $O(N^{1+131/416+\varepsilon})$ for any $\varepsilon>0$. Based on the result of Li and Yang \cite{LY23}, the exponent of $\n$ in the error term of $\fS(N)$ could be reduced to approximately $1+\theta_*$ with $\theta_*=0.314483\cdots$. We remark that the exponent of the error term in the Dirichlet divisor problem has been further improved successively in 2026.

When $\sqrt{p}<\n<p$, the congruence equation in (\ref{eq:S_1 N}) is no longer a diagonal equation, so the preceding reduction no longer suffices. For the special case $N=[p/4]$,  Xu and Zhang \cite{XZ08} obtained an asymptotic formula, valid more generally for any odd modulus $q\ge 5$. Various upper and lower bounds for $\fS(N)$ are known 
in this range $p^{1/2}<N<p^{1-\delta}$. For upper bounds, we refer the reader to Vaughan \cite{Va76}, Harman \cite{Ha84}, Friedlander and Iwaniec \cite{FI85}, Ayyad, Cochrane and Zheng \cite{ACZ96}, Garaev and Garcia\cite{GG08}, Cochrane and Shi \cite{CS10}, and Kerr \cite{Ke17}.  For lower bounds, we refer the reader to Munsch and Shparlinski \cite{MS16}, and Szabó \cite{Sz24b}.

These results leave open the problem of obtaining a uniform asymptotic formula across the square-root threshold. In this paper, we establish such a formula throughout the range $p^{\delta}\le N\le p^{1-\delta}$, for any fixed $0<\delta<1/2$. Our starting point is to study a mixed fourth moment with smooth weights. To this end, we define
\begin{align}\label{eq:def fS weight}
    \fS_{U,V}(M, N)=\frac{1}{p-1}\underset{\chi\neq \chi_0}{\sum}\Big\vert\sum_{m\ge 1}U\Big(\frac{m}{M}\Big)\chi(m) \Big\vert^2\Big\vert\sum_{n\ge 1}V\Big(\frac{n}{N}\Big)\chi(n) \Big\vert^2,
\end{align}
where $U$ and $V$ are smooth functions. In what follows, we specialize $U,V$ to the following family, which allows us to return to the original fourth moment in \eqref{eq:fS(N)}.

\begin{definition}\label{def:F_1 family}
For $Q>1$, denote by $\cF_1(Q)$ the class of complex-valued functions $f\in \cC_c^{\infty}(\bR^+)$ such that 
\begin{enumerate}[label={\rm (\roman*)}]
\item The support of $f$ is contained in $[a, b]$ with $(2Q)^{-1}\le a<b\le 1$.
\item For any $j\ge 0$,
\begin{align*}
f^{(j)}(x)\ll_j Q^{j}.
\end{align*}
\item For any $j\ge 1$,
\begin{align*}
    \int_{0}^{\infty}|f^{(j)}(x)|\ud x\ll_j Q^{j-1}.
\end{align*}
\end{enumerate}
The constants implicit in (ii)–(iii) are fixed throughout the paper and are uniform in $Q$ and in the choice of $f$ within the class. Let $\cF_2(Q)$ denote the subclass of real-valued functions in $\cF_1(Q)$. 
\end{definition}

\begin{definition}
For $Q>1$, an integer $J\geqslant0$ and $f\in \cC_c^\infty(\bR^+)$, define the {\it scaled Sobolev norm of order $J$} by 
\begin{align}\label{eq:Sobolevnorm}
\|f\|_{J,Q}=\max_{0\leqslant j\leqslant J}Q^{-j}\|f^{(j)} \|_{\infty}+\sum_{1\leqslant j\leqslant J}Q^{1-j}\|f^{(j)} \|_1.
\end{align}
By Definition \ref{def:F_1 family}, we have $\|f\|_{J,Q}\ll_J1$ uniformly for $Q>1$ and $f\in\cF_1(Q)$. In what follows, the dependence of an implied constant on $f\in\cF_1(Q)$ means dependence on $\|f\|_{J,Q}$ for a suitably large $J$.
\end{definition}

For a fixed $\eta\in~]0,10^{-2026}[$, we consider the size of $\m$ and $\n$ in one of the following cases:
\begin{enumerate}[label={\rm (\roman*)}]
\item $1< N\le M, \ MN\le p,$
\item $p^{1/2-\eta}\le\n\le\m\le p^{1/2+2\eta}Q,\ MN>p,$
\item $p^{1/2+2\eta}Q\le\n\le\m<p.$
\end{enumerate}
The same argument can be applied to other sizes of $\m$ and $\n$ without any difficulty.

Our first result is an asymptotic formula for $\fS_{U, V}(M, N)$ for $U, V\in\cF_2(Q)$.

\begin{theorem}\label{thm:main 1}
Let $\eta\in~]0,10^{-2026}[$. Suppose that $1<N\le M$ lie in one of the ranges (i)–(iii) above, $q=\m\n/p$, $U, V\in\cF_2(Q)$ with $Q\le \min\{N, p^{1/2-3\eta}\}$. We have
\begin{align}\label{eq:theorem1 asymptotic}
\fS_{U,V}(M, N)=MN\big(P(\log N)-\alpha(U, V; q)q+\beta(U, V;q)q^{-1}\big)+E(M, N),
\end{align}
where $P(\log\n)$ is a polynomial of degree one whose leading term's coefficient is
\[c_1(U, V)-c_1^*(U, V; q)\frac{\log q}{\log N},\]
with
\begin{align*}
&c_1(U, V)=\frac{6}{\pi^2}\iiint U(x)V(y)U(xz)V(yz)\ud x \ud y\ud z,\\
&c_1^*(U, V; q)=\frac{6}{\pi^2}\underset{xyz>q^{-1}}{\iiint} U(x)V(y)U(xz)V(yz)\ud x \ud y\ud z,
\end{align*}
and the second term's coefficient is defined by (\ref{eq:c2 in main thm}) and depends on $U$, $V$, $q$ and $N/M$, and
\begin{align*}
&\alpha(U, V; q)=2\underset{\substack{xy<q^{-1}\\xy>zw}}{\iiiint}U(x)V(y)U(z)V(w)\ud x\ud y\ud z \ud w,\\
&\beta(U, V; q)=\frac{1}{2\pi^2}\underset{\substack{xy>q^{-1}\\xy\le zw}}{\iiiint}\frac{U(x)V(y)U'(z)V'(w)}{xy}\ud x\ud y\ud z\ud w.
\end{align*}
For any $\varepsilon>0$, the error term satisfies
\begin{align}\label{eq:error of thm 1}
E(M, N)\ll p^{\varepsilon}\begin{cases}
E_1, & \textnormal{in case (i)},\\
E_1+E_2, & \textnormal{in case (ii)},\\
\min\{E_1+E_2, E_3\}, &  \textnormal{in case (iii) with} \ \m<p^{1-\eta},\\
E_3, &\textnormal{in case (iii) with}\  \m\ge p^{1-\eta},
\end{cases}
\end{align}
with
\begin{align*}
&E_1=Q^3M,\\
&E_2=\frac{QM^2N}{p}+\min\bigg\{
\frac{Q^2MN^{5/2}}{p}(1-q^{-1})^{3/2},\frac{Q^8MN}{p^{1/2-\theta}}+\frac{Q^{13/2}(MN)^{3/2}}{p^{1-\theta}},\\
&\quad\quad\qquad\qquad \qquad\qquad  \  \frac{Q^{20/9}MN^{7/3}}{p^{17/18-\theta/9}}+\frac{Q^{31/14}M^{15/14}N^{33/14}}
{p^{1-\theta/7}}\bigg\},\notag\\
&E_3=Q^{7/4}M^{5/4}Np^{-1/4},
\end{align*}
where we may take $\theta=7/64$ towards the generalized Ramanujan conjecture for Maass forms of $SL_2(\bZ),$ and the implied constants depend at most on $(\varepsilon,\eta).$
\end{theorem}

The following table illustrates how the main-term coefficients in (\ref{eq:theorem1 asymptotic}) vary across the three ranges.

\begin{table}[ht]
\centering
\renewcommand{\arraystretch}{2}
\resizebox{\textwidth}{!}{
\begin{tabular}{ccc>{\centering\arraybackslash}p{13em}}
\hline
          &  Range (i) &  Range (ii) & Range (iii) \\
\hline
The coefficient of $\m\n\log\n$ & $c_1(U, V)$ & $c_1(U, V)-c_1^*(U, V; q)\log q/\log N$ & $c_1(U, V)(1-\log q/\log N)$\\
The coefficient of $\m\n q$ & -$\vert\hat{U}(0)\hat{V}(0)\vert^2$ & -$\alpha(U, V; q)$ & 0 \\
The coefficient of $\m\n q^{-1}$ & 0 & $\beta(U, V; q)$ & 0\\
\hline
\end{tabular}
}
\end{table}

Roughly speaking, in the short range, the first main term is $c_1(U, V)MN\log N$, whereas in the long range it becomes $c_1(U, V)MN\log(p/M)$. The coefficient of $\m\n$ exhibits a similar transition, but its expression is more involved and is omitted from the table.

Applying Theorem \ref{thm:main 1} with $\m=\n$ and suitable weight functions $U=V$, we can obtain an asymptotic formula for $\fS(N)$.

\begin{theorem}\label{thm:main 2}
Let $1<N<p$, $q=N^2/p$. Then
\begin{align}\label{eq:asymp in theorem 2}
\fS(N)=N^2\Big(\frac{12}{\pi^2}\log N+C_{ACZ}+2D(q)-q\Big)+E(N),
\end{align}
where $C_{ACZ}$ is defined by \eqref{eq:def of C_ACZ}, and 
\begin{align*}
    D(q)&=\frac{6}{\pi^2}\sum_{1\le k\le q}\sigma_{-1}(k)\mathcal{I}\Big(\frac{q}{k}\Big),
\end{align*}
with
\begin{align*}
    \mathcal{I}(\rho)=\int_{1/\rho}^1\log t\log\Big(t-\frac{1}{\rho}\Big)\ud t, \quad\rho>1,
\end{align*}
and $\mathcal{I}(1)=0$. For the error term $E(N)$, we have
\begin{align}\label{eq:final error term}
E(N)\ll_{\varepsilon}p^\varepsilon
\begin{cases}
N^{7/4},& 1< N\le p^{1/2}+p^{5/12},\\[2pt]
p^{-1}N^{23/6}(1-q^{-1})^{1/2},& p^{1/2}+p^{5/12}<N\le p^{12/23},\\[2pt]
p^{-1/5}N^{23/10},& p^{12/23}<N\le p^{451/864},\\[2pt]
p^{-537/3136}N^{110/49},& p^{451/864}<N\le p^{1203/2176},\\[2pt]
p^{-441/2432}N^{43/19},& p^{1203/2176}<N\le p^{2753/4544},\\[2pt]
p^{-1/18}N^{37/18},& p^{2753/4544}<N<p,
\end{cases}
\end{align}
for any $\varepsilon>0$. The implied constants depend at most on $\varepsilon$.
\end{theorem}

In fact, $\mathcal{I}(\rho)$ is calculated explicitly in \eqref{eq:I rho}: for $\rho> 1,$ we have
\begin{align*}
\mathcal{I}(\rho)=\frac{1}{\rho}\Big[\Li_2(1-\rho)&-\log^2\rho+\log\rho\log(\rho-1)+(\rho-2)\log\rho\\
&\qquad-(\rho-1)\log(\rho-1)+2(\rho-1)\Big],
\end{align*}
where $\Li_2$ is the dilogarithm function defined by
\begin{align*}
    \Li_2(z)=-\int_0^z \log(1-u)\frac{\ud u}{u}, \quad z\in\bC\setminus[1,\infty). 
\end{align*}

Let
\[R(q):=D(q)-\frac{q}{2}+\frac{6\log q}{\pi^2}+\frac{1}{2}+\frac{6\big(\gamma+\log(2\pi)-3\big)}{\pi^2}.\]
In Proposition \ref{prop:D(q) cancellation}, we further show that, as $q\to\infty$,
\[R(q)\ll_{\varepsilon}q^{-1+\varepsilon}.\]
    
Consequently, the asymptotic behavior of $\fS(N)$ changes as $N$ crosses $\sqrt{p}$ as stated below.
\begin{corollary}\label{coro:asymptotic formula final}
When $1<N\le \sqrt{p}$,
\begin{align*}
    \fS(N)=N^2\Big(\frac{12}{\pi^2}\log N+C_{ACZ}-\frac{N^2}{p}\Big)+O(N^{7/4}p^{\varepsilon}).
\end{align*}
When $\sqrt{p}\le N<p$,
    \begin{align*}
        \fS(N)=N^2\Big(\frac{12}{\pi^2}\log \frac{p}{N}+C_{ACZ}-1+\frac{36-12\gamma-12\log(2\pi)}{\pi^2}+2R\Big(\frac{N^2}{p}\Big)\Big)+E(N),
    \end{align*}
where $R(q)=O(q^{-1+\varepsilon})$ for any $\varepsilon>0$ and $E(N)$ is defined by \eqref{eq:final error term}.
\end{corollary}

At the transition point $N=\sqrt{p}$, we have $q=1$, $D(1)=0$ and $R(1)=6\pi^{-2}(\gamma+\log(2\pi)-3)$. Hence, substituting this value into the second formula in Corollary \ref{coro:asymptotic formula final}, we find that the main terms in the two formulas agree at the transition point.

\begin{remark}\label{rem:asymptotic range}
For any fixed $0<\delta<1/2$, Corollary \ref{coro:asymptotic formula final} gives the uniform asymptotic formula
\[\fS(N)\sim\frac{12}{\pi^2}N^2\log\min\Big\{N,\frac{p}{N}\Big\}\]
for  $p^\delta\le N\le p^{1-\delta}$ as $p\to\infty$.
\end{remark}

In certain ranges, the $p^{\varepsilon}$ factor in $E(N)$ can be sharpened to fixed powers of $\log p$. Consequently, the range in Remark \ref{rem:asymptotic range} can be extended to $\log^A p\le N\le p/\log^A p$ for a sufficiently large constant $A>0$. For simplicity, however, we only keep the factor $p^{\varepsilon}$ throughout.

In the range $1<N\le p^{1/2}$, under the Riemann Hypothesis or the Quasi-Riemann Hypothesis for $\zeta(s)$, the error term can be further improved. See Section \ref{sec:quasi RH} for the discussion. This is still weaker than Shi's unconditional bound $O(N^{1+131/416+\varepsilon})$, which exploits the connection with the Dirichlet divisor problem. As pointed out by Ivić \cite[Remark 1]{Iv16}, the conjectural exponent $1/4$ of the error term in the Dirichlet divisor problem doesn't seem to follow from any known hypothesis.

In the remaining ranges, the error term $E(N)$ is obtained by taking $\theta=7/64$ in \eqref{eq:error of thm 1}. More generally, for an admissible exponent $0\le \theta\le 7/64$, define
\begin{align*}
&N_\theta=\min\{p^{12/23}, \max\{p^{(3+6\theta)/7}, p^{1/2}+p^{(43+6\theta)/87}\}\},\\
&a_\theta=\max\big\{12/23, (115-2\theta)/220\},\quad  b_\theta=\max\{a_\theta, (13+10\theta)/27\}, \quad c_\theta=(20-11\theta)/34,\\
&d_\theta=\min\{(10+4\theta)/17, (44-9\theta)/71\}, \quad e_\theta=\max\{d_\theta, 1-9\theta/2\}.
\end{align*}
Then, for any $\varepsilon>0$, we have
\begin{align*}
E(N)\ll_{\varepsilon}p^\varepsilon
\begin{cases}
N^{7/4},& 1< N\le p^{1/2}+p^{5/12},\\[2pt]
p^{-1}N^{23/6}(1-q^{-1})^{1/2},& p^{1/2}+p^{5/12}<N\le N_\theta,\\[2pt]
p^{-(57-2\theta)/58}N^{110/29}, & N_\theta<N\le p^{a_\theta},\\[2pt]
p^{-1/5}N^{23/10},& p^{a_\theta}<N\le p^{b_\theta},\\[2pt]
p^{-(17-2\theta)/98}N^{110/49},& p^{b_\theta}<N\le p^{c_\theta},\\[2pt]
p^{-(7-\theta)/38}N^{43/19},& p^{c_\theta}<N\le p^{d_\theta},\\[2pt]
p^{-(1-\theta)/14}N^{29/14},& p^{d_\theta}<N\le p^{e_\theta},\\[2pt]
p^{-1/18}N^{37/18},& p^{e_\theta}<N< p.\\[2pt]
\end{cases}
\end{align*}
Any empty ranges can be omitted.

\subsection{Revisiting the previous methods}
In this section, we discuss the methods employed in previous works. Let $1\le N\le p^{1/2}$. By the definition of $\fS_1(N)$ in (\ref{eq:S_1 N}), we have
\begin{align*}
\fS_1(N)=\sum_{\substack{(a, b)=1\\ 1\le a, b\le N}}\Big(\sum_{\frac{n_1}{n_3}=\frac{a}{b}}1 \Big)^2=N^2+2\sum_{b=2}^{N}\varphi(b)\Big[\frac{N}{b}\Big]^2.
\end{align*}
As in \cite[Lemma 5]{ACZ96}, the analysis reduces to estimating the averages
\begin{align*}
\sum_{n\le N}\Big\{\frac{N}{n}\Big\}, \ \ \  \sum_{n\le N}n\Big\{\frac{N}{n}\Big\}^2.
\end{align*}
The error term in the asymptotic formula for the second term above contributes to the final error term in the asymptotic formula for $\fS_1(N)$. In Ayyad--Cochrane--Zheng's work, partial summation was used to reduce the analysis to estimates for 
\begin{align}\label{eq:estimate of Kolesnik}
\sum_{n\le N}\Big(n\Big\{\frac{N}{n}\Big\}^2-(n+u)\Big\{\frac{N}{n+u}\Big\}^2\Big)
\end{align}
with $0\le u\le 1$. By the work of Kolesnik \cite{Ko82}, (\ref{eq:estimate of Kolesnik}) can be bounded by $O(N^{19/13}\log^{7/13}N)$ and this corresponds to the error term in (\ref{eq:zheng}). As shown in \cite[Lemma 6]{Ss08}, Shi instead used the identity
\begin{align*}
\sum_{n\le N}n\Big\{\frac{N}{n}\Big\}^2=N^2\sum_{n\le N}\frac{1}{n}-2N\sum_{n\le N}n\Big [\frac{N}{n} \Big]+\sum_{n\le N}n\Big [\frac{N}{n} \Big]^2,
\end{align*}
and then appealed to the work of Huxley \cite{Hu03} on the divisor problem to handle the last two terms above. This yields the improved error term described before.

\subsection{Outline of our methods}

We now briefly discuss the main ideas in the paper. 
Roughly speaking, the fourth moment of character sums reduces to counting solutions to the Diophantine equation
\begin{align}
    m_1n_1=m_2n_2+kp,\ \ 1\leqslant m_1,m_2,n_1,n_2\leqslant N,\ \ 0\leqslant |k|\leqslant N^2/p.
\end{align}
For $k=0$, the problem is independent of $p$ and has been solved already in \cite{ACZ96} and \cite{Ss08}. For $k\neq0$, Ganguly and Guria \cite{GG24} and Chapman and Mudgal \cite{CM26} obtained asymptotic formulas for the number of solutions to $m_1n_1=m_2n_2+r$ for a given nonzero integer $r$.
In fact, when $N\asymp \sqrt{p}$, applying the estimates of Chapman and Mudgal with $r=kp$ and summing over all admissible values of $k$ yields the same main terms as in Theorem \ref{thm:main 2}, though expressed in a different form. The transition phenomenon is thus implicit in their results. In Theorem \ref{thm:main 2}, we make this phenomenon explicit through the function $D(q)$ and further establish its asymptotic behaviour as $q\to\infty$. Although the estimate in \cite{CM26} yields a better error term than ours in certain ranges of $N$, our approach via Poisson summation obtains a better error term whenever $N>p^{17/26+\varepsilon}$. In particular, when $N\ge p^{2/3}$, their estimates cannot lead to an asymptotic formula for the fourth moment $\fS(N).$
However, the primary task of this paper is to illustrate the fourth moment of character sums via exponential sums (Kloosterman sums) by means of various transformations. Our starting point is to consider smoothed averages. In this more general setting, we study the variation of the coefficients of the main terms and show that the main terms in the three different ranges agree at the transition points. Then we transfer to sharp cut-off by choosing the smooth weight functions appropriately. We hope that our method is of independent interest and may find further applications.

In fact, we will deal with the smoothed average
\begin{align*}
    \sum_{m_1n_1=m_2n_2+kp}U_1\Big(\frac{m_1}{M}\Big)U_2\Big(\frac{m_2}{M}\Big)V_1\Big(\frac{n_1}{N}\Big)V_2\Big(\frac{n_2}{N}\Big),
\end{align*}
where $U_1,U_2,V_1,V_2$ are certain smooth functions with compact supports on $\bR.$
We treat three different ranges of $M,N$ separately and then show that the main terms agree at the transition points, up to negligible errors.

\emph{The short range: $1< N\le M, \ MN\le p$.}
By the orthogonality of Dirichlet characters, we reduce the problem to the weighted diagonal sum
\begin{align}\label{eq:S_UV in outline}
    S_{\bm U, \bm V}(M, N)=\sum_{m_1n_1=m_2n_2}U_1\Big(\frac{m_1}{M}\Big)U_2\Big(\frac{m_2}{M}\Big)V_1\Big(\frac{n_1}{N}\Big)V_2\Big(\frac{n_2}{N}\Big),
\end{align}
with $\bm U=(U_1, U_2)$ and $\bm V=(V_1, V_2)$. Using Mellin inversion, we transform the original counting problem into a multiple integral as in Proposition \ref{prop:counting to multiple integrals}. By shifting the contours and taking residues successively at 
\[s_1=1-s_2, \quad t_1=1-s_2, \quad t_2=s_2,\]
we obtain the first main term $c_1(\bm U,\bm V)MN\log N$. The other poles give the secondary term $c_2(\bm U,\bm V,r)MN$, while the integrals on the new contours contribute error terms. Together with the term $-c_3(\bm U,\bm V)(MN)^2/p$ arising from the principal character, we obtain Theorem \ref{thm:short}.

\emph{The transition range: $p^{1/2-\eta}\le\n\le\m\le p^{1/2+2\eta}Q,\ MN>p$.}
In this range, the off-diagonal terms also contribute. Applying Poisson summation twice, we can express the off-diagonal term as weighted sums of Kloosterman sums
\[\sum_{k}\sum_{h_1}\sum_{h_2}\sum_{c}\mathfrak{X}(h_1, h_2, k, c)S(h_1,h_2kp;c),\]
where $\mathfrak{X}(h_1, h_2, k, c)$ is an integral transform of $U$ and $V$. The zero frequency $h_1=h_2=0$ gives the main contribution, while the frequencies with exactly one zero reduce to Ramanujan sums. For $h_1h_2\neq0$, depending on the size of the modulus $c$, we use Weil's bound, or a spectral estimate obtained from the Kuznetsov formula and the spectral large sieve.

The main term can be expressed as a multiple integral as (\ref{eq:representation of R}), by moving the $r$-integration, we obtain three terms of order
\[\frac{(MN)^2}{p},\qquad MN\,P_1(\log q),\qquad p,\]
respectively, where $P_1$ is a polynomial of degree one (see Proposition \ref{prop:R+}). These integrals contain the restriction $xy>q^{-1}$ or $xyz>q^{-1}$. Thus, when $q\asymp 1$, the boundaries $xy=q^{-1}$ or $xyz=q^{-1}$ pass through the support of the weights, producing the transition phenomenon.

For the new line of integration, we write it as a sum of Hankel transform of $J_0$-Bessel function, weighted by the divisor sum $\sigma_{-1}$. This gives the explicit representation in Proposition \ref{prop:J bessel}. Together with the contribution from diagonal terms and the principal character, we obtain Theorem \ref{thm:mid}.

\emph{The long range: $p^{1/2+2\eta}Q\le N\le M<p$}.
Applying Poisson summation, we can transform the original sums into dual sums of lengths
\begin{align*}
X=\frac{p^{1+\eta}Q}{M},\quad Y=\frac{p^{1+\eta}Q}{N}.
\end{align*}
Since $X\le Y\le p^{1/2-\eta}$, the orthogonality of Dirichlet characters reduces the problem to the diagonal equation $m_1n_1=m_2n_2$. Separating the dual variables according to their signs, we are led to
\begin{align*}
   \sum_{(\varepsilon_1, \varepsilon_2, \delta_1, \delta_2)\in \mathscr{E}}\sum_{\substack{a_1b_1=a_2b_2\\0<a_i\le X\\0<b_i\le Y}}\hat{U}\Big(\frac{\varepsilon_1\m a_1}{p}\Big)\overline{\hat{U}\Big(\frac{\varepsilon_2\m a_2}{p}\Big)}\hat{V}\Big(\frac{\delta_1\n b_1}{p}\Big)\overline{\hat{V}\Big(\frac{\delta_2\n b_2}{p}\Big)},
\end{align*}
where
\begin{align*}
    \mathscr{E}:=\big\{(\varepsilon_1, \varepsilon_2, \delta_1, \delta_2)\in\{\pm 1\}^4: \varepsilon_1\delta_1=\varepsilon_2\delta_2\big\}.
\end{align*}
Note that $M/p=Qp^{\eta}/X$ and $N/p=Qp^{\eta}/Y$. After a suitable smooth truncation of the Fourier weights, we see each inner sum is of the form \eqref{eq:S_UV in outline}, with lengths $M$ and $N$ replaced by $Y$ and $X$. We may therefore apply Theorem \ref{theorem:asymptotic of S} to each of the eight sign patterns.

It remains to express the coefficients involving $\hat{U}$ and $\hat{V}$ in terms of the original weights $U$ and $V$. For the coefficient of $XY\log X$, we substitute the Fourier weights into the integral representation \eqref{eq:rep of c1}. By a suitable change of variables, we can combine the eight sign contributions into an integral over $\bR^3$. By Parseval's identity, the Fourier integral reduces to the coefficient obtained in the short range. We have
\begin{align*}
\frac{1}{Q^2p^{2\eta}\zeta(2)}\iiint_{\bR^3}\overline{\widehat U(x)}\widehat U(xz)\widehat V(y)\overline{\widehat V(yz)}
\ud x\ud y \ud z=\frac{c_1(U,V)}{Q^2p^{2\eta}}.
\end{align*}
The factor $Q^2p^{2\eta}$ cancels against the corresponding factor in $XY$. With some additional work, we can evaluate the coefficient of $XY$ by similar integral transforms. Thus we obtain Theorem \ref{thm:long}.

Finally, in Section \ref{section: transition}, we show that the three asymptotic formulas agree in their overlapping ranges, completing the proof of Theorem \ref{thm:main 1}. In Section \ref{section: remove weight}, we remove the smooth weights to deduce Theorem \ref{thm:main 2}.

\subsection{Notation and conventions} \label{sec:conventions}
Throughout this paper, we let $T=p^{2027}$ and $\llll=10^4+\log p$. We denote by $\mathbf{1}_{I}$ the indicator function of the interval $I$, and by $\gamma= 0.57721\ldots$ Euler's constant, write $f(x)_+=\max\{0,f(x)\}$ for real-valued $f$. For $z\in\bC$, we write $e(z):= \exp(2\pi iz)$. For $s\in\bC$, let $\Re s$ and $\Im s$ denote the real and imaginary parts of $s$, respectively. For a finite set $A$, we write $\#A$ for its cardinality. For an interval $I$, $\vert I\vert$ denotes its length. For $x\in\bR$, we use $[x]$ to denote the integral part of $x$.

For $f\in \cC_c^{\infty}(\bR^+)$, the Fourier transform $\widehat{f}$ of $f$ is defined by
\begin{align*}
\widehat{f}(y)=\int_{\bR}f(x)e(-xy)\ud x.
\end{align*}
The Mellin transform $\widetilde{f}$ of $f$ is defined by
\begin{align*}
\widetilde{f}(s)=\int_{\bR}f(x)x^{s-1}\ud x.
\end{align*}
The Hankel transform $\widecheck{f}$ of $f$ is defined by
\begin{align*}
    \widecheck{f}(y)=\int_0^{\infty}f(x)J_0(4\pi\sqrt{xy})\ud x,
\end{align*}
where $J_0$ is the $J$-Bessel function of order $0$.

We will meet many multi-integrals, for which we write $\int_{(s)}$ to mean the integral over $s$ with some ranges to be mentioned. In Appendix \ref{section: integral}, we set a list of all integrals that appear in this paper. For $\bm U=(U_1, U_2)$ and $\bm V=(V_1, V_2)$, we denote $c_j(\bm U, \bm V)$ by some integrals of $\bm U$ and $\bm V$. When $U_1=U_2=U$, $V_1=V_2=V$, we abbreviate the coefficients $c_j((U,U),(V,V))$ as $c_j(U,V)$.

\subsection*{Acknowledgements}

QS thanks Sary Drappeau for his helpful discussions on Kloosterman sums, and thanks Olivier Ramaré and Lasse Grimmelt for their comments and encouragement.
This work is supported in part by NSFC (No.12625101), Shaanxi NSF (No.2025JC-QYCX-002), Shaanxi Fundamental Science Research Project for Mathematics and Physics (No.25JSZ007) and China Scholarship Council.

\subsection*{AI Declaration}
The overall idea was fully formulated by the winter of 2024, and the first draft of the paper was completed in the summer of 2025. 

Since November 2026, large language models have been used for the following purposes: (i) To proofread an earlier version of the manuscript, identify errors in Lemmas 2.6 and 8.2 and Propositions 9.3 and 9.9, suggest auxiliary lemmas (Lemmas E.7–E.9) to support Lemma 8.2, and strengthen the upper bound in (5.7). (ii) To compute the powers of the various parameters appearing in the upper bounds in Proposition 5.4 and in the error terms of the main theorem. (iii) To improve the language and style of the manuscript.

\begin{section}{Preliminary lemmas}

\subsection{Riemann zeta function}
The Riemann zeta function is defined by
\[\zeta(s)=\sum_{n\ge 1}\frac{1}{n^s}\]
for $\Re s>1$. It admits a meromorphic continuation to the whole complex plane, with a simple pole at $s=1$ having residue 1. 
In particular, for $\Re s>0$ and $s\neq 1$, we have
\begin{align}\label{eq:zeta extension}
\zeta(s)=\frac{s}{s-1}-s\int_1^{\infty}\{u\}u^{-s-1}\ud u;
\end{align}
see, for example, \cite[(1.24)]{MV07}. 
There are many versions of the functional equation, and we recall two of them:
\begin{align*}
\pi^{-\frac{s}{2}}\Gamma\Big(\frac{s}{2}\Big)\zeta(s)=\pi^{-\frac{1-s}{2}}\Gamma\Big(\frac{1-s}{2}\Big)\zeta(1-s),
\end{align*}
\begin{align}\label{eq:FE of zeta}
\zeta(s)=\zeta(1-s)2^s\pi^{s-1}\Gamma(1-s)\sin\frac{\pi s}{2}.
\end{align}

We shall use the following bounds for $\zeta(s)$ in vertical strips.
\begin{lemma}\label{lm:zeta}
Write $s=\sigma+it$ with $\sigma,t\in\bR$ and $\vert t\vert\ge 1$. 
\begin{enumerate}[label={\rm (\roman*)}]
\item For $\sigma\geqslant0,$ we have
\begin{align*}
\zeta(s)\ll 
\begin{cases}
(|t|+2)^{(3-4\sigma)/6}\log(\vert t\vert+2), \ \ &\text{if }\sigma\in[0,1/2],\\
(\vert t\vert+2)^{(1-\sigma)/3}\log (|t|+2), \ \ &\text{if }\sigma\in[1/2,1],\\
\min\{1+1/(\sigma-1), ~\log(|t|+2) \}, \ \ &\text{if }\sigma>1.
\end{cases}
\end{align*}

\item For $\sigma>1,$ we have
\begin{align*}
1/\zeta(s)\ll 
\min\{1+1/(\sigma-1), ~\log(|t|+2) \}.
\end{align*}

\item Fix $\sigma_1,\sigma_2\in\bR.$ Then for $\sigma_1\leqslant\sigma\leqslant \sigma_2,$ we have
\begin{align*}
|\zeta(s)|\asymp (|t|+2)^{1/2-\sigma}|\zeta(1-s)|.
\end{align*}
\end{enumerate}
\end{lemma}

\proof
(i) The first two inequalities follow from the bounds
\[\zeta(it)\ll (|t|+2)^{1/2}\log(|t|+2), \ \ \zeta(1/2+it)\ll  (|t|+2)^{1/6}\log(|t|+2), \ \ \zeta(1+it)\ll\log(|t|+2),
\]
and the Phragm\'en--Lindel\"of principle. The last inequality follows from \cite[Corollary 1.17]{MV07}.

(ii) It follows from \cite[Theorem 6.7]{MV07}.

(iii) It follows from \cite[Corollary 10.5]{MV07}.
\endproof

\subsection{The Mellin transform}
For $V\in\mathcal{F}_1(Q)$, define the Mellin transform $\widetilde{V}$ of $V$ by
\[\widetilde{V}(s)=\int_{\bR} V(x)x^{s-1}\ud x,  \ s\in\bC.\]
Note that $\widetilde{V}$ is a holomorphic function on $\bC$. By repeated integration by parts, one can show that for any integer $A\ge 1$ and real numbers $\sigma, t\in\bR$ with $(\sigma, A)\neq (0, 1)$, we have
\begin{align}\label{eq:rapid decay of mellin}
\widetilde{V}(\sigma+it)\ll_{\sigma, A}\Vert V\Vert_{A, Q}\frac{Q^{\max\{A-1,-\sigma\}}}{1+\vert t\vert^A}\ll_{\sigma, A}\frac{Q^{\max\{A-1,-\sigma\}}}{1+\vert t\vert^A},
\end{align}
where the last inequality follows from Definition \ref{def:F_1 family}. Mellin inversion gives
\[V(x)=\frac{1}{2\pi i}\int_{(c)}\widetilde{V}(s)x^{-s}\ud s, \quad x>0,\]
with $c\in\bR.$ In view of the decay (\ref{eq:rapid decay of mellin}), $c$ can be chosen as any fixed real number.

We now present some basic properties of Mellin transforms. Also, for $\lambda\in\bR$ and a function $U$, we define $U^\lambda$ by $x\mapsto U(\lambda x).$

\begin{lemma}\label{lm:Mellin}
Let $U, V\in \cC_c^{\infty}(\bR^{+})$ and $s\in\bC$. 
\begin{enumerate}[label={\rm (\roman*)}]
\item We have
\begin{align*}
\widetilde{U}(s)\widetilde{V}(1-s)=\int_{\bR} U(x)\smash{\widetilde{V^x}}(1-s) \ud x= \int_{\bR} V(y)\smash{\widetilde{U^y}}(s) \ud y.
\end{align*}
\item For $c\in\bR,$ we have
\begin{align*}
\frac{1}{2\pi i}\int_{(c)}\widetilde{U}(v)\widetilde{V}(s-v)\ud v
=\int_{\bR} U(x)V(x)x^{s-1}\ud x.
\end{align*}
\item For $a>0$ and $c\in\bR,$ we have
\begin{align*}
\frac{1}{2\pi i}\int_{(c)}\widetilde{V}(v)\widetilde{U}(v) a^{-v}\ud v=\int_{\bR} U(z)V\Big(\frac{a}{z}\Big)\frac{\ud z}{z}.
\end{align*}
\item For $a>0$, we have
\begin{align*}
    \Big(\frac{1}{2\pi i}\Big)^2\iint \widetilde{U^x}(1-s+t)\widetilde{V^y}(1-t)a^s\ud s\ud t=a^2U(xa)V(ya).
\end{align*}
\item For real $c>0$ and $y>0$, we have
\begin{align*}
    \frac{1}{2\pi i}\int_{(c)}\frac{\widetilde{U}(v+1)}{v}y^{-v}\ud v=\int_y^{\infty}U(x)\ud x.
\end{align*}
\end{enumerate}
\end{lemma}

\proof
(i) We expand the Mellin transforms of $U$ and $V$ by definition to get
\begin{align*}
\widetilde{U}(s)\widetilde{V}(1-s)=\iint_{\bR^2} U(x)x^{s-1}V(y)y^{-s}\ud y\ud x.
\end{align*}
Making the change of variable $y\mapsto xy$, the above integral becomes
\[\iint_{\bR^2} U(x)V(xy)y^{-s} \ud y\ud x=\int_{\bR} U(x)\smash{\widetilde{V^x}}(1-s)\ud x.\]
This establishes the first identity, and the second one follows similarly.

(ii) It follows from  \cite[(17.42.4)]{GR07}. 

(iii) We expand the Mellin transform of $U$ and the LHS becomes
\begin{align*}
\frac{1}{2\pi i}\int_{(c)}\widetilde{V}(v)\ud v\int_{\bR}U(z)\Big(\frac{z}{a}\Big)^v\frac{\ud z}{z}.
\end{align*}
We are done by switching integrations and Mellin inversion.

(iv) By changing variables $l=1-s+t$ and $b=1-t$, we have $a^s=a^{2-l-b}$. Now the LHS equals
\begin{align*}
    a^2\Big(\frac{1}{2\pi i}\int \widetilde{U^{x}}(l)a^{-l}\ud l\Big)\Big(\frac{1}{2\pi i}\int \widetilde{V^y}(b)a^{-b}\ud b\Big)=a^2U(xa)V(ya).
\end{align*}
Thus the lemma follows by the definition of $U^x$ and $V^y$.

(v) We denote the RHS by $G(y)$. For $\Re v>0$, we have
\begin{align*}
    \widetilde{G}(v)=\int_{0}^{\infty}\Big(\int_y^{\infty}U(x)\ud x\Big)y^{v-1}\ud y=\int_{0}^{\infty}U(x)\Big(\int_0^xy^{v-1}\ud y\Big)\ud x=\int_0^{\infty}U(x)\frac{x^v}{v}\ud x=\frac{\widetilde{U}(v+1)}{v}.
\end{align*}
Hence the statement follows by using the Mellin inversion.
\endproof

\begin{lemma}\label{lm:mix gamma and test function}
Let $U, V\in \cC_c^{\infty}(\bR^{+})$. For $v\in\bC,$ we have
\begin{enumerate}[label={\rm (\roman*)}]
\item $\widetilde{V}(-v)\Gamma(1+v)=\smash{\widetilde{V'}}(1-v)\Gamma(v).$
\item $\widetilde{U}(-1-v)\widetilde{V}(-1-v)\Gamma(v+2)=\widetilde{U'}(-v)\widetilde{V'}(-v)\Gamma(v)-\widetilde{U}(-1-v)\smash{\widetilde{V'}}(-v)\Gamma(v)$.
\end{enumerate}
\end{lemma}

\proof
(i) It's obvious by applying $\Gamma(1+v)=v\Gamma(v)$ and
\begin{align*}
v\widetilde{V}(-v)=v\int_{\bR} V(x)x^{-v-1}\ud x=\int_{\bR} V'(x)x^{-v}\ud x=\smash{\widetilde{V'}}(1-v).
\end{align*}

(ii) Since $\Gamma(v+2)=v(v+1)\Gamma(v)=(v+1)^2\Gamma(v)-(v+1)\Gamma(v)$ and $v\widetilde{V}(-v)=\smash{\widetilde{V'}}(1-v)$, we conclude that
\begin{align*}
\widetilde{U}(-1-v)\widetilde{V}(-1-v)\Gamma(v+2)
&=\widetilde{U}(-1-v)\widetilde{V}(-1-v)(v+1)^2\Gamma(v)\\
&\ \ \ \ \ -\widetilde{U}(-1-v)\widetilde{V}(-1-v)(v+1)\Gamma(v)\\
&=\smash{\widetilde{U'}}(-v)\smash{\widetilde{V'}}(-v)\Gamma(v)-\widetilde{U}(-1-v)\smash{\widetilde{V'}}(-v)\Gamma(v)
\end{align*}
as desired.
\endproof

\subsection{Upper bounds for moments of character sums}
\label{section:bounds for character sums}
For $Q>1$, we denote by $\cF_3(Q)$ the set of non-negative functions in $\cF_2(Q)$ that are compactly supported in $(\dd/2, 1-\dd/2)$ and satisfy
\begin{align*}
f(x) = 1 & \quad \text{for } x \in (\dd, 1 - \dd),\\
f(x) \le 1&  \quad \text{for } x \in ( \dd/2, 1 - \dd/2 ),
\end{align*}
where $\dd=Q^{-1}$. In particular, we have $\Vert f\Vert_{J, Q}\ll_J 1$ uniformly for $f\in \mathcal{F}_3(Q)$.
\begin{lemma}\label{lm:upper bounds of character sums}
Let $p$ be a prime and $1<B<p.$ For any $a\in\bZ,$ we have
\begin{align*}\frac{1}{p-1}\underset{\chi\neq \chi_0}{\sum}\Big\vert\sum_{n\le B}\chi(n+a) \Big\vert^4\ll B^2\log^2p.
\end{align*}
More generally, for $f\in \cC^1([1,B])$ and $a\in\bZ,$ we have
\begin{align}\label{eq:ACZ-weighted}
\frac{1}{p-1}\sum_{\chi\neq \chi_0}\Big|\sum_{n\le B}f(n)\chi(n+a)\Big|^4
\ll
|f(B)|^4B^2\log^2 p+ \Big(\int_1^B |f'(t)|^{\frac{4}{3}}\ud t \Big)^3(B^3\log^2 p).
\end{align}
\end{lemma}

\begin{proof}
The first part follows directly from \cite[Theorem 2 (i)]{ACZ96}. Denote by $S$ the LHS of \eqref{eq:ACZ-weighted}.
By partial summation, we have
\begin{align*}
\sum_{n\le B}f(n)\chi(n+a)=f(B)\sum_{n\le B}\chi(n+a)-\int_{1}^{B}f'(t)\Big(\sum_{n\le t}\chi(n+a)\Big)\ud t.
\end{align*}
From H\"older's inequality, it follows that
\begin{align*}
S&\ll \frac{|f(B)|^4}{p-1}\underset{\chi\neq \chi_0}{\sum}\Big|\sum_{n\le B}\chi(n+a)\Big|^4+\frac{1}{p-1}\underset{\chi\neq \chi_0}{\sum}\Big|\int_{1}^{B}f'(t)\Big(\sum_{n\le t}\chi(n+a)\Big)\ud t\Big|^4\\
&\ll \frac{|f(B)|^4}{p-1}\underset{\chi\neq \chi_0}{\sum}\Big|\sum_{n\le B}\chi(n+a)\Big|^4+ \Big(\int_1^B |f'(t)|^{4/3}\ud t \Big)^3\Big(\frac{1}{p-1}\int_1^B\underset{\chi\neq \chi_0}{\sum} \Big|\sum_{n\le t}\chi(n+a)\Big|^4\ud t\Big).
\end{align*}
Now \eqref{eq:ACZ-weighted} follows from the first part.
\end{proof}

\begin{lemma}\label{lm:difference of two moments-1}
Let $V\in\cF_3(Q)$ and $\Delta N>1$. Under the notation \eqref{eq:fS(N)} and \eqref{eq:def fS weight}, we have
\begin{align*}
    \fS(N)-\fS_{V, V}(N, N)\ll N^2\Delta^{1/2}\log^2 p. 
\end{align*}
\end{lemma}

\begin{proof}
By the definition of $V$, the difference
\[R_\chi=\sum_{n\le N}\chi(n)-\sum_{n\ge1}V\Big(\frac{n}{N}\Big)\chi(n),\]
is supported on two intervals of length $O(\dd N)$. The weight $1-V(n/N)$ is bounded by $1$ and has derivative $O((\dd N)^{-1})$. Applying \eqref{eq:ACZ-weighted} to each interval, we obtain
\begin{align*}
\frac{1}{p-1}\sum_{\chi\ne\chi_0}|R_\chi|^4\ll (N\Delta )^2\log^2 p.
\end{align*}
Writing the smoothed sum as $\sum_{n\le N}\chi(n)-R_\chi$, expanding the fourth power, and applying H\"older's inequality, we obtain
\begin{align*}
\fS(N)-\fS_{V,V}(N,N) &\ll \sum_{j=1}^{4}\Big(\frac{1}{p-1}\sum_{\chi\ne\chi_0}\Big|\sum_{n\le N}\chi(n)\Big|^4\Big)^{1-j/4}\Big(\frac{1}{p-1}\sum_{\chi\ne\chi_0}|R_\chi|^4\Big)^{j/4}.
\end{align*}
By Lemma \ref{lm:upper bounds of character sums} and the preceding bound for the fourth moment of $R_\chi$, we obtain
\begin{align*}
\fS(N)-\fS_{V,V}(N,N)\ll \sum_{j=1}^{4}\Big(N^2\log^2 p\Big)^{1-j/4}\Big(N^2\Delta^2\log^2 p\Big)^{j/4}\ll N^2\Delta^{1/2}\log^2 p,
\end{align*}
since $0<\Delta<1$. This proves the lemma.
\end{proof}

The following lemma gives another bound for the difference of two moments, by counting the number of solutions $n_1n_2\equiv n_3n_4\bmod p$.

\begin{lemma}\label{lm:difference of two moments-2}
Under the assumption of Lemma \ref{lm:difference of two moments-1}, suppose further that $\dd N\ge N^{\varepsilon}$ for some fixed $0<\varepsilon<1$. Then we have
\begin{align*}
    \fS(N)-\fS_{V, V}(N, N)\ll_\varepsilon \Delta\Big(N^2+\frac{N^4}{p}\Big)\log^2 p. 
\end{align*}
\end{lemma}

\begin{proof}
Using the orthogonality relation, we have
\begin{align}\label{eq:bound two difference lm2}
\fS(N)-\fS_{V,V}(N,N) &= \sum_{\substack{n_1n_2\equiv n_3n_4\pmod p\\1\le n_1,n_2,n_3,n_4\le N}}\Big(1-\prod_{i=1}^4V\big(\frac{n_i}{N}\big)\Big)-\frac{[N]^4-\Big(\sum_{n\ge1}V(n/N)\Big)^4}{p-1}.
\end{align}
Let $\mathcal{B}=\big\{n\in\bZ: 1\le n\le N,\ V(n/N)\neq 1\big\}$. We have $|\mathcal{B}|\ll\Delta N$.  Since $0\le1-\prod_{i=1}^4V(n_i/N)\le\sum_{i=1}^4\mathbf1_{\mathcal{B}}(n_i)$,
the weighted congruence sum in \eqref{eq:bound two difference lm2} is bounded by
\begin{align*}
4\sum_{n_1\in\mathcal{B}}\sum_{\substack{n_2,n_3,n_4\le N\\n_1n_2\equiv n_3n_4\bmod p}}1&\ll\sum_{|k|\ll N^2/p}\sum_{n_1\in\mathcal{B}}\sum_{\substack{n_2,n_3\le N\\n_1n_2\equiv -kp\bmod {n_3}}}1\\
&\ll N\sum_{|k|\ll N^2/p}\sum_{n_1\in\mathcal{B}}\sum_{n_3\le N}\frac{(n_1,n_3)}{n_3}\\
&\ll \Big(1+\frac{N^2}{p}\Big)N\log N\sum_{n_1\in\mathcal{B}}\tau(n_1),
\end{align*}
since there are $O(1+N^2/p)$ possible values of $k$. By the definition of $V$, we have $\mathcal{B}\subset[1,\dd N]\cup[N-\dd N, N]$. Hence,
\begin{align*}
    \sum_{n_1\in\mathcal{B}}\tau(n_1)\ll \sum_{n_1\le \dd N}\tau(n_1)+\sum_{N-\dd N\le n_1\le N}\tau(n_1)\ll \dd  N\log N,
\end{align*}
where, in the second term, the hypothesis $\dd N\ge N^{\varepsilon}$ allows us to apply Shiu's bound \cite[Theorem 1]{Sh80}. Thus the first term on the RHS of \eqref{eq:bound two difference lm2} is
\[\ll \dd \Big(N^2+\frac{N^4}{p}\Big)\log^2p.\]

For the contribution from the principal character, since
\begin{align*}
    [N]-\sum_{n\ge 1}V(n/N)=\sum_{1\le n\le N}\Big(1-V(n/N)\Big)\ll\#\mathcal{B}\ll \dd N,
\end{align*}
we have
\begin{align*}
\frac{[N]^4-(\sum_{n\ge1}V(n/N))^4}{p-1}\ll \frac{N^3}{p}\Big( N-\sum_{n\ge 1}V(n/N)\Big)\ll \frac{\dd N^4}{p}.
\end{align*}
Combining these estimates, we complete the proof.
\end{proof}

Combining Lemmas \ref{lm:difference of two moments-1} and \ref{lm:difference of two moments-2}, we obtain the following result.
\begin{lemma}\label{lm:mixed bound for difference of two moments}
    Under the assumption of Lemmas \ref{lm:difference of two moments-1} and \ref{lm:difference of two moments-2}, we have
\begin{align*}
\fS(N)-\fS_{V, V}(N, N)\ll_{\varepsilon} N^2\dd \log^2p \min\Big\{\dd^{-1/2},  1+\frac{N^2}{p}\Big\}.
\end{align*}
\end{lemma}

\subsection{Poisson summation}
Let $c\in\bZ^+,$ $a\in\bZ$, $N\ge 1$, $f\in \cC_c^{\infty}(\bR)$. The classical Poisson summation formula states that
\begin{align}\label{eq:poisson}
\underset{n\equiv a\bmod c}{\sum}f\Big(\frac{n}{\n}\Big)=\frac{\n}{c}\sum_{n\in\bZ}\hat{f}\Big(\frac{Nn}{c} \Big)e\Big(\frac{na}{c}\Big).
\end{align} 
This allows us to transform a smoothed character sum to another one.
\begin{lemma}\label{lm:poisson-character}
Let $c\in\bZ^+,$ $\chi$ a primitive Dirichlet character mod $c,$ $f\in \cC_c^{\infty}(\bR^+)$. For $N\ge 1,$ we have
\begin{align}\label{eq:poisson-character}
\Big\vert\sum_{n\ge 1}f\Big(\frac{n}{\n}\Big)\chi(n)\Big\vert=\frac{N}{\sqrt{c}}\Big\vert\sum_{n\in\bZ}\hat{f}\Big(\frac{Nn}{c} \Big)\overline{\chi(n)}\Big\vert.
\end{align}
\end{lemma}

\begin{proof}
We split the $n$-sum on the LHS into residue classes modulo $c$ and then use (\ref{eq:poisson}) to get
\begin{align*}
\sum_{n\ge 1}f\Big(\frac{n}{N}\Big)\chi(n)&=\sum_{a\bmod c}\chi(a)\underset{n\equiv a\bmod c}{\sum}f\Big(\frac{n}{\n}\Big)\\
&=\frac{\n}{c}\sum_{a\bmod c}\chi(a)\sum_{n\in\bZ}\hat{f}\Big(\frac{Nn}{c} \Big)e\Big(\frac{na}{c}\Big)\\
&=\frac{\n}{c}\sum_{n\in\bZ}\hat{f}\Big(\frac{Nn}{c} \Big)\tau(n, \chi),
\end{align*}
where $\tau(n, \chi)$ is the Gauss sum defined by
\[\tau(n, \chi)=\sum_{a\bmod c}\chi(a)e\Big(\frac{na}{c}\Big).\]
Since $\chi$ is primitive, we have
\[\tau(n, \chi)=\overline{\chi(n)}\tau(1, \chi), \ \ \ \vert\tau(1, \chi)\vert=\sqrt{c}.\]
Now the lemma follows.
\end{proof}

We obtain the following truncated Poisson summation under uniform bounds for the derivatives of $f$.

\begin{lemma}\label{lm:poisson-truncated}
Keep the assumptions of Lemma $\ref{lm:poisson-character}$ and assume further that 
$f\in\mathcal{F}_1(Q)$ with $1< Q\le c$. Then for any $\varepsilon>0,$ we have
\begin{align*}
\Big\vert\sum_{n\ge 1}f\Big(\frac{n}{\n}\Big)\chi(n)\Big\vert=\frac{N}{\sqrt{c}}\Big\vert\sum_{|n|\le c^{1+\varepsilon}Q/N}\hat{f}\Big(\frac{Nn}{c} \Big)\overline{\chi(n)}\Big\vert+O(c^{-2025}),
\end{align*}
where the implied constant depends at most on $\varepsilon$.
\end{lemma}

\begin{proof}
Integration by parts yields
\begin{align}\label{eq:f-fouriertransform}
\hat{f}(y)\ll_{A} \Vert f\Vert_{A, Q}(1+|y|/Q)^{-A}\ll_A(1+|y|/Q)^{-A},
\end{align}
for any $A\geqslant0.$ Hence the contribution from $|n|>c^{1+\varepsilon}Q/N$ to the RHS of \eqref{eq:poisson-character} is $O(c^{-2025})$, by choosing $A=[2027/\varepsilon]+2$.
\end{proof}

The following lemma is also an immediate consequence of Poisson summation.
\begin{lemma}\label{lm:poisson-n1n2n3n4}
For $b\in\bZ$ and $g\in \cC_c^{\infty}(\bR^+\times\bR^3),$ we have
\begin{align*}
\sum_{\substack{n_1n_2=n_3n_4+b\\(n_1, n_3)=1}}g(n_1, n_2, n_3, n_4)=\sum_{m\ge 1}\sum_{h_1\in \bZ}\sum_{h_2\in \bZ}\frac{S(h_1, -h_2b; m)}{m^2}\widehat{g}(m, h_1, h_2),
\end{align*}
where $S(a, b; c)$ is the Kloosterman sum 
\begin{align}\label{eq:kl sum definiton}
S(a, b; c)=\underset{x\bmod c}{\sum\nolimits^*}e\Big(\frac{ax+b\bar{x}}{c}\Big),
\end{align}
and
\begin{align*}
\widehat{g}(m, h_1, h_2)=\iint_{\bR^2} g\Big(m, \frac{xy+b}{m}, x, y\Big)e\Big(-\frac{xh_1+yh_2}{m}\Big)\ud x\ud y.
\end{align*}
\end{lemma}
\begin{proof}
Denote the LHS by $S$. Replace $n_2$ with $(n_3n_4+b)/n_1$ so that
\begin{align*}
S=&\sum_{n_1\ge 1}\underset{\substack{n_3n_4\equiv -b\bmod {n_1}\\(n_1, n_3)=1}}{\sum\sum}g\Big(n_1, \frac{n_3n_4+b}{n_1}, n_3, n_4\Big)\\
&=\sum_{n_1\ge 1}\underset{\substack{u, v\bmod {n_1}\\(u, n_1)=1\\uv\equiv -b\bmod {n_1}}}{\sum\sum}\sum_{n_3\equiv u\bmod{n_1}}\sum_{n_4\equiv v\bmod{n_1}}g\Big(n_1, \frac{n_3n_4+b}{n_1}, n_3, n_4\Big).
\end{align*}
Using (\ref{eq:poisson}) for the sums over $n_3$ and $n_4$, respectively, we obtain
\begin{align*}
S=\sum_{n_1\ge 1}\frac{1}{n_1^2}\sum_{h_1\in \bZ}\sum_{h_2\in \bZ}\widehat{g}(n_1, h_1, h_2)\underset{\substack{u, v\bmod {n_1}\\(u, n_1)=1\\uv\equiv -b\bmod {n_1}}}{\sum\sum}e\Big(\frac{h_1u+h_2v}{n_1} \Big).
\end{align*}
Finally, noting that the double sum over $u$ and $v$ is the Kloosterman sum $S(h_1, -h_2b; n_1)$, we complete the proof.
\end{proof}

\subsection{Kuznetsov trace formula and sums of Kloosterman sums}

We first recall some basic knowledge of $GL_2$ automorphic forms. For more details, we refer to \cite[Section 1]{DI82}, \cite[Section 4.1.2]{Dr17} and  \cite[Section 3.3]{Pa26}. For convenience, in the following, we let $\Gamma=\Gamma_0(q)$, where $q$ is a given positive integer.

(i) {\it Holomorphic modular forms}. For a matrix $\sigma=
(\begin{smallmatrix}
a & b  \\
c & d 
\end{smallmatrix})
\in SL_2(\bR)$ and a complex number $z=x+iy$, we define $j(\sigma, z)=cz+d$.
A holomorphic modular form $f$ of weight $k$ with respect to $\Gamma$ is a holomorphic $\bC$-valued function on $\mathbf{H}$ satisfying $f(z)=j(\sigma, z)^{-k}f(\sigma z)\  (\forall \sigma\in\Gamma)$ and which is holomorphic at every cusp. If additionally $f$ vanishes at all cusps, then we call $f$ a holomorphic cusp form. Such forms have the Fourier expansion
\begin{align*}
j(\sigma_\mathfrak{a}, z)^{-k}f(\sigma_\mathfrak{a} z)=\sum_{n\ge 1}\psi_{f\mathfrak{a}}(n)(4\pi n)^{k/2}e(nz)
\end{align*}
around each cusp $\mathfrak{a}$ of $\Gamma$. In addition, the dimension of the space of holomorphic cusp forms of weight $k$ is finite. We fix a basis $\mathfrak{B}_k(\Gamma)$ for each positive integer $k$ with $k\equiv 0\bmod 2$. It's taken to be orthonormal with respect to the weight $k$ Petersson inner product,
\begin{align*}
\langle f, g \rangle_k=\int_{\Gamma\backslash\bH} y^kf(z)\overline{g(z)}\frac{\ud x\ud y}{y^2}.
\end{align*}

(ii) {\it Non-holomorphic modular forms}. Let $\Delta=-y^2(\partial^2/\partial x^2+\partial^2/\partial y^2)$ be the non-Euclidean Laplacian. A non-holomorphic modular form of weight $0$ (or Maass form) with respect to $\Gamma$ is a $\bC$-valued function on $\mathbf{H}$ which is $\Gamma$-invariant, and it's an eigenfunction of $\Delta$. 

\begin{itemize}
    \item Maass cusp forms are very important examples of non-holomorphic modular forms, which additionally vanish at all cusps and are square-integrable. They correspond to the discrete spectrum of $\Delta$ on $L^2(\Gamma\backslash\bH)$. Let $f$ be a cusp form associated with the eigenvalue $\lambda=1/4+t_f^2$, we have the following Fourier expansion of $f$ around the cusp $\mathfrak{a}$,
\begin{align*}
f(\sigma_\mathfrak{a} z)=\sum_{n\neq 0}\rho_{f\mathfrak{a}}(n)W_{1/2+it_f}(nz),
\end{align*}
where the Whittaker function $W_s(z)$ is defined as in \cite[(1.26)]{Iw02}. We fix a basis $\mathfrak{B}(\Gamma)$ orthonormal with respect to the weight zero Petersson inner product.

\item  Eisenstein series are another kind of non-holomorphic modular forms, defined for $\Re s>1$ and $z\in \mathbf{H}$ by
\begin{align*}
E_\mathfrak{a}(z; s)=\sum_{\tau\in\Gamma_\mathfrak{a}\backslash  \Gamma}\Big(\Im(\sigma_\mathfrak{a}^{-1}\tau z)\Big)^s,
\end{align*}
and which have meromorphic continuation to $s\in\bC$. The Eisenstein series describe the continuous spectrum of $L^2(\Gamma\backslash\mathbf{H})$, which, together with the cuspidal and residual spectra, gives the spectral decomposition. It can be described by means of the Eisenstein series $E_\mathfrak{a}(z, 1/2+it)$, where $\mathfrak{a}$ runs through singular cusps and $t\in\bR$. For cusps $\mathfrak{a}$ and $\mathfrak{b}$, we can also write the Fourier expansion around the cusp $\mathfrak{b}$ associated with the cusp $\mathfrak{a}$ as
\begin{align*}
E_\mathfrak{a}(\sigma_\mathfrak{b}z;1/2+it)=\delta_{\mathfrak{a}\mathfrak{b}}y^{1/2+it}+\varphi_{\mathfrak{a}\mathfrak{b}}(t)y^{1/2-it}+\sum_{n\neq 0}\varphi_{\mathfrak{a}\mathfrak{b}}(n, t)W_{1/2+it}(nz),
\end{align*}
where $\varphi_{\mathfrak{a}\mathfrak{b}}(t), \varphi_{\mathfrak{a}\mathfrak{b}}(n, t)$ are defined in \cite[(3.21), (3.22)]{Iw02}.
\end{itemize}

In general, the spaces of cusp forms of $\Gamma_0(q)$ may contain oldforms. In some applications, it's necessary to work with an orthonormal basis which is generated by newforms. For more details, we refer the reader to  \cite[Proposition 2.6]{ILS00} and \cite[Section 5]{BM15}. 

In the remainder of this subsection, we restrict to $\Gamma=SL_2(\bZ)$. Since there are no oldforms, we may therefore choose $\mathcal B_k(\Gamma)$ and $\mathcal B(\Gamma)$ to be orthonormal bases of Hecke eigenforms. We work at the cusp $\mathfrak{a}=\infty$, and we will not write the cusp explicitly. The well-known Kuznetsov trace formula can be stated as follow:
\begin{proposition}
Let $m, n$ be positive integers and $g\in \cC_c^{\infty}(\bR^+).$ Then we have 
\begin{align}
\sum_{c\ge 1} &\frac{S(m, n; c)}{c}g\Big(\frac{4\pi\sqrt{\vert mn\vert}}{c}\Big)=\mathcal{H}+\mathcal{M}+\mathcal{E},\label{eq:trace formula}\\
\sum_{c\ge 1} &\frac{S(m, -n; c)}{c}g\Big(\frac{4\pi\sqrt{\vert mn\vert}}{c}\Big)=\mathcal{M'}+\mathcal{E'},\notag
\end{align}
where $\mathcal{H}, \mathcal{M}, \mathcal{E}$ (“holomorphic”, “Maass”, “Eisenstein”) are defined by
\begin{align*}
&\mathcal{H}=\sum_{2<k\equiv 0\bmod 2}\sum_{f\in\mathfrak{B}_k(\Gamma)} N_g(k)\Gamma(k)\sqrt{mn} \overline{\psi_f(m)}\psi_f(n),\notag\\
&\mathcal{M}=\sum_{f\in\mathfrak{B}(\Gamma)}T_g(t_f)\frac{\sqrt{mn}}{\cosh(\pi t_f)}\overline{\rho_f(m)}\rho_{f}(n),\notag\\
&\mathcal{E}=\frac{1}{4\pi}\int_{-\infty}^{\infty}T_g(t)\frac{\sqrt{mn}}{\cosh(\pi t)}\overline{\varphi(m, t)}\varphi(n,t)\ud t,\notag\\
&\mathcal{M'}=\sum_{f\in\mathfrak{B}(\Gamma)}K_g(t_f)\frac{\sqrt{\vert mn\vert}}{\cosh(\pi t_f)}\overline{\rho_f(m)}\rho_{f}(-n),\notag\\
&\mathcal{E'}=\frac{1}{4\pi}\int_{-\infty}^{\infty}K_g(t)\frac{\sqrt{\vert mn\vert}}{\cosh(\pi t)}\overline{\varphi(m, t)}\varphi(-n, t)\ud t,\notag
\end{align*}
with Bessel transforms which are defined by
\begin{align*}
&N_g(k)=4i^k\int_0^{\infty}J_{k-1}(x)g(x)\frac{\ud x}{x},\\
&T_g(t)=\frac{2\pi i}{\sinh \pi t}\int_0^{\infty}(J_{2it}(x)-J_{-2it}(x))g(x)\frac{\ud x}{x},\\
&K_g(t)=8\cosh(\pi t)\int_0^{\infty}K_{2it}(x)g(x)\frac{\ud x}{x},
\end{align*}
and we recall that $t_j$ is defined by $\lambda_j=1/4+t_j^2$.
\end{proposition}

We refer to Appendix \ref{section:appendix special functions} for the definitions and properties of the Bessel functions. For the Bessel transforms, we have the following bounds which come from \cite[Lemma 2.1]{Pi13}.
\begin{lemma}\label{lm:bessel transforms}
Let $X>0$, $Z\ge 1$, $k\in\bN$. If $g$ is supported on $[X, 2X]$ with derivatives of order $v=0, 1, 2, \cdots, 2k$ bounded by $g^{(v)}(x)\ll (Z/X)^v$, then the following bounds hold for $T_g(t)$ and $K_g(t)$ with $t\in\bR$, and for $N_g(t)$ with $t\ge 2$ an even integer.
\begin{enumerate}[label={\rm (\roman*)}]

\item For $l\le k$,
\begin{align}\label{eq:bessel transform bound 1}
N_g(t), T_g(t), K_g(t)\ll \Big(\frac{Z^2+t^2}{X^2} \Big)^l\Big(\frac{1+\vert\log (X/Z)\vert}{1+X/Z} \Big).
\end{align}

\item For $\vert t\vert>1$,
\begin{align}\label{eq:bessel transform bound 2}
N_g(t), T_g(t), K_g(t)\ll  \frac{Z}{\vert t\vert}\Big(\frac{1}{\vert t\vert^{1/2}}+\frac{X}{\vert t\vert}(1+\log\vert t\vert) \Big).
\end{align}

\item For $\vert t\vert>\max \{2X,1\}$ and $j\le 2k$,
\begin{align}\label{eq:bessel transform bound 3}
N_g(t), T_g(t), K_g(t)\ll \Big(\frac{Z}{\vert t\vert}\Big)^{j}\Big(\frac{1}{\vert t\vert^{1/2}}+\frac{X}{\vert t\vert}(1+\log\vert t\vert)\Big).
\end{align}
\end{enumerate}
The implied constants in (\ref{eq:bessel transform bound 1}) and (\ref{eq:bessel transform bound 3}) depend only on k, and the implied constant in (\ref{eq:bessel transform bound 2}) is absolute.
\end{lemma}

\begin{lemma}\label{lm:sums of kl sum average mn 1}
Let $M, N, Z\ge 1$, $X>0$, $r\in \bN$,  $\Phi$ a smooth function supported on $[X, 2X]$ such that $\Phi^{(j)}\ll_{j}(Z/X)^{j}$, $0\le j\le 2$. Let $(a_m), (b_n)$ be two sequences of complex numbers supported on $M<m\le 2M$, $N<n\le 2N$. Then for any $\varepsilon>0,$
\begin{align*}
\sum_{m}\sum_n a_mb_n\sum_{c\ge 1}\frac{1}{c}\Phi\Big(\frac{4\pi\sqrt{rmn}}{c}\Big)S(m, \pm rn; c)\ll (rMNZ(X+X^{-1}))^{\varepsilon}K,
\end{align*}
where
\begin{align*}
K^2=\frac{r^{2\theta}}{1+(X/Z)^2}\Big(\Lambda+M\Big)\Vert a\Vert_2^2\underset{\substack{n''\vert r^{\infty}\\n''\le 2N}}{\sum}(n'')^{2\theta}(\Lambda+N')\Vert b(n'')\Vert_2^2
\end{align*}
with
\begin{align}\label{eq:definition of N' and b(n)}
N'=\frac{N}{n''},  \ \ \  b_{n'}(n'')=\delta_{(n', r)=1}b_{n'n''},   \ \text{and} \ \  \Lambda=\max\{Z^{3/2}, ZX, X^2 \}.
\end{align}
The implied constant depends at most on $\varepsilon$.
\end{lemma}
\begin{proof}
We give a sketch of the proof in the case where there is a $+$ sign in the Kloosterman
sums by following the proof of \cite[Lemma 3.3]{ABL21}, and actually in their paper $Z=1$. In our case the group is $\Gamma=SL_2(\bZ)$ and the associated character is trivial.  
Applying the Kuznetsov trace formula (\ref{eq:trace formula}) with the orthonormal bases of Hecke eigenforms $\mathfrak{B}_k(\Gamma)$ and $\mathfrak{B}(\Gamma)$, we get contributions from the three types of spectra. We focus on the Maass spectrum and it's similar for others. By the Cauchy--Schwarz inequality, we need to consider two kinds of spectral quantities:
\begin{align*}
\cM(\Phi, M, (a_n), 1)=\sum_{f\in \mathfrak{B}^*(\Gamma)}\frac{|T_{\Phi}(t_f)|}{\cosh (\pi t_f)}\Big\vert \sum_{M<m\le 2M} a_m\sqrt{m}\rho_{f}(m)\Big\vert^2,\\
\cM(\Phi, N, (b_n), r)=\sum_{f\in \mathfrak{B}^*(\Gamma)}\frac{|T_{\Phi}(t_f)|}{\cosh (\pi t_f)}\Big\vert \sum_{N<n\le 2N} b_n\sqrt{rn}\rho_{f}(rn)\Big\vert^2.
\end{align*}
For $\cM(\Phi, M, (a_n), 1)$, we take two numbers $T_1=\max\{Z^{3/4}, \sqrt{ZX}, X\}$ and $T_2=\max\{Z, (ZX)^{2/3}\}$, and replace $T_{\Phi}(t_f)$ by the upper bound (\ref{eq:bessel transform bound 1}) if $\vert t_j\vert\le 2T_1$, (\ref{eq:bessel transform bound 2}) if $2T_1\le \vert t_j\vert\le T_2$ and (\ref{eq:bessel transform bound 3}) if $\vert t_j\vert\ge \max\{2T_1, T_2\}$. When $T_2\le 2T_1$, it means that (\ref{eq:bessel transform bound 2}) isn't applied. Then by \cite[Proposition 4.7]{Dr17}, one gets
\begin{align*}
\cM(\Phi, M, (a_n), 1)\ll_{\varepsilon} \frac{(MZ(X+X^{-1}))^{\varepsilon}}{{1+\vert X/Z\vert}}\Vert a\Vert_2^2 (\Lambda+M).
\end{align*}
For $\cM(\Phi, N, (b_n), r)$, the main idea is to factor out $r$ from $\rho_f(rn)$. By \cite[(5.3)]{BM15}, we know that if $f\in\mathfrak{B}^*(\Gamma)$ and $m=qm'$ with $(m', q)=1$ then 
\begin{align*}
\sqrt{m}\rho_f(m)=\lambda_f(q)\sqrt{m'}\rho_f(m').
\end{align*}
Combining this property and using the argument of \cite[(3.4) and Lemma 3.1]{ABL21}, one can obtain an analogue formula of \cite[Lemma 3.2]{ABL21}:
\begin{align*}
\cM(\Phi, N, (b_n), r)\ll (rN)^{\varepsilon}r^{2\theta}\underset{\substack{n''\vert r^{\infty}\\n''\le 2N}}{\sum}(n'')^{2\theta}\cM(\Phi, N/n'', (b_n^*), 1),
\end{align*}
where
\[b_n^*=\delta_{(n, r)=1}b_{nn''}.\]
Now one may handle $\cM(T, N/n'', (b_n^*), 1)$ in the same manner as before to obtain the upper bound for $\cM(T, N, (b_n), r)$. 

The holomorphic spectrum and the Eisenstein spectrum are treated similarly, except that the factors $r^{2\theta}$ and $(n'')^{2\theta}$ can be removed, as mentioned in the proof of \cite[Lemma 3.2]{ABL21}. This completes the proof.
\end{proof}

\begin{lemma}\label{lm:sums of kl sum average mn 2}
Let $C, M, N, Q_i\ge 1\ (i=1,2,3)$, $r\in\bN$, $g(m, n, c)$ a smooth function supported on $[M, 2M]\times [N, 2N]\times [C, 2C]$ and 
\begin{align*}
\frac{\partial^{v_1+v_2+v_3}}{\partial m^{v_1} \partial n^{v_2} \partial c^{v_3}}g(m, n ,c)\ll \Big(\frac{Q_1}{M}\Big)^{v_1}\Big(\frac{Q_2}{N}\Big)^{v_2}\Big(\frac{Q_3}{C}\Big)^{v_3}, \   \ 0\le v_1, v_2, v_3\le 2.
\end{align*}
Let $(a_m), (b_n)$ be two sequences of complex numbers. Then for any $\varepsilon>0,$
\begin{align*}
\sum_m\sum_n a_m b_n \sum_c g(m, n, c)S(m, \pm rn; c)\ll_{\varepsilon} (rCMN)^{\varepsilon}\sqrt{Q_1Q_2}Q_3L,
\end{align*}
where 
\begin{align*}
    L^2=r^{2\theta}\frac{\Big(\varpi+C^2M\Big)}{C^2Q_3^2+rMN}\Vert a\Vert_2^2\underset{\substack{n''\vert r^{\infty}\\n''\le 2N}}{\sum}(n'')^{2\theta}\Big(\varpi+C^2N'\Big)\Vert b(n'')\Vert_2^2
\end{align*}
with
\begin{align*}
\varpi=\max\{C^2Q_3^{3/2}, CQ_3\sqrt{rMN}, rMN\},
\end{align*}
and $N'$ and $b(n'')$ are defined in (\ref{eq:definition of N' and b(n)}). The implied constant depends at most on $\varepsilon$.
\end{lemma}

\begin{proof}
The case $Q_1=Q_2=1$ is a direct consequence of Lemma \ref{lm:sums of kl sum average mn 1} by following the proof of \cite[Theorem 13]{DI82}. We deduce the general case from this special case as follows.

We split the $m, n$-sum into disjoint intervals $I, J$ of lengths at most $M/Q_1, N/Q_2$, respectively, with $O(Q_1)$ intervals $I$ and $O(Q_2)$ intervals $J$. We write $a_I=a\mathbf{1}_I$, $b_J=b\mathbf{1}_J$, and denote the infima of $I, J$ by $x_0,y_0$. For $m\in I, n\in J$, we have
\begin{align}\label{eq:fundamental theorem cal}
g(m,n,c)=&g(x_0,y_0,c)+\int_{x_0}^{m}\partial_xg(x,y_0,c)\ud x\notag\\
 &+\int_{y_0}^{n}\partial_yg(x_0,y,c)\ud y+\int_{x_0}^{m}\int_{y_0}^{n}
       \partial_x\partial_yg(x,y,c)\ud y\ud x.
\end{align}
We only bound the contribution from the last term in (\ref{eq:fundamental theorem cal}), and the contribution from other terms satisfy the same bound. Interchanging the summation and integrals, we obtain
\begin{align}\label{eq:kl sum in general derivative}
    \int_I\int_J\sum_{m,n}&a_I(m)\mathbf{1}_{m\geq x}\, b_J(n)\mathbf{1}_{n\geq y}
\sum_c \partial_x\partial_yg(x,y,c)S(m,\pm rn;c)\ud y\ud x.
\end{align}
By introducing suitable smooth cutoffs (for example, see Lemma \ref{lm:unity partition}) $\psi(m/M)$ and $\psi(n/N)$, one can obtain 
\begin{align*}
    \partial_m^{v_1}\partial_n^{v_2}\partial_c^{v_3}\Big(\psi(m/M)\psi(n/N)\frac{MN}{Q_1Q_2}\partial_x\partial_yg(x,y,c)\Big)\ll M^{-v_1}N^{-v_2}\Big(\frac{Q_3}{C}\Big)^{v_3}, \ 0\le v_1,v_2,v_3\le 2.
\end{align*}
Hence, uniformly in $x\in I$ and $y\in J$, the inner sum in \eqref{eq:kl sum in general derivative} is
\begin{align*}
    \ll (rCMN)^{\varepsilon}\frac{Q_1Q_2Q_3}{MN}L(a_I, b_J).
\end{align*}
Integrating over $I\times J$, we obtain that \eqref{eq:kl sum in general derivative} is bounded by
\begin{align*}
    \ll(rCMN)^{\varepsilon}\frac{Q_1Q_2Q_3}{MN}|I||J|L(a_I, b_J)\ll(rCMN)^{\varepsilon}Q_3L(a_I, b_J).
\end{align*}
Summing over all intervals and applying Cauchy--Schwarz inequality, we obtain
\begin{align*}
    \sum_{I, J}L(a_I, b_J)\le \sqrt{\#I\#J}\Big(\sum_{I, J}L(a_I,b_J)^2\Big)^{1/2}\le \sqrt{Q_1Q_2}\Big(\sum_{I, J}L(a_I,b_J)^2\Big)^{1/2}\le\sqrt{Q_1Q_2} L(a, b),
\end{align*}
where the last inequality follows from the definition of $L$ and 
\begin{align*}
     \sum_I\Vert a_I\Vert_2^2=\Vert a\Vert_2^2,\quad \sum_J\Vert b_J(n'')\Vert_2^2=\Vert b(n'')\Vert_2^2,
\end{align*}
since the intervals are disjoint. Combining the above estimates proves the lemma.
\end{proof}

\end{section}

\section{Counting the solutions of $m_1n_1=m_2n_2$ with weights}\label{section:m1n1=m2n2}
In this section, we derive an asymptotic formula for a weighted count of solutions to $m_1n_1=m_2n_2$. Let $1< N\le M<p$ and $\llll=10^4+\log p$. With the convention $\bm U=(U_1, U_2)$ and  $\bm V=(V_1, V_2)$, where $U_i$, $V_i\in \cF_1(Q)$ for $i=1, 2$, we define
\begin{align}\label{eq:S_UV}
    S_{\bm U, \bm V}(M, N)=\sum_{m_1n_1=m_2n_2}U_1\Big(\frac{m_1}{M}\Big)U_2\Big(\frac{m_2}{M}\Big)V_1\Big(\frac{n_1}{N}\Big)V_2\Big(\frac{n_2}{N}\Big).
\end{align}

\begin{proposition}\label{prop:counting to multiple integrals}
        \begin{align}\label{eq:definition of S_1}
S_{\bm U, \bm V}(M, N)=&\frac{1}{(2\pi i)^4}\iiiint H(s_1, s_2, t_1, t_2)M^{s_1+s_2}N^{t_1+t_2}\ud s_1\ud s_2\ud t_1\ud t_2,
\end{align}
where the integrals are over the vertical lines $\Re s_j=1/2+10^{j-1}\llll^{-1},~\Re t_j=1/2+10^{j+1}\llll^{-1}(j=1, 2),$ and
\begin{align*}
&H(s_1, s_2, t_1, t_2)=\widetilde{U_1}(s_1)\widetilde{U_2}(s_2)\widetilde{V_1}(t_1)\widetilde{V_2}(t_2)\frac{\zeta(s_1+s_2)\zeta(t_1+t_2)\zeta(s_1+t_2)\zeta(s_2+t_1)}{\zeta(s_1+s_2+t_1+t_2)}.
\end{align*}
\end{proposition}

\begin{proof}
We write
    \begin{align*}
    S_{\bm U, \bm V}(M, N)=&\sum_{\substack{a, b\ge1 \\(a,b)=1}}\Big(\sum_{m_1/m_2=a/b}U_1\Big(\frac{m_1}{\m}\Big)U_2\Big(\frac{m_2}{\m}\Big)\Big) \Big(\sum_{n_2/n_1=a/b}V_1\Big(\frac{n_1}{\n}\Big)V_2\Big(\frac{n_2}{\n}\Big)\Big)\\
=&\sum_{\substack{a, b\ge1 \\(a,b)=1}}\Big(\sum_{m\ge 1}U_1\Big(\frac{am}{\m}\Big)U_2\Big(\frac{bm}{\m}\Big)\Big)\Big(\sum_{n\ge 1}V_1\Big(\frac{bn}{\n}\Big)V_2\Big(\frac{an}{\n}\Big)\Big).
\end{align*}
For the sum over $m$, we apply Mellin inversions to $U_i$, choosing $\Re s_i=1/2+10^{i-1}\llll^{-1}(i=1, 2)$. Then we sum over $m$ to get 
\begin{align*}
\sum_{m\ge 1}U_1\Big(\frac{am}{\m}\Big)U_2\Big(\frac{bm}{\m}\Big)=\frac{1}{(2\pi i)^2}\iint\widetilde{U_1}(s_1)\widetilde{U_2}(s_2)\m^{s_1+s_2}\frac{\zeta(s_1+s_2)}{a^{s_1}b^{s_2}}\ud s_1\ud s_2.
\end{align*}
And the $n$-sum is treated analogously. After summing over $a, b$ and noting that
\begin{align*}
\sum_{\substack{a, b\ge1 \\(a,b)=1}}\frac{1}{a^{s_1+t_2}b^{s_2+t_1}}=\frac{\zeta(s_1+t_2)\zeta(s_2+t_1)}{\zeta(s_1+s_2+t_1+t_2)},
\end{align*}
we get the desired result.
\end{proof}

\begin{proposition}\label{prop:W=I_1+I_2}
\begin{align*}
S_{\bm U, \bm V}(M, N)=I_{1}(M, N)+ I_{2}(M, N)+O_{\varepsilon}(Q^3Mp^{\varepsilon}),
\end{align*}
where
\begin{align}
&I_{1}(M, N)=\frac{\m}{(2\pi i)^3}\iiint G_1(s_2, t_1, t_2)\n^{t_1+t_2}\ud s_2\ud t_1\ud t_2,\label{eq:definition of I_1}\\
&I_{2}(M, N)=\frac{M}{(2\pi i)^3}\iiint G_2(s_2, t_1, t_2)\m^{-t_2+s_2}\n^{t_1+t_2}\ud s_2\ud t_1\ud t_2\label{eq:definition of I_2},
\end{align}
where the integrals are over the vertical lines $\Re s_2=1/2+10\llll^{-1},~\Re t_j=1/2+10^{j+1}\llll^{-1}(j=1, 2),$ and
\begin{align*}
&G_1(s_2, t_1, t_2)= \widetilde{U_1}(1-s_2)\widetilde{U_2}(s_2)\widetilde{V}_1(t_1)\widetilde{V_2}(t_2)\frac{\zeta(1-s_2+t_2)\zeta(t_1+t_2)\zeta(s_2+t_1)}{\zeta(1+t_1+t_2)},\\
&G_2(s_2, t_1, t_2)=\widetilde{U_1}(1-t_2)\widetilde{U_2}(s_2)\widetilde{V_1}(t_1)\widetilde{V_2}(t_2)\frac{\zeta(1-t_2+s_2)\zeta(t_1+t_2)\zeta(s_2+t_1)}{\zeta(1+s_2+t_1)}.
\end{align*}
\end{proposition}

\begin{proof}
We move the $s_1$-line of integration in (\ref{eq:definition of S_1}) from $\Re s_1=1/2+\llll^{-1}$ to $\Re s_1=-1/2$, passing two poles of $\zeta$ at $s_1=1-s_2$ and $s_1=1-t_2$. Let $I_{1}(M, N)$ be the contribution from the former pole, $I_{2}(M, N)$ the contribution from the latter pole, $\mathcal{R}_{0}(M, N)$ the integral on the new line of integration. Thus we have
\[S_{\bm U, \bm V}(M, N)=I_{1}(M, N)+I_{2}(M, N)+\mathcal{R}_{0}(M, N).\]
For $\mathcal{R}_{0}(M, N)$, due to the rapid decay of the Mellin transform, we may truncate the integration so that $\Im s_1$, $\Im s_2$, $\Im t_1$, $\Im t_2\ll T := p^{2027}$ with a negligible error. Now we let $s_1=-1/2+iy_1$, $s_2=1/2+10\llll^{-1}+iy_2$ and $t_i=1/2+10^{i+1}\llll^{-1}+iy_{i+2}$. By Lemma \ref{lm:zeta}, we know
\begin{align*}
&\zeta(t_1+t_2)\zeta(s_2+t_1)\ll \llll^2,\\
&\zeta(s_1+s_2+t_1+t_2)^{-1}\ll \llll ,\\
&\zeta(s_1+s_2)=\zeta(10/\llll+i(y_1+y_2))\ll 1+\vert y_1+y_2\vert^{1/2},\\
&\zeta(s_1+t_2)=\zeta(1000/\llll+i(y_1+y_4))\ll 1+\vert y_1+y_4\vert^{1/2}.
\end{align*}
We take $A=2$ in (\ref{eq:rapid decay of mellin}) to estimate $\widetilde{U}_1(s_1)$, $\widetilde{U}_2(s_2)$ and  $\widetilde{V}_2(t_2)$, and take $A=1$ to estimate  $\widetilde{V}_1(t_1)$. Combining these bounds, we see that
\begin{align*}
\mathcal{R}_{0}(M, N)
&\ll NQ^3\llll^3 \int_{-T}^{T}\frac{\ud y_3}{1+\vert y_3\vert}\int_{-T}^{T}\int_{-T}^{T}\int_{-T}^{T}\frac{(1+\vert y_1+y_2\vert)^{1/2}(1+\vert y_1+y_4\vert)^{1/2} }{(1+\vert y_1\vert)^2(1+\vert y_2\vert)^2(1+\vert y_4\vert)^2}\ud y_1\ud y_2\ud y_4\\
&\ll Q^3Mp^{\varepsilon}.
\end{align*}
Throughout the proof, we only need the Sobolev norms of $U$ and $V$ of order at most $2$. 
\end{proof}

\subsection{Asymptotic formulas of $I_{1}(M, N)$ and $I_{2}(M, N)$}
\begin{lemma}\label{lm:I1=I11+I12}
\begin{align*}
I_{1}(M, N)=I_{1,1}(M, N)+I_{1,2}(M, N)+O(Q^3Mp^{\varepsilon}),
\end{align*}
where
\begin{align}
&I_{1,1}(M, N)=\frac{\m}{(2\pi i)^2}\iint\widetilde{U}_1(s)\widetilde{U}_2(1-s)\widetilde{V}_1(s)\widetilde{V}_2(t)\frac{\zeta^2(s+t)}{\zeta(1+s+t)}\n^{s+t}\ud s\ud t,\label{eq:I_{11}}\\
&I_{1,2}(M, N)=\frac{\m\n}{(2\pi i)^2}\iint\widetilde{U}_1(s)\widetilde{U}_2(1-s)\widetilde{V}_1(1-t)\widetilde{V}_2(t)\frac{\zeta(2-s-t)\zeta(s+t)}{\zeta(2)}\ud s\ud t,\label{eq:I_{12}}
\end{align}
and the integrals are over the vertical lines $\Re s=1/2+10\llll^{-1}, \Re t=1/2+1000\llll^{-1}(j=1, 2).$
\end{lemma}

\begin{proof}
We move the $t_1$-line of integration in (\ref{eq:definition of I_1}) from $\Re t_1=1/2+100\llll^{-1}$ to $\Re t_1=-1/2$, passing two poles of $\zeta$ functions at $t_1=1-s_2$ and $t_1=1-t_2$. Let $I_{1,1}(M, N)$ be the contribution from the former pole, $I_{1,2}(M, N)$ the contribution from the latter pole and $\mathcal{R}_1(M, N)$ the new line of integration. Thus we have
\begin{align*}
&I_{1}(M, N)=I_{1,1}(M, N)+I_{1,2}(M, N)+\mathcal{R}_1(M, N),
\end{align*}
where both in $I_{1,1}(M, N)$ and $I_{1,2}(M, N)$, we let $s=1-s_2$ and $t=t_2$ to get \eqref{eq:I_{11}} and \eqref{eq:I_{12}}, respectively. Then we shift the $s$-line to $\Re s=1/2+10/\llll$. Hence, in \eqref{eq:I_{11}} and \eqref{eq:I_{12}}, we take the contours along the lines $\Re s=1/2+10\llll^{-1}, \Re t=1/2+1000\llll^{-1}$.

As argued in Proposition \ref{prop:W=I_1+I_2}, one can also show $\mathcal{R}_1(M, N)\ll Q^3Mp^{\varepsilon}$, uniformly in the weight functions. This completes the proof.
\end{proof}

\begin{proposition}\label{prop:I1 asymp}
\begin{align}\label{eq:I1}
I_{1}(M, N)=&c_1(\bm U, \bm V)\m\n\log\n\\
&\ \ \ \ +(c_{21}(\bm U, \bm V)+c_{22}(\bm U, \bm V)+c_{23}(\bm U, \bm V))\m\n+O(Q^3Mp^{\varepsilon}),\notag
\end{align}
where
\begin{align}
&c_1(\bm U, \bm V)=\frac{1}{2\zeta(2)\pi i}\int \widetilde{U}_1(s)\widetilde{U}_2(1-s)\widetilde{V}_1(s)\widetilde{V}_2(1-s)\ud s,\label{eq:c1 mellin}\\
&c_{21}(\bm U, \bm V)=\frac{1}{\zeta(2)(2\pi i)^2}\iint \widetilde{U}_1(s)\widetilde{U}_2(1-s)\widetilde{V_1}(1-t)\widetilde{V_2}(t)\zeta(2-s-t)\zeta(s+t)\ud s\ud t,\notag\\
&c_{22}(\bm U, \bm V)=\Big(2\gamma-\frac{\zeta'(2)}{\zeta(2)}\Big)c_1(\bm U, \bm V)\label{eq:c22 mellin},\\
&c_{23}(\bm U, \bm V)=\frac{1}{2\zeta(2)\pi i}\int \widetilde{U}_1(s)\widetilde{U}_2(1-s)\widetilde{V}_1(s)\Big(\frac{\ud}{\ud z}\smash{\widetilde{V}_2}(z)\Big\vert_{z=1-s}\Big)\ud s\label{eq:c23 mellin},
\end{align}
where the integrals are over the vertical lines $\Re s=1/2+10\llll^{-1}$ and $\Re t=1/2+1000\llll^{-1}$.
\end{proposition}

\begin{proof}
By Lemma \ref{lm:I1=I11+I12}, we evaluate $I_{1,1}(M, N)$ and $I_{1,2}(M, N)$, respectively. Firstly, we claim that
\begin{align}\label{eq:I11 asymp}
I_{1,1}(M, N)=c_1(\bm U, \bm V)\m\n\log\n+(c_{22}(\bm U, \bm V)+c_{23}(\bm U, \bm V))\m\n+O(Q^3M p^{\varepsilon}).
\end{align}
To show this, we move the $t$-line of integration to $\Re t=-1/2$, passing the double pole of $\zeta^2(s+t)$ at $t=1-s$. Then we have
\begin{align*}
    I_{1,1}(M, N)=\frac{M}{2\pi i}\int\widetilde{U}_1(s)\widetilde{U}_2(1-s)\widetilde{V}_1(s)\underset{t=1-s}{\Res}\Big(\widetilde{V}_2(t)\frac{\zeta^2(s+t)}{\zeta(1+s+t)}N^{s+t}\Big)\ud s+\mathcal{R}_2(M, N),
\end{align*}
where $\mathcal{R}_2(M, N)$ is the new line of integration. As in the proof of Proposition \ref{prop:W=I_1+I_2}, we have $\mathcal{R}_2(M, N)\ll Q^3Mp^{\varepsilon}$.
    Let $w=s+t-1$. Then the required residue is the coefficient of $w^{-1}$ in 
    \begin{align*}
        \widetilde{V_2}(t)\frac{\zeta^2(s+t)}{\zeta(1+s+t)}N^{s+t}.
    \end{align*}
Using the Taylor's expansion around $w=0$,
    \begin{align*}
        &\zeta^2(1+w)=\frac{1}{w^2}+\frac{2\gamma}{w}+O(1),\\
        &\frac{1}{\zeta(2+w)}=\frac{1}{\zeta(2)}-\frac{\zeta'(2)}{\zeta^2(2)}w+O(w^2),\\
        &N^w=1+w\log N+O(w^2),\\
        &\widetilde{V}_2(1-s+w)=\widetilde{V}_2(1-s)+w\widetilde{V}_2'(1-s)+O(w^2),
    \end{align*}
we obtain
\begin{align*}
    &\ \ \ \ \underset{t=1-s}{\Res}\Big(\widetilde{V_2}(t)\frac{\zeta^2(s+t)}{\zeta(1+s+t)}N^{s+t}\Big)=\frac{N\widetilde{V}_2(1-s)}{\zeta(2)}\Big(\log N+\big(2\gamma-\frac{\zeta'(2)}{\zeta(2)}\big)\Big)+\frac{N}{\zeta(2)}\frac{\ud }{\ud z}\widetilde{}{V}_2(z)\Big\vert_{z=1-s}.
\end{align*}
Substituting this into the $s$-integral, we prove \eqref{eq:I11 asymp}.

For $I_{1,2}(M, N)$, we put
\begin{align*}
I_{1,2}(M, N)=c_{21}(\bm U, \bm V)\m\n.
\end{align*}
Combining this with \eqref{eq:I11 asymp}, we obtain the asymptotic formula of $I_1(M, N)$. 
\end{proof}

In Proposition \ref{prop:c21 rep}, we give a representation for $c_{21}(\bm U, \bm V)$ that does not depend on the Mellin transforms of $U_i$ and $V_i$.

As for $I_2(M, N)$, we move the $s$-line of integration in (\ref{eq:definition of I_2}) from $\Re s_2=1/2+10\llll^{-1}$ to $\Re s_2=-1/2$ and pass a pole at $s_2=1-t_1$. Taking the residue and then relabelling $t_1=s$ and $t_2=t$, we obtain
\begin{align}\label{eq:I21}
I_{2}(M, N)=c_{21}'(\bm U, \bm V, r)M^2+O(Q^3M p^{\varepsilon}),
\end{align}
where $r=N/M$ and
\begin{align*}
&c_{21}'(\bm U, \bm V, r)=\frac{1}{(2\pi i)^2}\iint \widetilde{U}_1(1-t)\widetilde{U}_2(1-s)\widetilde{V}_1(s)\widetilde{V}_2(t)\frac{\zeta(2-s-t)\zeta(s+t)}{\zeta(2)}r^{s+t}\ud s\ud t,
\end{align*}
and the integrals are over the vertical lines $\Re s=1/2+100\llll^{-1}$ and $\Re t=1/2+1000\llll^{-1}$. The coefficient $c_{21}'(\bm U, \bm V, r)$ can be treated in the same way as $c_{21}(\bm U, \bm V)$ and the explicit formula can be seen in (\ref{eq:c21' rep}).

\subsection{Integral transforms of coefficients}\label{section: simplify coefficient short}

In this section, we simplify all coefficients in the main terms of (\ref{eq:I1}) and (\ref{eq:I21}), rewriting them in terms of $U_i$ and $V_i$ themselves only, without any dependence on $\widetilde{U_i}$ and $\widetilde{V_i}$.

\begin{proposition}\label{prop:rep of c1}
\begin{align}\label{eq:rep of c1}
      c_1(\bm U, \bm V)=\frac{1}{\zeta(2)}\iiint_{\bR^3}U_2(x)U_1(xz)V_1(y)V_2(yz)\ud x \ud y\ud z.
\end{align}
\end{proposition}
\begin{proof}
Using (\ref{eq:c1 mellin}) and Lemma \ref{lm:Mellin} (i), we obtain
\begin{align*}
      &\frac{1}{2\zeta(2)\pi i}\iint_{\bR^2} U_2(x)V_1(y)\int_{(s)}\widetilde{V_2^y}(s)\widetilde{U_1^x}(1-s)\ud s\ud x\ud y,
      \end{align*}
where $U_1^x(z)=U_1(xz), V_2^y(z)=V_2(yz)$. Finally, the proposition follows from Lemma \ref{lm:Mellin} (ii).
\end{proof}

By \eqref{eq:c22 mellin}, we also have the integral representation for $c_{22}(\bm U, \bm V)$
\begin{align}\label{eq:rep c22}
    c_{22}(\bm U,\bm V)=\Big(\frac{2\gamma}{\zeta(2)}-\frac{\zeta'(2)}{\zeta^2(2)}\Big)\iiint_{\bR^3}U_2(x)U_1(xz)V_1(y)V_2(yz)\ud x \ud y\ud z.
\end{align}

\begin{proposition}\label{prop:c21 rep}
\begin{align*}
c_{21}(\bm U, \bm V)=&\frac{1}{\zeta(2)}\Big\{\sum_{n\ge 1}\iint_{\bR^2} U_2(x)U_1(nx)V_1(y)V_2(ny)\ud x\ud y\\
&-\sum_{n\ge 1}\frac{1}{n}\iiint_{\bR^3} \mathbf{1}_{[0, 1/n]}(w)U_1(x)U_2(xw)V_2(y)V_1(yw)\ud x\ud y\ud w\\
&+\sum_{n\ge 1}\int_1^{\infty}\{u\}\ud u \iint_{\bR^2} U_1(nx)V_2(ny)\Big(xU_2'(ux)V_1(uy)+yU_2(ux)V_1'(uy)\Big)\ud x\ud y\Big\}.
\end{align*}
\end{proposition}

\begin{proof}
By definition,
\begin{align*}
\zeta(2)c_{21}(\bm U, \bm V)=\Big(\frac{1}{2\pi i}\Big)^2\iint\widetilde{U}_1(s)\widetilde{U}_2(1-s)\widetilde{V}_1(1-t)\widetilde{V}_2(t)\zeta(2-s-t)\zeta(s+t)\ud s\ud t,
\end{align*}
where the integrals are over the vertical lines $\Re s=1/2+10\llll^{-1}$ and $\Re t=1/2+1000\llll^{-1}$. After changing the variable $s\to s-t$, moving the $s$-line of integration to $\Re s=1+\delta$ with $0<\delta<1$ and expanding $\zeta(s)$ into the Dirichlet series, we see that
\begin{align}\label{eq:representation of C}
\zeta(2)c_{21}(\bm U, \bm V)=\Big(\frac{1}{2\pi i}\Big)^2\sum_{n\ge 1}\iint\mathcal{W}(s, t)\zeta(2-s)n^{-s}\ud s\ud t,
\end{align}
where
\begin{align*}
    \mathcal{W}(s, t):=\widetilde{U}_1(s-t)\widetilde{U}_2(1-s+t)\widetilde{V}_1(1-t)\widetilde{V}_2(t).
\end{align*}
The order of summation and integration can be interchanged due to the absolute convergence. Applying (\ref{eq:zeta extension}) with $s\leftarrow 2-s$, we can rewrite (\ref{eq:representation of C}) as
\begin{align}
\zeta(2)c_{21}(\bm U, \bm V)=\mathcal{T}_1-\mathcal{T}_2+\mathcal{T}_3,\label{eq:partition of C}
\end{align}
where
\begin{align*}
&\mathcal{T}_1=\frac{1}{(2\pi i)^2}\sum_{n\ge 1}\iint\mathcal{W}(s, t)n^{-s}\ud s\ud t,\\
&\mathcal{T}_2=\frac{1}{(2\pi i)^2}\sum_{n\ge 1}\iint\mathcal{W}(s, t)\frac{n^{-s}}{s-1}\ud s\ud t,\\
&\mathcal{T}_3=\frac{1}{(2\pi i)^2}\sum_{n\ge 1}\int_1^{\infty}\frac{\{u\}}{u^{3}}\ud u \iint\mathcal{W}(s, t)\Big(\frac{u}{n}\Big)^s (s-2)\ud s\ud t.
\end{align*}

Let 
\begin{align}\label{eq:calculate C_i with identity-1}
    \mathscr{P}(\lambda):=\frac{1}{(2\pi i)^2}\iint\mathcal{W}(s, t)\lambda^{-s}\ud s\ud t.
\end{align}
Applying Lemma \ref{lm:Mellin} (ii), we have
\begin{align}\label{eq:calculate C_i with identity-2}
    \mathscr{P}(\lambda)=\iint_{\bR^2} U_2(x)U_1(\lambda x)V_1(y)V_2(\lambda y)\ud x\ud y.
\end{align}
Now taking $\lambda=n$ in (\ref{eq:calculate C_i with identity-2}), we have
\begin{align}\label{eq:result of C1}
    \mathcal{T}_1=\sum_{n\ge 1} \mathscr{P}(n)=\sum_{n\ge 1}\iint_{\bR^2} U_2(x)U_1(nx)V_1(y)V_2(ny)\ud x\ud y.
\end{align}
For $\mathcal{T}_2$, using $(s-1)^{-1}=\int_{1}^{\infty}u^{-s}\ud u$, when $\Re s>1$, we have
\begin{align}\label{eq:result of C2}
    \mathcal{T}_2&=\sum_{n\ge 1}\int_{1}^{\infty}\mathscr{P}(nu)\ud u=\sum_{n\ge 1}\frac{1}{n}\iiint_{\bR^3} \mathbf{1}_{[0, 1/n]}(w)U_1(x)U_2(xw)V_2(y)V_1(yw)\ud x\ud y\ud w,
\end{align}
by changing variables $x\leftarrow nux$, $y\leftarrow nuy$ and $w\leftarrow(nu)^{-1}$. Finally, we consider $\mathcal{T}_3$. By (\ref{eq:calculate C_i with identity-1}), we have 
\begin{align*}
    \frac{1}{(2\pi i)^2}\iint(s-2)\mathcal{W}(s, t)\lambda^{-s}\ud s\ud t=-\lambda\mathscr{P}'(\lambda)-2\mathscr{P}(\lambda).
\end{align*}
Hence,
\begin{align}\label{eq:result of C3}
    \mathcal{T}_3&=\sum_{n\ge 1}\int_1^{\infty}\frac{\{u\}}{u^3}\Big(-\lambda\mathscr{P}'(\lambda)-2\mathscr{P}(\lambda)\Big)\Big\vert_{\lambda=n/u}\ud u\notag\\
    &=\sum_{n\ge 1}\int_1^{\infty}\{u\}\ud u \iint_{\bR^2} U_1(nx)V_2(ny)\Big(xU_2'(ux)V_1(uy)+yU_2(ux)V_1'(uy)\Big)\ud x\ud y.
\end{align}

Combining (\ref{eq:partition of C}) (\ref{eq:result of C1}), (\ref{eq:result of C2}) and (\ref{eq:result of C3}), we complete the proof.
\end{proof}

Let $r=N/M$. As argued in the proof of Proposition \ref{prop:c21 rep}, one can derive a representation for $c_{21}'(\bm U, \bm V, r)$. We have
\begin{align}\label{eq:c21' rep}
c_{21}'(\bm U, \bm V, r)=& \frac{1}{\zeta(2)}\Big\{r^2\sum_{n\ge 1}\iint_{\bR^2} U_2(rx)U_1(ry)V_1(nx)V_2(ny)\ud x\ud y\\
&-r\sum_{n\ge 1}\frac{1}{n}\iiint_{\bR^3} \mathbf{1}_{[0, r/n]}(w)U_2(xw)U_1(yw)V_1(x)V_2(y)\ud x\ud y\ud w\notag\\
&+r^3\sum_{n\ge 1}\int_1^{\infty}\{u\}\ud u \iint_{\bR^2} V_1(nx)V_2(ny)\Big(xU_2'(urx)U_1(ury)+yU_2(urx)U_1'(ury)\Big)\ud x\ud y\Big\}.\notag
\end{align}
Note that if $\bm V=(V, V)$ and $\m=\n$ then 
\begin{align}\label{eq:c21 V,V}
c_{21}'(\bm V, \bm V, 1)=c_{21}(\bm V, \bm V).
\end{align}

\begin{proposition}\label{prop:c23 rep}
\begin{align*}
c_{23}(\bm U, \bm V)=\frac{1}{\zeta(2)}\iiint_{\bR^3}U_2(x)U_1(xz)V_1(y)V_2(yz)\log (yz)\ud x \ud y\ud z.
\end{align*}
In particular, when $U_1=U_2=U$ and $V_1=V_2=V$, we have
\begin{align*}
c_{23}(\bm U, \bm V)=\frac{1}{\zeta(2)}\iiint_{\bR^3}U(x)U(xz)V(y)V(yz)\log (y)\ud x \ud y\ud z.
\end{align*}
\end{proposition}
\begin{proof}
Let $V_{2,\log}(x)=V_2(x)\log x$. Since $\widetilde{V_{2,\log}}(s)=\smash{\widetilde{V}}_2'(s)$, by \eqref{eq:c1 mellin} and \eqref{eq:c23 mellin}, we have
\begin{align*}
    c_{23}(\bm U, \bm V)=c_1(\bm U, (V_1, V_{2,\log })).
\end{align*}
Applying Proposition \ref{prop:rep of c1} with $V_2$ replaced by $V_{2,\log}$ (one should notice that for any $U_i, V_i\in \cC_c^{\infty}(\bR^+)$, with $c_1$ defined by \eqref{eq:c1 mellin}, we can always get the expression \eqref{eq:rep of c1}), we obtain
    \begin{align*}
        c_{23}(\bm U, \bm V)=\frac{1}{\zeta(2)}\iiint_{\bR^3}U_2(x)U_1(xz)V_1(y)V_2(yz)\log (yz)\ud x \ud y\ud z.
    \end{align*}
    For the case that $U_1=U_2=U$ and $V_1=V_2=V$, it suffices to show that
    \begin{align*}
        \mathcal{J}_{\log}:=\iiint_{\bR^3}U(x)U(xz)V(y)V(yz)\log (z)\ud x \ud y\ud z=0.
    \end{align*}
    In fact, let
    \begin{align*}
        A_U(z):=\int_{\bR} U(x)U(xz)\ud x.
    \end{align*}
    Then $A_U(1/z)=zA_U(z)$. Now
    \begin{align*}
        \mathcal{J}_{\log}=-\int_0^{\infty}A_U(1/u)A_V(1/u)\log u\frac{\ud u}{u^2}=-\int_{0}^{\infty}A_U(u)A_V(u)\log u\ud u=-\mathcal{J}_{\log}.
    \end{align*}
    Hence, $\mathcal{J}_{\log}=0$ and the proposition follows.
\end{proof}

Finally, we summarize our result in this section. We define 
\begin{align}
&c_2(\bm U, \bm V, r)=c_{21}(\bm U, \bm V)+\frac{1}{r}c_{21}'(\bm U, \bm V, r)+c_{22}(\bm U, \bm V)+c_{23}(\bm U, \bm V)\label{eq:definition of c_2(u, v, r)}.
\end{align}

\begin{theorem}\label{theorem:asymptotic of S}
Let $1<\n\le\m<p$, $r=N/M$, $\bm U=(U_1, U_2), \bm V=(V_1, V_2)$ where $U_i, V_i\in \cF_1(Q)$ with $Q\le N$. For any $\varepsilon>0$, we have
\begin{align*}
S_{\bm U, \bm V}(M, N)=c_1(\bm U, \bm V)\m\n\log\n+c_2(\bm U, \bm V, r)\m\n+O(Q^3M p^{\varepsilon}),
\end{align*}
The implied constants depend at most on $\varepsilon$.
\end{theorem}
\begin{proof}
    Combining Propositions \ref{prop:W=I_1+I_2} and \ref{prop:I1 asymp} with (\ref{eq:I21}), we obtain the asymptotic formula. The implied constant depends at most on $\varepsilon$, since it suffices to take $J=3$ in \eqref{eq:Sobolevnorm}, as shown in the proof of Proposition \ref{prop:W=I_1+I_2}.
\end{proof}

\section{The case of $MN\le p$: the diagonal equation}\label{section: short}

We begin with a decomposition of the moment $\fS_{U,V}(M,N)$, which will also be used in Section \ref{section: middle}.

\begin{lemma}\label{lm:moment decomposition}
Let $1<N\le M<p$ and $U,V\in\mathcal{F}_1(Q)$ with $Q\le N$. Then we have
\begin{align*}
\fS_{U,V}(M,N)=S_1(U,V,M,N)-c_3(U,V)\frac{(MN)^2}{p}+O\Big(\frac{(MN)^2}{p^2}+\frac{Q^2M}{p}\Big),
\end{align*}
where
\begin{align*}
S_1(U,V,M,N):=\sum_{m_1n_1\equiv m_2n_2\bmod p}U\Big(\frac{m_1}{M}\Big)\overline{U\Big(\frac{m_2}{M}\Big)}V\Big(\frac{n_1}{N}\Big)\overline{V\Big(\frac{n_2}{N}\Big)}
\end{align*}
and
\begin{align}\label{eq:definition of c_3}
    c_3(U,V):=|\widehat{U}(0)\widehat{V}(0)|^2.
\end{align}

\end{lemma}

\begin{proof}
Separating the contribution of the principal character and applying the orthogonality of Dirichlet characters, we obtain
\begin{align*}
\fS_{U,V}(M,N)=S_1(U, V, M, N)-S_2(U,V,M,N),
\end{align*}
where 
\begin{align*}
S_2(U,V,M,N):=\frac{1}{p-1}\Big|\sum_{m\ge 1}U\Big(\frac{m}{M}\Big)\chi_0(m)\Big|^2\Big|\sum_{n\ge 1}V\Big(\frac{n}{N}\Big)\chi_0(n)\Big|^2.
\end{align*}

It remains to estimate $S_2(U,V,M,N)$. From the support of $U$ and the Poisson summation formula, we find
\begin{align*}
\sum_{m\ge 1} U\Big(\frac{m}{M}\Big)\chi_0(m)
&=\sum_{m\ge 1} U\Big(\frac{m}{M}\Big)=M\sum_{l\in\bZ} \widehat{U}(Ml).
\end{align*}
Using \eqref{eq:f-fouriertransform} with $A=2$, the above sum can be rewritten as
\begin{align*}
M\widehat{U}(0)+O(Q^2M^{-1}).
\end{align*}
Applying the same argument to $V$ and using $Q\le N\le M<p$, we obtain
\begin{align*}
S_2(U,V,M,N)=c_3(U,V)\frac{(MN)^2}{p}+O\Big(\frac{(MN)^2}{p^2}+\frac{Q^2M}{p}\Big).
\end{align*}
This completes the proof.
\end{proof}

\begin{theorem}\label{thm:short}
Let $1<\n\le\m$ with $MN\le p$, and suppose that $Q\le N$. Set $\bm U=(U,\overline{U}), \bm V=(V, \overline{V})$ with $U, V\in\mathcal{F}_1(Q)$ and $r=N/M$. Then, for any $\varepsilon>0$, we have
\[\fS_{U, V}(M, N)=c_1(\bm U, \bm V)\m\n\log\n+c_2(\bm U, \bm V, r)\m\n-c_3(U, V)\frac{(\m\n)^2}{p}+O(Q^3M p^{\varepsilon}),\]
where  $c_1(\bm U, \bm V)$, $c_2(\bm U, \bm V, r)$ and $c_3(U, V)$ are defined by (\ref{eq:rep of c1}), (\ref{eq:definition of c_2(u, v, r)}) and \eqref{eq:definition of c_3}, respectively.
The implied constants depend at most on $\varepsilon$.
\end{theorem}

\begin{proof}
By Lemma \ref{lm:moment decomposition}, it suffices to evaluate $S_1(U, V, M, N)$. Since the supports of $U$ and $V$ are contained in $(0,1]$ and $MN\le p$, the congruence equation $m_1n_1\equiv m_2n_2\bmod p$ reduces to the diagonal equation $m_1n_1=m_2n_2$. By \eqref{eq:S_UV}, we have
\begin{align*}
S_1(U, V, M, N)=S_{\bm U, \bm V}(M, N).
\end{align*}
Applying Theorem \ref{theorem:asymptotic of S}, we have
\begin{align*}
S_1(U, V, M, N)=c_1(\bm U, \bm V)\m\n\log\n+c_2(\bm U, \bm V, r)\m\n+O(Q^3M p^{\varepsilon}).
\end{align*}
Thus the theorem follows after noting that the error term in Lemma \ref{lm:moment decomposition} can be absorbed into that in Theorem \ref{theorem:asymptotic of S}. The implied constant depends at most on $\varepsilon$, since it suffices to take $J=3$ in \eqref{eq:Sobolevnorm}.
\end{proof}

\section{The case of $p^{1/2-\eta}\le\n\le\m\le p^{1-\eta}$: the shifted convolution problem} \label{section: middle}
\subsection{The structure of the moment}
When $MN\le p$, Theorem \ref{thm:short} already provides the desired estimate. Thus our main interest in this section is the case $MN>p$.

Let $\eta> 0$ be fixed, and suppose that $p^{1/2-\eta}\le\n\le\m\le p^{1-\eta}$. Let $U, V\in\cF_2(Q)$ be real-valued functions with $Q\le \min\{N,p^{1/2-3\eta}\}$. We follow the notation of Lemma \ref{lm:moment decomposition} throughout this section and it remains to evaluate $S_1(U,V,M,N)$ in the current range. Note that $c_3(U,V)=\widehat{U}(0)^2\widehat{V}(0)^2$ by \eqref{eq:definition of c_3}, since $U$ and $V$ are real-valued.

Let $\bm U=(U, U)$ and $\bm V=(V, V)$. The contribution from the diagonal term is precisely $S_{\bm U,\bm V}(M, N)$ as defined in \eqref{eq:S_UV}. For the off-diagonal terms, for each $k$ fixed, due to the symmetry, we know
\[m_1n_1=m_2n_2-kp \iff m_2n_2=m_1n_1+kp.\]
Hence, it's sufficient to consider the summation of $m_1n_1=m_2n_2-kp$, and we obtain
\begin{align}\label{eq:C=S+2O}
    S_1(U, V, M, N)=S_{\bm U, \bm V}(M, N)+2\mathcal{O}_{\bm U, \bm V}(M, N),
\end{align}
where
\begin{align}
    \mathcal{O}_{\bm U, \bm V}(M, N):=\underset{k\ge 1}{\sum} \ \underset{m_1n_1=m_2n_2-kp}{\sum}U\Big(\frac{m_1}{\m}\Big)U\Big(\frac{m_2}{\m}\Big)V\Big(\frac{n_1}{\n}\Big)V\Big(\frac{n_2}{\n}\Big).\label{eq:off diag}
\end{align}

For $\mathcal{O}_{\bm U, \bm V}(M, N)$, essentially we have $k\ll MN/p$. Since $U$ and $V$ have compact support, we can extend the range of $k$ to all positive integers. We decompose the sum according to $d=(m_2, n_1)$. Since $p\nmid d$, the equation $m_1n_1=m_2n_2-kp$ implies $d\vert k$. Thus we can write
\begin{align}\label{eq:off diag^-}
\mathcal{O}_{\bm U, \bm V}(M, N):=\underset{k\ge 1}{\sum}\sum_{d\vert k}\mathcal{O}(k,d),
\end{align}
where
\begin{align*}
\mathcal{O}(k, d)=&\underset{\substack{m_1n_1=m_2n_2-kp/d\\(m_2, n_1)=1}}{\sum}U\Big(\frac{m_1}{\m}\Big)U\Big(\frac{dm_2}{\m}\Big)V\Big(\frac{dn_1}{\n}\Big)V\Big(\frac{n_2}{\n}\Big).
\end{align*}
Applying Lemma \ref{lm:poisson-n1n2n3n4} with
\begin{align*}
&(n_1, n_2, n_3, n_4, b) \leftarrow (n_1, m_1, m_2, n_2, -kp/d),\\
&g(n_1, n_2, n_3, n_4) \leftarrow U\Big(\frac{m_1}{\m}\Big)U\Big(\frac{dm_2}{\m}\Big)V\Big(\frac{dn_1}{\n}\Big)V\Big(\frac{n_2}{\n}\Big),
\end{align*}
we have 
\begin{align}
\mathcal{O}(k, d)=\underset{c}{\sum}\frac{V(dc/N)}{c^2}\underset{h_1\in \bZ}{\sum}\ \underset{h_2\in \bZ}{\sum}S(h_1, h_2kp/d; c)\mathfrak{X}(h_1, h_2, -kp/d, c), \label{eq:Q_kd}
\end{align}
where $S(*,*;c)$ is the Kloosterman sum defined by \eqref{eq:kl sum definiton}, and
\begin{align}\label{eq:X-original}
\mathfrak{X}(h_1, h_2, r, c)=\iint V\Big(\frac{y}{\n}\Big)U\Big(\frac{dx}{\m}\Big)U\Big(\frac{xy+r}{c\m}\Big)e\Big(-\frac{xh_1+yh_2}{c}\Big)\ud x\ud y.
\end{align}
The upper bound for $\mathfrak{X}(h_1, h_2, n)$ is given by the following lemma.
\begin{lemma}
For any $a\neq 0, d, A, B\ge 1$, $\max\{1, N/(Qd)\}\ll c\ll N/d$, we have
\begin{align}\label{eq:the first bound for X}
      \mathfrak{X}(h_1, h_2, a, c)\ll_{\varepsilon, A, B} \frac{MNp^{\varepsilon}}{d}\Big(1+\frac{M|h_1|}{QN}\Big)^{-A}\Big(1+\frac{d|h_2|}{Q}\Big)^{-B}.
\end{align}
Moreover, $\mathfrak{X}(h_1, h_2, a, c)=0$ if $ad\le -MN$. Otherwise, we have
\begin{align}\label{eq:the second bound for X}
    \mathfrak{X}(h_1, h_2, a, c)\ll M\log(2Q)\min\Big\{c, \Big(\frac{Nc}{d}\Big)^{1/2}\Big(1+\frac{ad}{MN}\Big)^{3/2}\Big\}.
\end{align}
\end{lemma}

\begin{proof}
    The first bound follows from using the supports of $V(y/N)$ and $U(dx/M)$ and integrating by parts, for which it suffices to take $J=A+B$ in \eqref{eq:Sobolevnorm}. For the second bound, the supports of $U$ and $V$ imply that 
    \begin{align*}
        M/(2Qd)\le x\le M/d,\quad 0<y\le N, \quad 0<xy+a\le cM.
    \end{align*}
Thus the integral vanishes unless $ad>-MN$. Moreover, we have 
\begin{align*}
        -a/N<x\le M/d,\quad -ad/M<y\le N.
\end{align*}
 Hence,
 \[\mathfrak{X}(h_1, h_2, a, c)\ll\frac{MN}{d}\Big(1+\frac{ad}{MN}\Big)^2.\]
On the other hand, for each fixed $x$, the condition $0<xy+a\le cM$ restricts $y$ to an interval of length at most $cM/x$. Thus we also have
\[\mathfrak{X}(h_1, h_2, a, c)\ll Mc\int_{\max\{M/(2Qd), -a/N\}}^{M/d}\frac{\ud x}{x}\ll Mc \log(2Q)\min\Big\{1,\Big(1+\frac{ad}{MN}\Big)\Big\}. \]
 Combining the above two estimates and using $\min\{A, B\}\le \sqrt{AB}$, we complete the proof.
\end{proof}

By \eqref{eq:the first bound for X}, we can truncate the sums over $h_1, h_2$ in (\ref{eq:Q_kd}) up to 
\begin{align}\label{eq:restriction of h1,h2}
    |h_1|\le \frac{QNp^{\delta}}{M},\quad |h_2|\le \frac{Qp^{\delta}}{d}.
\end{align}
with $\delta=\min\{\eta, 2\varepsilon/7\}/20$. Taking $A=B=[200/\delta]+2$ in \eqref{eq:the first bound for X}, we obtain an error term $O(p^{-100})$, for which it suffices to take 
\begin{align}\label{eq:sobolev J-1}
    J=\Big[\frac{400}{\delta}\Big]+10
\end{align}
in \eqref{eq:Sobolevnorm}. Then we divide (\ref{eq:Q_kd}) into four parts, depending on whether $h_1=h_2=0$, exactly one of $h_1$ and $h_2$ is zero, or both $h_1$ and $h_2$ are non-zero. Substituting this decomposition into (\ref{eq:off diag^-}) yields
\begin{align}\label{eq:division of O}
      \mathcal{O}_{\bm U,\bm V}(M, N)=\sum_{i=1}^4 A_i(U, V, M, N)+O(p^{-100}),
\end{align}
where
\begin{align}
&A_1(U, V, M, N)=\underset{k\ge 1}{\sum} \ \underset{d\vert k}{\sum}\underset{c\ge 1}{\sum}\frac{V(dc/N)\varphi(c)}{c^2}\mathfrak{X}(0, 0, -kp/d, c) , \label{eq:A_1}\\
&A_2(U, V, M, N)=\underset{k\ge 1}{\sum} \ \underset{d\vert k}{\sum}\underset{c\ge 1}{\sum}\frac{V(dc/N)}{c^2} \underset{0<\vert h_1\vert\le QNp^\delta/M}{\sum}S(h_1, 0; c)\mathfrak{X}(h_1, 0, -kp/d, c),\notag\\
&A_3(U, V, M, N)=\underset{k\ge 1}{\sum} \ \underset{d\vert k}{\sum}\underset{c\ge 1}{\sum}\frac{V(dc/N)}{c^2}\underset{0<\vert h_2\vert\le Qp^\delta/d}{\sum}\ S(0, h_2kp/d; c)\mathfrak{X}(0, h_2, -kp/d, c),\notag\\
&A_4(U, V, M, N)=\underset{k\ge 1}{\sum} \ \underset{d\vert k}{\sum}\underset{c\ge 1}{\sum}\frac{V(dc/N)}{c^2}\ \underset{\substack{0<\vert h_1\vert\le QNp^\delta/M\\ 0<\vert h_2\vert \le Qp^{\delta}/d}}{\sum}S(h_1, h_2kp/d; c)\mathfrak{X}(h_1, h_2, -kp/d, c).\notag
\end{align}
In the following, we will show that $A_1(U, V, M, N)$ contributes the main term and others contribute error terms.

\subsection{Bounds for $A_i(U, V, M, N)\ (i=2, 3, 4)$}

\begin{proposition}\label{prop:bound for A_2,3}
For $i=2, 3$, we have
\begin{align*}
A_i(U, V, M, N)\ll \frac{QM^2Np^{\varepsilon}}{p}.
\end{align*}
\end{proposition}
\begin{proof} 
We prove the bound for $A_3(U, V, M, N)$ and the argument for $A_2(U, V, M, N)$ is similar. By the supports of $U$ and $V$, we have $kp=m_2n_2-m_1n_1<MN$. Thus, when $MN\le p$, we have $k<1$, contradicting $k\ge 1$. In the remaining range, by using $|S(0,b;n)|\leq (\vert b\vert,n)$ and \eqref{eq:the second bound for X}, we have
\begin{align*}
    A_3(U, V, M, N)&\ll M\log (2Q)\sum_{k\ll MN/p}\sum_{d\mid k}\sum_{0<|h_2|\leq Qp^{\delta}/d}\sum_{c\ll N/d}\frac{(\vert h_2kp/d\vert,c)}{c}.\\
    &\ll Mp^{\varepsilon/2}\sum_{k\ll MN/p}\sum_{d\vert k}\sum_{0<\vert h_2\vert\le Qp^{\delta}/d}\tau(\vert h_2kp/d\vert).
\end{align*}
Since $\tau(\vert h_2kp/d\vert)\le 2\tau(\vert h_2\vert)\tau(\vert k/d\vert)$, we have
\begin{align*}
    A_3(U, V, M, N)&\ll Mp^{\varepsilon/2}\sum_{k\ll MN/p}\sum_{d\mid k}\tau(k/d)\sum_{0<|h_2|\le Qp^{\delta}/d}\tau(\vert h_2\vert)\\
    &\ll QMp^{\varepsilon/2+\delta}\log p\sum_{k\ll MN/p}\tau_3(k)\\
    &\ll \frac{QM^2Np^{\varepsilon}}{p}
\end{align*}
as claimed.
\end{proof}

To estimate $A_4(U, V, M ,N)$, we use a smooth partition of unity, which is given by the following lemma (see \cite[Lemme 2]{Fo85} for instance).

\begin{lemma}\label{lm:unity partition}
For every $\xi>1$, there exists a sequence $(\rho_{l, \xi})_{l\ge 0}$ of smooth functions with support included in $[\xi^{l-1}, \xi^{l+1}]$, such that
\begin{align*}
\sum_{l\geqslant0} \rho_{l, \xi}(x)=1 \ \ \ \text{for all } x\ge 1,
\end{align*}
and 
\begin{align*}
x^j \rho^{(j)}_{l, \xi}(x)\ll_j \xi^j(\xi-1)^{-j} \ \ \ \text{for all } x\ge 1\text{ and }j\ge 0.
\end{align*}
\end{lemma}

For $A_4(U, V, M, N)$, we first change $k\mapsto kd$. 
Throughout this subsection, we apply Lemma \ref{lm:unity partition} with $\xi=2$ and write $\rho_l=\rho_{l,2}$ for simplicity. We put
\[C=2^{l_0},\quad H_1=2^{l_1},\quad H_2=2^{l_2},\quad K=2^{l_3},\]
where $l_i \ (0\le i\le 3)$ are non-negative integers. For each fixed $d$, we insert the smooth partition of unity
\[\sum_{l_0\ge 0}\rho_{l_0}(c)=1,\]
where $(\rho_{l_0})$ is the sequence of smooth functions given in Lemma \ref{lm:unity partition}.
For each $d\geqslant1$ and $l_0\geqslant0,$ define
\begin{align*}
A_{4,d,l_0}=\sum_{\substack{k\ge1
\\kd\ll MN/p}}\sum_{c\asymp C}\frac{\rho_{l_0}(c)V(dc/N)}{c^2}\sum_{\substack{h_1,h_2\neq0\\|h_1|\le QNp^{\delta}/M\\|h_2|\le Qp^{\delta}/d}}\mathfrak{X}(h_1,h_2,-kp,c)S(h_1,kph_2;c),
\end{align*}
where $\mathfrak{X}(h_1,h_2, -kp,c)$ is defined by \eqref{eq:X-original}. Then
\begin{align}\label{eq:relation A4 with dyadic C}
  A_4(U, V, M, N)=\sum_{d\ge 1}\sum_{l_0\ge 0}A_{4,d,l_0}.
\end{align}

We fix one choice of signs of $(h_1, h_2)$. Since there are only finitely many such choices, they don't have any effect on the final estimate. Moreover, by a smooth partition of unity, we may restrict $|h_1|\asymp H_1$, $|h_2|\asymp H_2$ and $k\asymp K$ with
\begin{align}\label{eq:effective ranges}
1\ll H_1\ll \frac{QNp^{\delta}}{M},\qquad 1\ll H_2\ll \frac{Qp^{\delta}}{d},\qquad 1\ll K\ll\frac{MN}{pd}.
\end{align} 
We first focus on $A_{4,d,l_0}$. The first method to estimate $A_{4,d,l_0}$ is to use Weil's bound for each individual Kloosterman sum and then sum over all variables trivially.

\begin{proposition}[The first bound for $A_{4,d,l_0}$]\label{prop:Weil's bound for A4}
\begin{align*}
A_{4,d,l_0}\ll \frac{Q^2MN^2p^{\varepsilon}}{pd^2}\min\Big\{C^{1/2}, \Big(\frac{N}{d}\Big)^{1/2}\Big(1-\frac{p}{MN}\Big)^{3/2}\Big\}.
\end{align*}
\end{proposition}

\begin{proof}
Weil's bound 
\[|S(a,b;c)|\le \tau(c)(a,b,c)^{1/2}c^{1/2}\]
implies, uniformly for nonzero integers $a,b$, that
\begin{align}\label{eq:averaged Weil}
\sum_{c\asymp C}\frac{|S(a,b;c)|}{c^2}\ll C^{-1/2}(C|ab|)^{\varepsilon}.
\end{align}

By the support of $U$ and $V$, we may moreover restrict the summation to $kdp<MN$ and we have $0<1-kdp/(MN)\le 1-p/(MN)$. Hence, by \eqref{eq:the second bound for X} and applying \eqref{eq:averaged Weil} to the $c$-sum with $(a,b)\leftarrow(h_1,kph_2)$ and summing over $k, h_1, h_2$ trivially, we obtain
\begin{align*}
A_{4,d,l_0}&\ll MC^{-1/2}\log(2Q)\frac{QNp^{\delta}}{M}\frac{Qp^{\delta}}{d}\frac{MN}{pd}p^{\varepsilon/2}\min\Big\{C, \Big(\frac{NC}{d}\Big)^{1/2}\Big(1-\frac{p}{MN}\Big)^{3/2}\Big\}\\
&\ll_\varepsilon\frac{Q^2MN^2C^{1/2}p^{\varepsilon}}{pd^2}\min\Big\{C^{1/2}, \Big(\frac{N}{d}\Big)^{1/2}\Big(1-\frac{p}{MN}\Big)^{3/2}\Big\}.
\end{align*}
This proves the proposition.
\end{proof}

The second method is to make use of Kloostermania (Lemma \ref{lm:sums of kl sum average mn 2}). For each fixed pair $(d,l_0)$, we set
\begin{align}\label{eq:lambda definition}
\lambda_{d,l_0}:=\frac{MN}{dC^2}.
\end{align}
Changing variables $x=Mu/d$ and $y=Nv$ in $\mathfrak{X}$, we put
\begin{align}\label{eq:def of alpha_c beta_c}
\alpha_c:=\frac{M}{dc},\qquad \beta_c:=\frac{N}{c},\qquad Z_k(u,v,c):=\frac{Nuv}{dc}-\frac{kp}{cM}.
\end{align}
Define
\begin{align*}
G_{k,d,l_0}(h_1,h_2,c)=&\Big(\frac{C}{c}\Big)^2\rho_{l_0}(c)V\Big(\frac {dc}{N}\Big)\iint U(u)V(v)U(Z_k(u,v,c))e(-\alpha_cuh_1-\beta_cvh_2)\ud u\ud v.
\end{align*}
Then $\lambda_{d,l_0}G_{k,d,l_0}(h_1, h_2, c)=c^{-2}\rho_{l_0}(c)V(dc/N)\mathfrak{X}(h_1,h_2,-kp,c)$. By \eqref{eq:effective ranges}, we have
\begin{align}\label{eq:basic scales}
\alpha_cH_1\ll Q_0,\qquad \beta_cH_2\ll Q_0,\qquad \frac{Kp}{cM}\ll\frac{N}{dC},
\end{align}
where
\begin{align}\label{eq:def of Q0 in kl sum}
    Q_0=\frac{QNp^{\delta}}{dC}.
\end{align}
Since $c\asymp C$ and $V(dc/N)\neq0$, we have $N/(dC)\gg1$, and hence $Q\ll Q_0$. We consider the case $h_1,h_2>0$ and retain the same notation for the corresponding contribution. The other sign choices are handled in the same way. 
We further apply Lemma \ref{lm:unity partition} to $h_1, h_2$ and $k$ with corresponding weights $\rho_{l_1}$, $\rho_{l_2}$ and $\rho_{l_3}$, respectively. We write
\begin{align}\label{eq:A4 after dyadic}
A_4(U, V, M, N)=\sum_d \sum_{l_0}\sum_{l_1, l_2, l_3}\lambda_{d,l_0}A_{l_1, l_2, l_3}(d,C;H_1,H_2,K),
\end{align}
where
\begin{align*}
 A_{l_1, l_2, l_3}(d,C; H_1,H_2,K)=\sum_{\substack{h_1\le QNp^{\delta}/M\\ h_2\le Qp^{\delta}/d\\ k\ll MN/pd}}\rho_{l_1}(h_1)\rho_{l_2}(h_2)\rho_{l_3}(k)\sum_{c\asymp C}G_{k,d,l_0}(h_1,h_2,c)S(h_1,kph_2;c).
\end{align*}
We choose a fixed $\psi\in \cC_c^{\infty}((0,\infty))$ supported on $[1/8,8]$ such that $0\le \psi\le 1$ and $\psi=1$ on $[1/4,4]$. For fixed $u, v$, we set
\begin{align*}
A_{u}(h_1,c):=&\Big(\frac{C}{c}\Big)^2\rho_{l_0}(c)V\Big(\frac{dc}{N}\Big)e(-\alpha_cuh_1),\\
B_{u,v}(h_2,k,c):=&\psi\Big(\frac{c}{C}\Big)\rho_{l_2}(h_2)\rho_{l_3}(k)U(Z_k(u,v,c))e(-\beta_cvh_2).
\end{align*}
Since $\psi(c/C)\rho_{l_0}(c)=\rho_{l_0}(c)$, we have
\begin{align}\label{eq:AB factorization}
\rho_{l_2}(h_2)\rho_{l_3}(k)G_{k,d,l_0}(h_1,h_2,c)=\iint U(u)V(v)A_{u}(h_1,c)B_{u,v}(h_2,k,c)\ud u\ud v.
\end{align}

\begin{lemma}\label{lm:A derivatives}
For any integers $a,r\ge0$, we have
\begin{align*}
\partial_{h_1}^{a}\partial_c^{r}A_{u}(h_1,c)\ll_{a,r}\Big(\frac{Q_0}{H_1}\Big)^{a}\Big(\frac{Q_0}{C}\Big)^r,
\end{align*}
uniformly for $h_1\asymp H_1$ and $u$ in the fixed support of $U$, where $Q_0$ is defined by \eqref{eq:def of Q0 in kl sum}.
\end{lemma}

\begin{proof}
Differentiating with $h_1$, we have
\begin{align*}
    \partial_{h_1}^a A_u(h_1,c)=(-2\pi i u)^a\Big(\frac{C}{c}\Big)^2\rho_{l_0}(c)V(dc/N)\alpha_c^a e(-\alpha_cuh_1)\ll_a \Big(\frac{Q_0}{H_1}\Big)^{a},
\end{align*}
since $\alpha_cH_1\ll Q_0$ by \eqref{eq:basic scales}. Moreover, since $\alpha_c=M/(dc)$ and $c\asymp C$ on the support, for any $j\ge0$, we have
\begin{align}\label{eq:partial in A 1}
    \partial_c^j(\alpha_c^a)\ll_{a,j} \alpha_c^a C^{-j}\ll_{a,j}\Big(\frac{Q_0}{H_1}\Big)^a C^{-j}.
\end{align}
On the other hand, we have
\begin{align}\label{eq:partial in A 2}
\partial_c^j
 \Big(\Big(\frac{C}{c}\Big)^2\rho_{l_0}(c)V(dc/N)\Big)
 \ll_j\Big(\frac{Q}{C}\Big)^j, \quad \partial_c^j e(-\alpha_cuh_1)
 \ll_j\Big(\frac{Q_0}{C}\Big)^j.
\end{align}
The lemma follows by applying Leibniz's rule to the three factors and using \eqref{eq:partial in A 1} and \eqref{eq:partial in A 2}, for which it suffices to take $J=r$ in \eqref{eq:Sobolevnorm}. 
\end{proof}

We will group $h_2$ and $k$ through $l=kh_2$ and apply Lemma \ref{lm:sums of kl sum average mn 2} to $h_1$ and $l$. To do so, we separate the $c$-dependence of the factor involving $h_2$ and $k$ by Fourier inversion.  For fixed $u,v$, define the Fourier transform in $c$ by
\begin{align*}
\mathcal K_{u,v}(\tau;h_2,k):=\int_{\bR}B_{u,v}(h_2,k,c)e(-c\tau)\ud c.
\end{align*}
By Fourier inversion,
\begin{align}\label{eq:K inversion}
B_{u,v}(h_2,k,c)=\int_{\bR}\mathcal K_{u,v}(\tau;h_2,k)e(c\tau)\ud\tau.
\end{align}

\begin{lemma}\label{lm:short fourier decay}
Let $Q_0$ be defined by \eqref{eq:def of Q0 in kl sum}. Then, for any fixed integer $r\ge0$, we have
\begin{align}\label{eq:B t derivatives}
\partial_c^rB_{u,v}(h_2,k,c)\ll_r\Big(\frac{Q_0}{C}\Big)^r.
\end{align}
Moreover, 
\begin{align}\label{eq:K decay}
\int_{\bR}\Big(1+\frac{C|\tau|}{Q_0}\Big)^6|\mathcal K_{u,v}(\tau;h_2,k)|^2\ud \tau\ll C.
\end{align}
\end{lemma}

\begin{proof}
On the support of $\psi(c/C)$, by \eqref{eq:def of alpha_c beta_c} and \eqref{eq:basic scales}, for any integer $j\ge1$, we have
\begin{align*}
    \partial_c^j\beta_{c}\ll_j\frac{\beta_{c}}{c^j},\quad h_2\partial_c^j\beta_{c}\ll_q Q_0C^{-j},
\end{align*}
since $h_2\asymp H_2$ and $\beta_cH_2\ll Q_0$. It follows that
\[\partial_c^re(-\beta_{c}vh_2)\ll_r (Q_0/C)^r.\]
Similarly, we have $\partial_c^jZ_k=(-1)^jj!Z_kc^{-j}\ll_j C^{-j}$ when $U^{(j)}(Z_k)\neq 0$. Hence,
\begin{align*}
\partial_c^r U(Z_k)=\sum_{\substack{m_1,\cdots,m_r\ge 0\\m_1+2m_2+\cdots+rm_r=r}}\frac{r!}{m_1!\cdots m_r!}U^{(m)}(Z_k)\prod_{q=1}^r
\Big(\frac{\partial_c^q Z_k}{q!}\Big)^{m_q}\ll_r Q^m\prod_{q=1}^rC^{-qm_q}\ll (Q/C)^r,
\end{align*}
where $m=m_1+\cdots+m_r$. Combining these estimates with $\partial_c^j\psi(c/C)\ll_j C^{-j}$ and using Leibniz's rule, we get \eqref{eq:B t derivatives}, for which it suffies to take $J=r$ in \eqref{eq:Sobolevnorm}. Consequently, we have
\begin{align*}
    \int_{\bR}|B_{u,v}(h_2,k,c)|^2\ud c\ll C,
\end{align*}
and
\begin{align*}
    \int_{\bR}|\partial_c^3B_{u,v}(h_2,k,c)|^2\ud c\ll C(Q_0/C)^6.
\end{align*}
Both bounds follow from \eqref{eq:B t derivatives}, since $B_{u, v}$ and its $c$-derivatives are supported in an interval of length $O(C)$. Applying Plancherel's identity, we have
\begin{align}\label{eq:second moment K 1}
     \int_{\bR}|\mathcal K_{u,v}(\tau;h_2,k)|^2\ud \tau\ll C,
\end{align}
and
\begin{align}\label{eq:second moment K 2}
    \int_{\bR}|\tau|^6\mathcal K_{u,v}(\tau;h_2,k)|^2\ud \tau=(2\pi)^{-6}\int_{\bR}|\partial_c^3B_{u,v}(h_2,k,c)|^2\ud c\ll C(Q_0/C)^6.
\end{align}
Combining \eqref{eq:second moment K 1} and \eqref{eq:second moment K 2}, we have
\begin{align*}
    \int_{\bR}\Big(1+\frac{C|\tau|}{Q_0}\Big)^6|\mathcal K_{u,v}(\tau;h_2,k)|^2\ud \tau\ll C+\Big(\frac{C}{Q_0}\Big)^6C\Big(\frac{Q_0}{C}\Big)^6\ll C.
\end{align*}
This proves \eqref{eq:K decay} and the implied constant is absolute, since it suffices to take $J=3$ in \eqref{eq:Sobolevnorm}. This completes the proof.
\end{proof}

Put $\Lambda_0=KH_2$ and define
\begin{align}
a_{h_1}:=&\rho_{l_1}(h_1)\mathbf 1_{1\le h_1\le QNp^{\delta}/M},\notag\\
b_l(\tau):=&\sum_{\substack{1\le k\le MN/(pd)\\\ 1\le h_2\le Qp^{\delta}/d\\kh_2=l}}\mathcal K_{u,v}(\tau;h_2,k).\label{eq:b tau definition}
\end{align}
By \eqref{eq:K decay} and Cauchy--Schwarz inequality, we have
\begin{align}\label{eq:a b norms}
\Vert a\Vert_2^2\ll H_1,\qquad
\int_{\bR}\Big(1+\frac{C|\tau|}{Q_0}\Big)^6\Vert b_l(\tau)\Vert_2^2\ud \tau\ll C\Lambda_0p^{\varepsilon}.
\end{align}
Recall that the function $\psi$ introduced before \eqref{eq:AB factorization} is identically $1$ on $[1/4, 4]$. We define
\begin{align*}
g_{u,\tau}(h_1,l,c):=\psi\Big(\frac{h_1}{H_1}\Big)\psi\Big(\frac{l}{\Lambda_0}\Big)A_{u}(h_1,c)e(c\tau).
\end{align*}
Thus
\[\psi\Big(\frac{h_1}{H_1}\Big)\psi\Big(\frac{l}{\Lambda_0}\Big)a_{h_1}b_l(\tau)=a_{h_1}b_l(\tau).\]
By \eqref{eq:A4 after dyadic}, \eqref{eq:AB factorization} and \eqref{eq:K inversion}, for fixed $u,v,\tau$, it remains to estimate
\begin{align*}
\sum_{h_1}\sum_{l}a_{h_1}b_l(\tau)\sum_c g_{u,\tau}(h_1,l,c)S(h_1,\pm pl;c).
\end{align*}
For $0\leq v_1,v_2,v_3\le2$, Lemma \ref{lm:A derivatives} gives
\begin{align*}
\Big|\frac{\partial^{v_1+v_2+v_3}}{\partial h_1^{v_1}\partial l^{v_2}\partial c^{v_3}}g_{u,\tau}(h_1,l,c)\Big|\ll \Big(\frac{Q_0}{H_1}\Big)^{v_1}\Lambda_0^{-v_2}\Big(\frac{Q_0}{C}\Big)^{v_3}\Big(1+\frac{C|\tau|}{Q_0}\Big)^{v_3}.
\end{align*}
Indeed, the $l$-derivatives act only on $\psi(l/\Lambda_0)$ and
\[|\partial_c^r e(c\tau)|=(2\pi|\tau|)^r\ll\Big(1+\frac{|\tau| C}{Q_0}\Big)^r\Big(\frac{Q_0}{C}\Big)^r.\]
Now the normalized weight function
\begin{align}\label{eq:g normalized}
g_{u,\tau}^*:=\Big(1+\frac{C|\tau|}{Q_0}\Big)^{-2}g_{u,\tau}
\end{align}
satisfies precisely the derivative bounds of Lemma \ref{lm:sums of kl sum average mn 2} with $(M,N)=(H_1,\Lambda_0)$ and $(Q_1, Q_2, Q_3)=(Q_0, 1, Q_0)$.

\begin{proposition}[The second bound for $A_{4,d,l_0}$]\label{prop:spectral bound for A4}
\begin{align*}
A_{4,d,l_0}\ll_{\varepsilon} p^{\theta+\varepsilon}\Big(\frac{Q^4MN}{d\sqrt{p}}\Big(\frac{N}{dC}\Big)^4+\frac{Q^{7/2}(MN)^{3/2}}{pd^2}\Big(\frac{N}{dC}\Big)^3\Big).
\end{align*}
\end{proposition}

\begin{proof}
To use Lemma \ref{lm:sums of kl sum average mn 2}, we take
\begin{align*}
&m=h_1,\qquad n=l,\qquad r=p,\qquad M=H_1,\qquad N=\Lambda_0,\\
&Q_1=Q_0, \qquad Q_2=1, \qquad Q_3=Q_0,\\
&\varpi:=\max\left\{C^2Q_0^{3/2},\ CQ_0\sqrt{pH_1\Lambda_0},\ pH_1\Lambda_0\right\},\\
&b_q^{[a]}(\tau):=b_{p^aq}(\tau)\mathbf 1_{(q,p)=1},
\end{align*}
where $b_{l}(\tau)$ is defined by \eqref{eq:b tau definition}. The same argument as in (\ref{eq:a b norms}), restricted to $l=p^a q$, gives
\begin{align}\label{eq:p layer norm}
\int_{\bR}\Big(1+\frac{C\vert\tau\vert}{Q_0}\Big)^6\Vert b^{[a]}(\tau)\Vert_2^2\ud \tau\ll \frac{C\Lambda_0}{p^a}p^{\varepsilon}.
\end{align}

Applying Lemma \ref{lm:sums of kl sum average mn 2} to the normalized weight function \eqref{eq:g normalized}, we get 
\begin{align*}
\sum_{h_1}&\sum_{l}a_{h_1}b_l(\tau)\sum_c g_{u,\tau}(h_1,l,c)S(h_1,pl;c)\notag\\
&\ll p^{\theta+\varepsilon}Q_0^{3/2}\Big(1+\frac{C|\tau|}{Q_0}
\Big)^2\Big(\frac{H_1(\varpi+C^2H_1)}{C^2Q_0^2+pH_1\Lambda_0}\sum_{a\geq0}p^{2a\theta}
\Big(\varpi+\frac{C^2\Lambda_0}{p^a}\Big)\Vert b^{[a]}(\tau)\Vert_2^2\Big)^{1/2}.
\end{align*}
Integrating this bound over $\tau$, we apply Cauchy--Schwarz inequality to obtain
\begin{align*}
    \int_{\bR}&\Big(1+\frac{C\vert\tau\vert}{Q_0}\Big)^2\Big(\sum_{a\geq0}p^{2a\theta}
\Big(\varpi+\frac{C^2\Lambda_0}{p^a}\Big)\Vert b^{[a]}(\tau)\Vert_2^2\Big)^{1/2}\ud\tau\\
&\le \Big( \int_{\bR}\Big(1+\frac{C\vert\tau\vert}{Q_0}\Big)^{-2}\ud\tau\Big)^{1/2}\Big(\int_{\bR}\Big(1+\frac{C\vert\tau\vert}{Q_0}\Big)^6\sum_{a\geq0}p^{2a\theta}
\Big(\varpi+\frac{C^2\Lambda_0}{p^a}\Big)\Vert b^{[a]}(\tau)\Vert_2^2\ud\tau\Big)^{1/2}\\
&\ll\Big(\frac{Q_0}{C}\Big)^{1/2}\Big(C\Lambda_0p^{\varepsilon}\sum_{a\geq0}(\varpi p^{a(2\theta-1)}+C^2\Lambda_0p^{a(2\theta-2)})\Big)^{1/2}\\
&\ll  \sqrt{Q_0\Lambda_0p^{\varepsilon}(\varpi+C^2\Lambda_0)},
\end{align*}
where, in the third step, we used \eqref{eq:p layer norm} and the convergence of the geometric series, since $2\theta<1$. Finally, the integral of $U(u)V(v)$ only contributes a bounded constant, so we obtain
\begin{align}\label{eq:block after LS}
A_{l_1, l_2, l_3}(d, C; H_1,H_2,K)\ll p^{\theta+\varepsilon}Q_0^2\mathcal{L}_{H_1,\Lambda_0},
\end{align}
where 
\begin{align*}
\mathcal{L}^2_{H_1,\Lambda_0}=\frac{H_1\Lambda_0(\varpi+C^2H_1)(\varpi+C^2\Lambda_0)}{C^2Q_0^2+pH_1\Lambda_0}.
\end{align*}

To simplify the upper bound, by \eqref{eq:effective ranges} and $\Lambda_0\asymp H_2K$, we have
\[pH_1\Lambda_0\ll C^2Q_0^2,\qquad C^2H_1\ll\varpi,\qquad H_1\Lambda_0\ll\frac{C^2Q_0^2}{p}.\]
Moreover, by the definition of $\varpi$, we have 
\begin{align*}
    \frac{\varpi}{C^2Q_0^2+pH_1\Lambda_0}\ll 1,\quad \frac{\varpi^2}{C^2Q_0^2+pH_1\Lambda_0}\ll C^2Q_0+pH_1\Lambda_0.
\end{align*}
Consequently, 
\begin{align*}
\mathcal{L}_{H_1,\Lambda_0}^2\ll H_1\Lambda_0(C^2Q_0+pH_1\Lambda_0+C^2\Lambda_0)\ll\Big(\frac{C^4Q_0^4}{p}+\frac{C^4Q_0^2\Lambda_0}{p}\Big).
\end{align*}
By \eqref{eq:lambda definition}, \eqref{eq:def of Q0 in kl sum} and \eqref{eq:block after LS}, we get
\begin{align*}
    \lambda_{d,l_0}A_{l_1, l_2, l_3}(d,C;H_1,H_2,K)&\ll p^{\theta+\varepsilon}\frac{MN}{d}\Big(\frac{Q_0^4}{\sqrt{p}}+Q_0^3\sqrt{\frac{\Lambda_0}{p}}\Big)\\
    &\ll p^{\theta+\varepsilon}\Big(\frac{Q^4MN}{d\sqrt{p}}\Big(\frac{N}{dC}\Big)^4+\frac{Q^{7/2}(MN)^{3/2}}{pd^2}\Big(\frac{N}{dC}\Big)^3\Big).
\end{align*}
Summing over $l_1, l_2, l_3$ and over the four possible choices of signs of $h_1$, $h_2$, we obtain the desired bound. The implied constant depends at most on $(\varepsilon, \eta)$, since it suffices to take $J=3$ in \eqref{eq:Sobolevnorm}.
\end{proof}

\begin{proposition}[A mixed bound for $A_4(U, V, M, N)$]\label{prop:mixed bound}
    For any $\varepsilon>0$, we have
\begin{align}\label{eq:mix bound for A4}
A_4(U,V,M,N)\ll_\varepsilon p^\varepsilon \min&\bigg\{
\frac{Q^2MN^{5/2}}{p}\Big(1-\frac{p}{MN}\Big)^{3/2},\frac{Q^8MN}{p^{1/2-\theta}}+\frac{Q^{13/2}(MN)^{3/2}}{p^{1-\theta}}, \\
&\ \ \frac{Q^{20/9}MN^{7/3}}{p^{17/18-\theta/9}}+\frac{Q^{31/14}M^{15/14}N^{33/14}}
{p^{1-\theta/7}}\bigg\}.\notag
\end{align}
\end{proposition}

\begin{proof}
Taking the second term in the minimum in Proposition \ref{prop:Weil's bound for A4}, we have
\begin{align*}
    A_{4,d,l_0}\ll_{\varepsilon}\frac{Q^2MN^{5/2}p^{\varepsilon}}{pd^{5/2}}\Big(1-\frac{p}{MN}\Big)^{3/2}.
\end{align*}
Summing over $d$ and $l_0$, we obtain the first bound in \eqref{eq:mix bound for A4}. To derive the remaining two bounds, we combine the first bound in  Proposition \ref{prop:Weil's bound for A4} with Proposition \ref{prop:spectral bound for A4}, obtaining
\begin{align*}
A_{4,d,l_0}\ll_\varepsilon p^\varepsilon
\min\bigg\{\frac{Q^2MN^2C^{1/2}}{pd^2},p^\theta\Big(\frac{Q^4MN}{d\sqrt p}
\Big(\frac{N}{dC}\Big)^4+\frac{Q^{7/2}(MN)^{3/2}}{pd^2}\Big(\frac{N}{dC}\Big)^3\Big)
\bigg\}.
\end{align*}
To balance the two estimates, we put
\begin{align*}
    C_d^*:=\max\Big\{\frac{p^{(1+2\theta)/9}Q^{4/9}N^{2/3}}{d^{2/3}}, \frac{p^{2\theta/7}Q^{3/7}M^{1/7}N^{5/7}}{d^{6/7}}
\Big\}.
\end{align*}
It follows that Proposition \ref{prop:Weil's bound for A4} is preferable for $C\le C_d^*$, whereas Proposition \ref{prop:spectral bound for A4} is preferable for $C>C_d^*$. Recall that the support of $V(dc/N)$ gives $N/(Qd)\ll C\ll N/d$. Thus it's natural to consider the following three cases and combine them together to obtain the final bound.

\textbf{Case 1. $C_d^*\ll N/(Qd)$.} In this case, we only apply the spectral estimate. By Proposition \ref{prop:spectral bound for A4}, we have
\begin{align*}
\sum_{l_0}A_{4,d,l_0}\ll_\varepsilon p^{\theta+\varepsilon}
\Big(\frac{Q^8MN}{dp^{1/2}}+\frac{Q^{13/2}(MN)^{3/2}}{pd^2}\Big).
\end{align*}

\textbf{Case 2. $C_d^*\gg N/d$.} In this case, we only apply Proposition \ref{prop:Weil's bound for A4}. We have
\begin{align*}
\sum_{l_0}A_{4,d,l_0}\ll_\varepsilon p^\varepsilon\frac{Q^2MN^{5/2}}{pd^{5/2}}.
\end{align*}

\textbf{Case 3. $N/(Qd)\ll C_d^*\ll N/d$}. We apply Proposition \ref{prop:Weil's bound for A4} for $2^{l_0}\ll C_d^*$ and Proposition \ref{prop:spectral bound for A4} for $2^{l_0}\gg C_d^*$. Consequently,
\begin{align*}
\sum_{l_0}A_{4,d,l_0}&\ll_\varepsilon p^\varepsilon\Big(\sum_{2^{l_0}\le C_d^*}\frac{Q^2MN^2C^{1/2}}{pd^2}+p^\theta\sum_{2^{l_0}\ge C_d^*}\bigg\{\frac{Q^4MN}{d\sqrt p}\Big(\frac{N}{dC}\Big)^4+\frac{Q^{7/2}(MN)^{3/2}}{pd^2}
\Big(\frac{N}{dC}\Big)^3\bigg\}\Big)\\
&\ll_{\varepsilon}p^{\varepsilon}\frac{Q^2MN^2(C_d^*)^{1/2}}{pd^2}\\
&\ll_\varepsilon p^\varepsilon\Big(\frac{Q^{20/9}MN^{7/3}}{p^{17/18-\theta/9}d^{7/3}}+\frac{Q^{31/14}M^{15/14}N^{33/14}}{p^{1-\theta/7}d^{17/7}}\Big).
\end{align*}

Finally, summing each of the three bounds over $d$ and absorbing the factor $\log p$ into $p^{\varepsilon}$, we obtain the desired bound by \eqref{eq:relation A4 with dyadic C}.
\end{proof}

Combining \eqref{eq:division of O} and Propositions \ref{prop:bound for A_2,3} and \ref{prop:mixed bound}, we have
\begin{align}\label{eq:relation O and A1}
    \mathcal{O}_{\bm U, \bm V}(M, N)=A_1(U, V, M, N)+O(E_2(M, N)),
\end{align}
where
\begin{align}\label{eq:error term E2}
    E_2(M, N)=p^{\varepsilon}\bigg(\frac{QM^2N}{p}+&\min\bigg\{
\frac{Q^2MN^{5/2}}{p}\Big(1-\frac{p}{MN}\Big)^{3/2}, \frac{Q^8MN}{p^{1/2-\theta}}+\frac{Q^{13/2}(MN)^{3/2}}{p^{1-\theta}}\\
& \ \ \ \ \ \ \ \ \frac{Q^{20/9}MN^{7/3}}{p^{17/18-\theta/9}}+\frac{Q^{31/14}M^{15/14}N^{33/14}}
{p^{1-\theta/7}}\bigg\}\bigg),\notag
\end{align}
with $\theta=0$ or $\theta=7/64$ depending on whether one assumes the generalized Ramanujan conjecture for Maass forms of $SL_2(\bZ)$ or not.

\subsection{The asymptotic formula of $A_1(U, V, M, N)$}
We begin with the representation (\ref{eq:A_1}) for $A_1(U, V, M, N)$. Firstly, we apply Mellin inversions to $V(dn/N)$ and $U((xy+a)/(nM))$ in $\mathfrak{X}(0, 0, a, n)$, taking contours with $\Re s=1+100\llll^{-1}$ and $\Re v=-10\llll^{-1}$, respectively. Then we change the variables $x\to xM/d$ and $y\to y\n$ to get
\begin{align*}
A_1(U, V, M, N)
&=\frac{MN}{(2\pi i)^2}\underset{k\ge 1}{\sum} \ \underset{\substack{d\vert k}}{\sum} \underset{n\ge 1}{\sum} \frac{\varphi(n)}{dn^{2}}\underset{xy>kp/(MN)}{\iint}U(x)V(y)\ud x\ud y\\
&\ \ \ \ \times\iint\widetilde{V}(s)\widetilde{U}(v) \Big(\frac{dn}{N}\Big)^{-s} \Big(\frac{xy\n}{nd}-\frac{kp}{dn\m}\Big)^{-v}\ud s\ud v.
\end{align*}
Using the identities
\begin{align*}
&\underset{d\vert k}{\sum}\frac{1}{d^{1+s-v}}=\sigma_{-1-s+v}(k),\ \ \ \underset{n\ge 1}{\sum} \frac{\varphi(n)}{n^{2+s-v}}=\frac{\zeta(1+s-v)}{\zeta(2+s-v)},
\end{align*}
we further have
\begin{align}
\label{eq:transformation A_2^+}
A_1(U, V, M, N)
&=\frac{MN}{(2\pi i)^2}\iint_{\bR^2} U(x)V(y)\ud x\ud y\iint \widetilde{V}(s)\widetilde{U}(v) N^{s-v}(xy)^{-v}\frac{\zeta(1+s-v)}{\zeta(2+s-v)} \notag\\
&\ \ \ \ \times \underset{\substack{k\ge 1\\kp<MNxy}}{\sum}\sigma_{-1-s+v}(k)\Big(1-\frac{kp}{\m\n xy}\Big)^{-v}  \ud s\ud v. 
\end{align}
In order to separate variables, we use the following formula from \cite[(17.43.22)]{GR07}:
\begin{align}\label{eq:1-x}
(1-x)^{-b}H(1-x)=\frac{1}{2\pi i}\int_{(r)}\frac{\Gamma(r)\Gamma(1-b)}{\Gamma(1-b+r)}x^{-r}\ud r,
\end{align}
where $H(x)$ is the Heaviside step function and (\ref{eq:1-x}) is valid for $\Re r>0$ and $\Re b<1$. Using Stirling's approximation, we have
\[\frac{\Gamma(r)\Gamma(1-b)}{\Gamma(1-b+r)}\ll (1+\vert \Im r\vert)^{\Re b-1}, \]
where the implied constant depends polynomially on $b$, but it is harmless in our problem.

Applying (\ref{eq:1-x}) with $\Re r=1+\llll^{-1}$ and $b=v$, we rewrite (\ref{eq:transformation A_2^+}) as
\begin{align}
A_1(U, V, M, N)
&=\frac{MN}{(2\pi i)^3} \iint_{\bR^2} U(x)V(y)\ud x\ud y\iint\widetilde{V}(s)\widetilde{U}(v) N^{s-v}(xy)^{-v}\frac{\zeta(1+s-v)}{\zeta(2+s-v)}\nonumber\\
&\ \ \ \ \times \underset{k\ge 1}{\sum}\sigma_{-1-s+v}(k)\ud s\ud v\int\frac{\Gamma(r)\Gamma(1-v)}{\Gamma(1-v+r)}\Big(\frac{kp}{\m\n xy}\Big)^{-r}\ud r\nonumber\\
&=\frac{MN}{(2\pi i)^3}\iint_{\bR^2}\ud x\ud y\iiint T(x, y, s, v)Z(s, r, v)G(r, v)\frac{M^r\n^{s+r-v}}{(xy)^{v-r}p^r}\ud r \ud s\ud v,\label{eq:A_1 integral representation}
\end{align}
where 
\begin{align}
& \Re v=-10\llll^{-1}, \ \Re r=1+\llll^{-1}, \ \Re s=1+100\llll^{-1},\label{eq:vertical line define begin in sec 5}\\
&T(x, y, s, v)=U(x)V(y)\widetilde{V}(s)\widetilde{U}(v),\notag\\
&G(r, v)=\frac{\Gamma(r)\Gamma(1-v)}{\Gamma(1-v+r)},\notag\\
&Z(s, r, v)=\frac{\zeta(1+s+r-v)\zeta(r)\zeta(1+s-v)}{\zeta(2+s-v)}\notag.
\end{align}

In the following, we use (\ref{eq:A_1 integral representation}) to analyze the asymptotic behavior of $A_1(U, V, M, N)$. 

\begin{proposition}\label{prop:asymp of A_2+}
\[A_1(U, V, M, N)=\mathscr{R}+O_{\varepsilon}(QM^2Np^{-1+\varepsilon}),\]
where
\begin{align}\label{eq:representation of R}
&\mathscr{R}=\frac{\m\n}{(2\pi i)^2}\iint_{\bR^2}\ud x\ud y\iint T(x, y, v, v)G(r, v)\frac{\zeta(1+r)\zeta(r)\m^r\n^r}{\zeta(2)(xy)^{v-r}p^r}\ud v\ud r,
\end{align}
where the innermost integrals are over the vertical lines defined by \eqref{eq:vertical line define begin in sec 5}.
\end{proposition}
\begin{proof}
We move the $s$-line of integration in (\ref{eq:A_1 integral representation}) from $\Re s=1+100\llll^{-1}$ to $\Re s=-1+20\llll^{-1}$, passing a pole of $\zeta(1+s-v)$ at $s=v$. Let $\mathscr{R}$ be the contribution from the pole and $\mathscr{D}_{new}$ the integral on the new line of integration. Thus we have
\[A_1=\mathscr{R}+\mathscr{D}_{new}.\]
For $\mathscr{D}_{new}$, after integrating over $x$ and $y$, we have
\begin{align*}
\mathscr{D}_{new}=\frac{\m\n}{(2\pi i)^3}\iint \widetilde{V}(1+r-v)&\widetilde{U}(1+r-v)\widetilde{U}(v)G(r, v)\ud r \ud v\int\widetilde{V}(s)Z(s, r, v)\frac{\m^r\n^{s+r-v}}{p^r}\ud s.
\end{align*}
We first bound the integral over $s$. Applying Lemma \ref{lm:zeta} to $Z(s, r, v)$, we have
\begin{align*}
Z(s, r, v)&\ll \llll^2 (1+\vert \Im (s-v)\vert)^{1/2}\log(2+\vert \Im r\vert)\log(2+\vert\Im(s+r-v)\vert)\log(2+\vert\Im(s-v)\vert).
\end{align*}
We also apply (\ref{eq:rapid decay of mellin}) with $A=2$ to $\widetilde{V}(s)$, giving
\begin{align*}
    \int_{(s)}\widetilde{V}(s)Z(s, r, v)\frac{\m^r\n^{s+r-v}}{p^r}\ud s\ll \frac{QM\llll^2}{p}(1+|\Im v|)^{1/2}\log^3(2+|\Im r|+|\Im v|).
\end{align*}
For the integral over $r$ and $v$, by Stirling's formula, 
\[G(r, v)\ll \frac{(1+\vert\Im r|)^{1/2+1/\llll}(1+|\Im v|)^{1/2+10/\llll}}{(1+|\Im(r-v)|)^{3/2+11/\llll}}\exp\Big(-\frac{\pi}{2}(|\Im r|+|\Im v|-|\Im(r-v|)\Big).\]
We apply (\ref{eq:rapid decay of mellin}) with $A=1$ to the remaining Mellin transforms, and use $\widetilde{U}(v)\ll Q^{10/\llll}|v|^{-1}\ll\llll(1+|\Im v|)^{-1}$ to get
\begin{align*}
\mathscr{D}_{new}
&\ll\frac{Q\m^2N\llll^3}{p}\iint\frac{(1+|\Im r|)^{1/2+1/\llll}(1+|\Im v|)^{10/\llll}}{(1+|\Im(r-v)|)^{7/2+11/\llll}}\\
&\ \ \ \ \times\log^3(2+|\Im r|+|\Im v|)\exp\Big(-\frac{\pi}{2}(|\Im r|+|\Im v|-|\Im(r-v|)\Big)|\ud r||\ud v|.
\end{align*}
Since the integral above converges absolutely, we obtain 
\[\mathscr{D}_{new}\ll \frac{QM^2N\llll^{3}}{p}\ll_{\varepsilon} QM^2Np^{-1+\varepsilon}.\]
The implied constant depends at most on $\varepsilon$, since it suffices to take $J=2$ in \eqref{eq:Sobolevnorm}.
\end{proof}

Now we can describe the asymptotic behavior of $\mathscr{R}$, which plays an important role in proving the asymptotic formula for $\fS_{U, V}(M, N)$.

\begin{proposition}\label{prop:R+}Let $q=MN/p$ and let $\mathscr{R}$ be defined by \eqref{eq:representation of R}. Then
\[\mathscr{R}=\mathscr{R}_{1}+\mathscr{R}_{0}+\mathscr{R}_{-1}+\widetilde{\mathscr{R}},\]
where
\begin{align}
&\mathscr{R}_{1}=c_3^*(U, V; q)\frac{(MN)^2}{p},\notag\\
&\mathscr{R}_{0}=-\frac{1}{2}\Big((\log 2\pi q) c_1^{*}(U, V; q)+c_{24}^*(U, V; q)-c_4^*(U, V; q)\Big)\m\n,\notag\\
&\mathscr{R}_{-1}=c_7^*(U, V; q)p,\label{eq:R_-1}\\
&\widetilde{\mathscr{R}}=c_5^*(U, V; q)MN,\notag
\end{align}
with Euler's constant $\gamma$ and 
\begin{align}
&c_1^*(U, V; q)=\frac{1}{\zeta(2)}\underset{xyz>q^{-1}}{\iiint} U(z)U(xz)V(y)V(xy)\ud x \ud y\ud z,\label{eq:c1*}\\
&c_{24}^*(U, V; q)=\frac{1}{\zeta(2)}\underset{xyz>q^{-1}}{\iiint} U(z)U(xz)V(y)V(xy)\log (xyz)\ud x \ud y\ud z,\label{eq:c24*}\\
&c_3^*(U, V; q)= \underset{\substack{xy>zw\\xy>q^{-1}}}{\iiiint}U(x)V(y)U(z)V(w) \ud x\ud y\ud z\ud w,\notag\\
&c_4^{*}(U, V; q)=\frac{1}{2\pi\zeta(2) i} \underset{xy>q^{-1}}{\iint}\ud x\ud y\int T(x, y, v, v)\frac{\Gamma'(1-v)}{(xy)^v\Gamma(1-v)}
\ud v,\notag\\
&c_5^*(U, V; q)=\frac{1}{\zeta(2)(2\pi i)^2}\underset{xy>q^{-1}}{\iint}\ud x\ud y\int T(x, y, v ,v)\ud v\int G(r, v)\frac{\zeta(1+r)\zeta(r)q^r}{(xy)^{v-r}}\ud r,\notag\\
&c_7^{*}(U, V; q)=\frac{\zeta(0)\zeta(-1)}{2\zeta(2)\pi i}\underset{xy>q^{-1}}{\iint}\ud x\ud y\int T(x, y, v, v)\frac{v}{(xy)^{v+1}}\ud v,\notag
\end{align}
where the complex integrals are over the vertical lines $\Re v=-10$ and $\Re r=-1-\varepsilon$.
\end{proposition}

\begin{proof}
We handle $\mathscr{R}$ by using different methods depending on whether $xyq>1$ or $xyq<1$. The boundary $xyq=1$ has measure zero and does not affect the integral.

\textbf{Case 1:} $xyq>1$.
Firstly, we move the $v$-line of integration in (\ref{eq:representation of R}) from $\Re v=-10\llll^{-1}$ to $\Re v=-10$ without crossing any poles of the integrands. Then we move the $r$-line of integration from $\Re r=1+\llll^{-1}$ to $\Re r=-1-\varepsilon$ with $0<\varepsilon<1$. We pass the three poles of the integrands at $r=1$, $r=0$ and $r=-1$ and we denote these residues by $\mathscr{R}_{1}, \mathscr{R}_{0}, \mathscr{R}_{-1}$, respectively. Let $\widetilde{\mathscr{R}}$ be the new line of integration. In case 2, we will show that the region $xyq<1$ contributes zero. Hence,
\[\mathscr{R}=\mathscr{R}_{1}+\mathscr{R}_{0}+\mathscr{R}_{-1}+\widetilde{\mathscr{R}}.\]

The residue at $r=1$ gives
\begin{align*}
\mathscr{R}_{1}=\frac{(MN)^2}{2\pi ip} \underset{xy>q^{-1}}{\iint}\ud x\ud y\int T(x, y, v, v)G(1, v)\frac{1}{(xy)^{v-1}}\ud v.
\end{align*}
Since $G(1, v)=(1-v)^{-1}$, we change the variable $v\mapsto 1-v$ and expand the Mellin transforms of $U$ and $V$ into their integral representations. Using Perron's formula \cite[(5.3)]{MV07}
\begin{align}\label{eq:Perron}
    \frac{1}{2\pi i}\int_{(c)}\frac{z^v}{v}\ud v=\begin{cases}
        1, & z>1,\\
        0, & 0<z<1,
    \end{cases}
    \quad c>0,
\end{align}
we have the $v$-integral over the vertical line $\Re v=11$ and
\begin{align*}
\mathscr{R}_{1}&=\frac{(MN)^2}{2\pi ip} \underset{xy>q^{-1}}{\iiiint}U(x)V(y) V(z)U(w)\ud x\ud y\ud z\ud w \int \frac{(xy/zw)^{v}}{v}\ud v\\
&=\frac{(MN)^2}{p} \underset{\substack{xy>zw\\xy>q^{-1}}}{\iiiint}U(x)V(y)U(z)V(w) \ud x\ud y\ud z\ud w.
\end{align*}

We now turn to evaluate $\mathscr{R}_0$. At $r=0$, both $G(r, v)$ and $\zeta(1+r)$ have a simple pole. Hence, we have
\begin{align*}
    \mathscr{R}_0
    &=\frac{MN}{2\zeta(2)\pi i} \underset{xy>q^{-1}}{\iint} U(x)V(y)\ud x\ud y\\
    &\ \ \ \ \times\int_{(v)}\widetilde{V}(v)\widetilde{U}(v)(xy)^{-v}\frac{\ud}{\ud r}\Big(r^2\zeta(1+r)\Gamma(r)\zeta(r)(xyq)^r \frac{\Gamma(1-v)}{\Gamma(1-v+r)}\Big)\Big\vert_{r=0} \ud v.
\end{align*}
Using the expansions around $r=0$:
\begin{align*}
&r\zeta(1+r)=1+\gamma r+O(r^2),\\
&r\Gamma(r)=\Gamma(1+r)=1-\gamma r+O(r^2),\\
&\zeta(r)=-\frac{1}{2}-\frac{1}{2}\log(2\pi)r+O(r^2),\\
&(xyq)^r=1+\log(xyq)\,r+O(r^2),\\
&\frac{\Gamma(1-v)}{\Gamma(1-v+r)}=1-\frac{\Gamma'(1-v)}{\Gamma(1-v)}\,r+O(r^2),
\end{align*}
we obtain
\begin{align*}
    \frac{\ud}{\ud r}\Big(r^2\zeta(1+r)\Gamma(r)\zeta(r)(xyq)^r \frac{\Gamma(1-v)}{\Gamma(1-v+r)}\Big)\Big\vert_{r=0}=-\frac{1}{2}\log(2\pi xyq)+\frac{1}{2}\frac{\Gamma'(1-v)}{\Gamma(1-v)}.
\end{align*}
It follows that $\mathscr{R}_0$ equals
\begin{align*}
&-\frac{\m\n}{4\zeta(2)\pi i} \underset{xy>q^{-1}}{\iint} U(x)V(y)\ud x\ud y\int_{(v)}\widetilde{V}(v)\widetilde{U}(v)(xy)^{-v}\big(\log (2\pi xyq) - \frac{\Gamma'(1-v)}{\Gamma(1-v)}\big)\ud v.
\end{align*}
The term involving $\Gamma'(1-v)/\Gamma(1-v)$ corresponds to $c_4^*(U, V; q)$. 
To complete the evaluation of $\mathscr{R}_0$, it suffices to show that
\begin{align*}
\frac{1}{2\zeta(2)\pi i}\underset{xy>q^{-1}}{\iint}U(x)V(y)\ud x\ud y&\int_{(v)} \widetilde{V}(v)\widetilde{U}(v)(xy)^{-v}(\log 2\pi xyq)\ud v\\
&=(\log 2\pi q) c_1^{*}(U, V; q)+c_{24}^*(U, V; q).
\end{align*}
Indeed, applying Lemma \ref{lm:Mellin} (iii) and then changing the variable $x\mapsto xz$, we obtain the desired identity by \eqref{eq:c1*} and \eqref{eq:c24*}. Thus we obtain the expression for $\mathscr{R}_0$.

For $\mathscr{R}_{-1}$, the residue at $r=-1$ is
\begin{align*}
\frac{\zeta(0)\zeta(-1)p}{2\zeta(2)\pi i}\underset{xy>q^{-1}}{\iint}\ud x\ud y\int_{(v)}T(x, y, v, v)\frac{v}{ (xy)^{v+1}}\ud v,
\end{align*}
and we will give a closed form for it in Proposition \ref{prop:c_7 rep}. For $\widetilde{\mathscr{R}}$, we denote it by $c_5^*(U, V; q)MN$, where
\begin{align}\label{eq:c_5}
c_5^*(U, V; q)=\frac{1}{\zeta(2)(2\pi i)^2}\iint_{xy>q^{-1}}\ud x\ud y\int_{(v)}T(x, y, v, v)\ud v\int_{(r)}G(r, v)\frac{\zeta(1+r)\zeta(r)\m^r\n^r}{(xy)^{v-r}p^r}\ud r,
\end{align}
and we will give a closed form for it in Proposition \ref{prop:J bessel} and Section \ref{section: J bessel c5}.

\textbf{Case 2:} $xyq<1$. Firstly, we expand $\zeta(r)$ and $\zeta(1+r)$ in (\ref{eq:representation of R}) into Dirichlet series. Then we use (\ref{eq:1-x}) to integrate over $r$ to get
\begin{align*}
\frac{\m\n}{2\zeta(2)\pi i} \sum_{m, n\ge 1}\frac{1}{m}\underset{xy<q^{-1}}{\iint}H\Big(1-\frac{mn}{qxy}\Big)\ud x\ud y\int_{(v)}T(x, y, v, v)(xy)^{-v} \Big(1-\frac{mn}{qxy}\Big)^{-v} \ud v,
\end{align*}
where $H$ is the Heaviside function. Since $qxy<1$ and $mn\ge 1$, we have $1-mn/qxy<0$. Thus the Heaviside factor vanishes and this region contributes zero.
\end{proof}

\subsection{Integral transforms of coefficients}
We now derive integral representations of the coefficients in terms of $U$ and $V$ instead of their Mellin transforms.
\begin{proposition}
\begin{align}\label{eq:c_4^*}
c^*_{4}(U, V; q)=\frac{1}{\zeta(2)}\underset{xyz>q^{-1}}{\iiint}U(z)U(xz)V(y)\ud x\ud y\ud z\int_{0}^{\infty}\frac{V(xy)e^{-t}-V\Big(\frac{xy}{1+t}\Big)\frac{1}{1+t}}{t}\ud t.
\end{align}
\end{proposition}

\begin{proof}
Recall that
\begin{align}\label{eq:simplify c4^*}
&c_4^{*}(U, V; q)=\frac{1}{2\pi\zeta(2) i} \underset{xy>q^{-1}}{\iint}\ud x\ud y\int_{(v)}T(x, y, v, v)\frac{\Gamma'(1-v)}{(xy)^v\Gamma(1-v)}\ud v,
\end{align}
where 
$T(x, y, s, v)=U(x)V(y)\widetilde{V}(s)\widetilde{U}(v).$
We use the formula \cite[(8.361.2)]{GR07} 
\begin{align}\label{eq:digamma}
\frac{\Gamma'}{\Gamma}(1-v)=\underset{\delta\to 0}{\lim}\int_{\delta}^{\infty}\big(e^{-t}-(1+t)^{v-1} \big)t^{-1}\ud t,
\end{align}
and the following identity, which follows from Lemma \ref{lm:Mellin} (iii)
\begin{align}\label{eq:expand mellin}
&\frac{1}{2\pi i}\underset{xy>q^{-1}}{\iint} U(x)V(y)\ud x\ud y\int_{(v)}\widetilde{V}(v)\widetilde{U}(v) (xy)^{-v}\ud v=\underset{xyz>q^{-1}}{\iiint} U(z)U(xz)V(y)V(xy)\ud x\ud y\ud z.
\end{align}
For $\delta>0$, we can replace $\Gamma'(1-v)/\Gamma(1-v)$ in \eqref{eq:simplify c4^*} by the truncated integral in \eqref{eq:digamma}. Then we evaluate the two resulting terms separately and take the limit $\delta\to 0$. By (\ref{eq:expand mellin}), the first term is
\begin{align}
\frac{1}{2\pi i}\underset{xy>q^{-1}}{\iint}U(x)V(y)\ud x\ud y\int_{(v)}&\widetilde{U}(v)\widetilde{V}(v)(xy)^{-v}\ud v\int_{\delta}^{\infty}\frac{e^{-t}}{t}\ud t\notag\\
&=\underset{xyz>q^{-1}}{\iiint}U(z)U(xz)V(y)V(xy)\ud x\ud y\ud z\int_{\delta}^{\infty}\frac{e^{-t}}{t}\ud t.\label{eq:gamma1}
\end{align}
Similarly, the second term gives 
\begin{align}
\frac{1}{2\pi i}\underset{xy>q^{-1}}{\iint}U(x)V(y)\ud x\ud y\int_{(v)}&\widetilde{V}(v)\widetilde{U}(v)(xy)^{-v}\ud v\int_{\delta}^{\infty}\frac{(1+t)^{v-1}}{t}\ud t\notag\\
&=\underset{xyz>q^{-1}}{\iiint}U(z)U(xz)V(y)\ud x\ud y\ud z\int_{\delta}^{\infty}\frac{V(xy/(1+t))}{1+t}\frac{\ud t}{t}.\label{eq:gamma2}
\end{align}
Finally, subtracting (\ref{eq:gamma2}) from (\ref{eq:gamma1}), dividing by $\zeta(2)$ and letting $\delta\to 0$ , we get (\ref{eq:c_4^*}). We also mention that the numerator of the innermost integral of (\ref{eq:c_4^*}) is $O(t)$ as $t\to 0$. Thus the $t$-integral converges at origin.
\end{proof}

\begin{proposition}\label{prop:J bessel}
\begin{align*}
       c_5^*(U, V; q)=&\frac{1}{\zeta(2)}\int_0^{\infty}A(x)\Phi_q(x)\ud x+\frac{1}{2\zeta(2)}\int_0^{\infty}\Big(\log x+\gamma+\log(2\pi)\Big)\Phi_q(x)\ud x\\
        &-\int_0^{\infty}x\Phi_q(x)\ud x+\frac{1}{24\zeta(2)}\Phi_q(0),
    \end{align*}
    where
    \begin{align}
        &A(x)=\sum_{k<x}\sigma_{-1}(k),\label{eq:def of A(x)}\\
        &\Phi_q(x)=\frac{1}{q}\int_{\max(1/q,x/q)}^{\infty}W_{U, V}(t)W'_{U, V}(t-x/q)\ud t,\label{eq:Phi_q(x)}\\
        &W_{U, V}(t)=\int_0^{\infty}U(z)V(t/z)\frac{\ud z}{z}.\label{eq:W convolution}
    \end{align}
\end{proposition}

Since the proof of \ref{prop:J bessel} is complicated, we include it in Section \ref{section: J bessel c5}.

\begin{proposition}\label{prop:c_7 rep}
\begin{align*}
c_7^*(U, V; q)=\frac{\zeta(0)\zeta(-1)}{\zeta(2)}\underset{\substack{xy>q^{-1}\\zw\ge xy}}{\iiiint}\frac{U(x)V(y)U'(z)V'(w)}{xy}\ud x\ud y\ud z\ud w.
\end{align*}
\end{proposition}

\begin{proof}
Recall that
\begin{align*}
c_7^{*}(U, V; q)=\frac{\zeta(0)\zeta(-1)}{2\zeta(2)\pi i}\underset{xy>q^{-1}}{\iint}\ud x\ud y\int_{(v)}T(x, y, v, v)\frac{v}{(xy)^{v+1}}\ud v,
\end{align*}
where 
$T(x, y, s, v)=U(x)V(y)\widetilde{V}(s)\widetilde{U}(v).$
Applying the identity $v\widetilde{V}(v)=-\smash{\widetilde{V'}}(v+1)$, we see the RHS in the above equals
\begin{align*}
&\frac{\zeta(0)\zeta(-1)}{2\zeta(2)\pi i}\underset{xy>q^{-1}}{\iint}U(x)V(y)\ud x\ud y\int_{(v)}\smash{\widetilde{U'}}(v+1)\smash{\widetilde{V'}}(v+1)\frac{1}{v(xy)^{v+1}}\ud v.
\end{align*}
Then we move the $v$-line of integration from $\Re v=-10$ to $\Re v=10$. Note that the residue at $v=0$ vanishes since $\smash{\widetilde{U'}}(1)=\smash{\widetilde{V'}}(1)=0$. Thus $c_7^*(U, V; q)$ equals
\begin{align*}
\frac{\zeta(0)\zeta(-1)}{2\zeta(2)\pi i}\underset{xy>q^{-1}}{\iiiint}\frac{U(x)V(y)U'(z)V'(w)}{xy}\ud x\ud y\ud z\ud w\int_{(10)}\frac{(zw/xy)^v}{v}\ud v.
\end{align*}
The integral of $v$ vanishes if $zw<xy$, by using \eqref{eq:Perron}, and thus the proposition follows.
\end{proof}

\subsection{The fourth moment $\fS_{U, V}(M, N)$}
To state the asymptotic formula, we define
\begin{align}
&\widetilde{c_1}(U, V; q, N)=c_1(U, V)-c_1^*(U, V; q)\frac{\log q}{\log\n},\label{eq:define of tilde c1}\\
&c_2^{\dagger}(U, V; q)=-\log 2\pi c_1^{*}(U, V; q)-c_{24}^*(U, V; q)+ c_4^{*}(U, V; q)+2c_5^*(U, V; q),\label{eq:definition of c_4'}\\
&\widetilde{c_2}(U, V; r, q)=c_2(U, V, r)+c_2^{\dagger}(U, V; q)\label{eq:define of tilde c2}\\
&\ \ \ \ \ \ \ \  =-\log (2\pi)c_1^{*}(U, V; q)+c_2(U, V, r)- c_{24}^*(U, V; q)+c_4^{*}(U, V; q)+2c_5^{*}(U, V; q),\notag\\
&c_3^{\flat}(U, V; q)=c_3(U, V)-2c_3^{*}(U, V; q)=2\underset{\substack{xy>zw\\xy<q^{-1}}}{\iiiint}U(x)V(y)U(z)V(w)\ud x\ud y\ud z \ud w.\label{eq:definition c_3 flat}
\end{align}

Combining (\ref{eq:relation O and A1}), Propositions \ref{prop:asymp of A_2+} and \ref{prop:R+}, we have
\begin{proposition}\label{prop:middle}
Let $\eta>0$ be fixed, $p^{1/2-\eta}\le\n\le\m\le p^{1-\eta}$, $MN>p$, $r=N/M$ and $U, V\in \cF_2(Q)$ with $Q\le \min\{N, p^{1/2-3\eta}\}$. For any $\varepsilon>0$, we have
\begin{align*}
2\mathcal{O}_{\bm U,\bm V}(M, N)
&=c_1^*(U, V; q)\m\n\log\frac{p}{\m\n}+c_2^{\dagger}(U, V; q)\m\n+2c_3^{*}(U, V; q)\frac{(\m\n)^2}{p}\\
&\ \ \ \ +2c_7^*(U, V; q)p+O(E_2(M, N)),
\end{align*}
where $E_2(M, N)$ is defined by \eqref{eq:error term E2}, and the implied constants depend at most on $(\varepsilon, \eta)$.
\end{proposition}

\begin{theorem}\label{thm:mid}
Under the assumptions of Proposition \ref{prop:middle}, we have
\begin{align}\label{eq:mid}
\fS_{U, V}(M, N)
&=\widetilde{c_1}(U, V; q, N)MN\log N+\widetilde{c_2}(U, V ;r, q)MN-c_3^{\flat}(U, V; q)\frac{(MN)^2}{p}\notag\\
&\ \ \ \ +2c_7^*(U, V; q)p+O\Big(Q^3Mp^{\varepsilon}+E_2(M, N)\Big).
\end{align}
The implied constant depends at most on $(\varepsilon, \eta)$.
\end{theorem}

\begin{proof}
    Combining Theorem \ref{theorem:asymptotic of S}, Lemma \ref{lm:moment decomposition}, (\ref{eq:C=S+2O})--(\ref{eq:off diag}), and Proposition \ref{prop:middle}, we obtain the asymptotic formula. The implied constant depends at most on $(\varepsilon, \eta)$, since it suffices to take $J=[8000/\min\{\eta,2\varepsilon/7\}]+10$ in \eqref{eq:Sobolevnorm}, as in \eqref{eq:sobolev J-1}
\end{proof}

\section{Proof of Proposition \ref{prop:J bessel}: an explicit formula for $c_5^*(U, V; q)$} 
\label{section: J bessel c5}
In this section, we prove Proposition \ref{prop:J bessel}. We first express the coefficient as a series involving the Hankel transform of $J_0$-Bessel function, then rewrite the series as a complex integral, and finally evaluate the integral to obtain the desired expression.

\subsection{A series representation via the Hankel transform}
Recall that
\begin{align*}
&c_5^*(U, V; q)=\frac{1}{\zeta(2)(2\pi i)^2} \underset{xy>q^{-1}}{\iint}\ud x\ud y\int_{\Re v=-10}T(x, y, v, v)\ud v\int_{\Re r=-1-\varepsilon}G(r, v)\frac{\zeta(1+r)\zeta(r)q^r}{(xy)^{v-r}}\ud r.
\end{align*}
Applying the functional equation (\ref{eq:FE of zeta}), we obtain
\begin{align*}
\zeta(r)\zeta(1+r)=\zeta(1-r)\zeta(-r)2^{2r+1}\pi^{2r-1}\Gamma(1-r)\Gamma(-r)\sin\frac{\pi r}{2}\cos\frac{\pi r}{2},
\end{align*}
and hence
\begin{align}\label{eq:G times zeta FE}
&G(r, v)\zeta(r)\zeta(1+r)=2^{2r}\pi^{2r-1}\sin(\pi r)\frac{\Gamma(r)\Gamma(1-v)\Gamma(-r)\Gamma(1-r)}{\Gamma(1-v+r)}\zeta(-r)\zeta(1-r).
\end{align}
By the reflection formula for the Gamma function \cite[(C.6)]{MV07}, we see that
\begin{align}\label{eq:reflection of gamma}
\sin(\pi r)\frac{\Gamma(r)\Gamma(1-v)\Gamma(-r)\Gamma(1-r)}{\Gamma(1-v+r)}=\pi\frac{\Gamma(1-v)\Gamma(-r)}{\Gamma(1-v+r)}.
\end{align}
Substituting (\ref{eq:G times zeta FE}) and (\ref{eq:reflection of gamma}) into (\ref{eq:c_5}) and then changing $r\to -r$ and $v\to -v$, we obtain
\begin{align*}
c_5^*(U, V; q)=\frac{1}{\zeta(2)(2\pi i)^2}&\underset{xy>q^{-1}}{\iint}\ud x\ud y\int_{\Re v=10} T(x, y, -v, -v)(xy)^v\ud v\\
&\times\int_{\Re r=1+\varepsilon}\frac{\Gamma(r)\Gamma(1+v)}{\Gamma(1+v-r)}\zeta(r)\zeta(1+r)(4\pi^2xyq)^{-r}\ud r.\notag
\end{align*}
For $\Re r>1$, we have the absolutely convergent Dirichlet series
\begin{align}\label{eq:product of zeta expansion}
    \zeta(r)\zeta(1+r)=\sum_{m, n\ge 1}\frac{1}{m}(mn)^{-r}.
\end{align}
Recalling that $T(x, y, s, v)=U(x)V(y)\widetilde{V}(s)\widetilde{U}(v)$, we obtain
\begin{align*}
    c_5^*(U, V; q)
    &=\frac{1}{\zeta(2)(2\pi i)^2}\sum_{m,n\ge 1}\frac{1}{m}\iint_{xy>q^{-1}}U(x)V(y)\ud x\ud y\\
    &\ \ \ \ \times\int_{(10)}\widetilde{U}(-v)\widetilde{V}(-v)\Gamma(1+v)(xy)^v\Big(\int_{(1+\varepsilon)}\frac{\Gamma(r)}{\Gamma(1+v-r)}(4\pi^2qmnxy)^{-r}\ud r\Big)\ud v.
\end{align*}

To simplify these representations, we will evaluate the $r$- and $v$-integrals, respectively, by using the following inversion formulas (see \cite[(5.38) and (7.26)]{Ob74}):
\begin{align}
\frac{1}{2\pi i}\int_{c - i\infty}^{c + i\infty} \frac{\Gamma(\alpha + r)}{\Gamma(\beta - r)} l^{-r} \, dr
= l^{(1 + \alpha - \beta)/2} J_{\alpha + \beta - 1}(2 \sqrt{l}),
\label{eq:inversion mellin 1}
\end{align}
where $l>0$ and the real number $c$ satisfies
\[-\Re(\alpha) < c <  \Re(\beta - \alpha)/2 - 1/4 \quad  and \quad l > 0 ;
\]
and 
\begin{align}
\frac{1}{2\pi i}\int_{c- i\infty}^{c+ i\infty} \Big(\frac{2a}{b}\Big)^{v/2} \Gamma\Big(\frac{v}{2}\Big) J_{s + v/2}(ab) l^{-v} \, dv
= \begin{cases}
2 a^{-s} (a^2 - l^2)^{s/2} J_s \big(b \sqrt{a^2 - l^2}\big), & l < a, \\
0, & l > a,
\end{cases}
\label{eq:inversion mellin 2}
\end{align}
where $c> 0$ is a real number, $\Re(s) > -1$, $a, b, l>0$ and $J_v(x)$ is the Bessel function of the first kind of order $v$, defined in (\ref{eq:definition of j-bessel})).
Applying (\ref{eq:inversion mellin 1}) with $\alpha=0$, $\beta=1+v$ and $l=4\pi^2qmnxy$, we obtain
\begin{align*}
    \frac{1}{2\pi i}\int_{(1+\varepsilon)}\frac{\Gamma(r)}{\Gamma(1+v-r)}(4\pi^2qmnxy)^{-r}\ud r=l^{-v/2}J_v(2\sqrt{l}).
\end{align*}
Combining this with $\Gamma(1+v)\widetilde{V}(-v)=\Gamma(v)\widetilde{V'}(1-v)$ and expanding the Mellin transforms, we get
\begin{align*}
    c_5^*(U, V; q)=\frac{1}{\zeta(2)2\pi i}&\sum_{m,n\ge 1}\frac{1}{m}\iint_{xy>q^{-1}}U(x)V(y)\ud x\ud y\\
    &\times\int_{(10)}U(z)V'(w)\Gamma(v)\Big(\frac{xy}{4\pi^2qmn(zw)^2}\Big)^{v/2}J_v(4\pi\sqrt{qmnxy})\ud v\ud w\frac{\ud z}{z}.
\end{align*}
Applying (\ref{eq:inversion mellin 2}) with $s=0$, $l=1$, $a=\sqrt{xy/zw}$, $b=4\pi\sqrt{qmnzw}$ and changing $v\mapsto 2v$, we obtain
\begin{align*}
    c_5^*(U, V; q)=\frac{1}{\zeta(2)}&\sum_{m,n\ge 1}\frac{1}{m}\iint_{xy>q^{-1}}U(x)V(y)\ud x\ud y\\
    &\times\iint_{xy>zw} U(z)V'(w)J_0(4\pi\sqrt{qmn(xy-zw}))\ud w\frac{\ud z}{z}.
\end{align*}
The series above converges absolutely, as shown in Appendix \ref{section:appendix special functions}. 
By \eqref{eq:W convolution}, grouping the terms $mn=k$, we obtain
\begin{align*}
    c_5^*(U, V; q)=&\frac{1}{\zeta(2)}\sum_{k\ge 1}\sigma_{-1}(k)\int_{q^{-1}}^{\infty}W(t)\int_0^tW'(s)J_0(4\pi\sqrt{qk(t-s)})\ud s\ud t.
\end{align*}
By \eqref{eq:Phi_q(x)}, after changing variables $x=q(t-s)$, we find that 
\begin{align*}
     c_5^*(U, V; q)=\frac{1}{\zeta(2)}\sum_{k\ge 1}\sigma_{-1}(k) \widecheck{\Phi}_q(k),
\end{align*}
where $\widecheck{\Phi}_q$ is the Hankel transform of $\Phi_q$ defined by
\begin{align*}
   \widecheck{\Phi}_q(k)=\int_{0}^{\infty}\Phi_q(x)J_0(4\pi\sqrt{kx})\ud x.
\end{align*}

\subsection{A Mellin integral representation}
To evaluate the above series, we shall use the Mellin inversion of $\widecheck{\Phi}_q$. We first compute the Mellin transform of the Hankel transform of $J_0$-Bessel function.

\begin{lemma}
    Let $\Phi\in \cC_c^{\infty}([0,\infty))$. For $0<\Re r<1/6$, we have
    \begin{align}\label{eq:tilde A(r)}
        \widetilde{\check{\Phi}}(r)=(4\pi^2)^{-r}\frac{\Gamma(r)}{\Gamma(1-r)}\widetilde{\Phi}(1-r),
    \end{align}
    where $\widetilde{\check{\Phi}}$ is the Mellin transform of $\widecheck{\Phi}$.
\end{lemma}

\begin{proof}
    Since $J_0(u)=1+O(u^2)$ as $u\to 0$ and $J_0(u)=O(u^{-1/3})$ as $u\to \infty$ (see Appendix \ref{section:appendix special functions}), one can use Fubini's theorem to derive
\begin{align*}
\widetilde{\check{\Phi}}(r)=\int_0^\infty\Phi(x)\Big(\int_0^\infty k^{r-1}J_0\Big(4\pi\sqrt{kx}\Big)\ud k\Big)\ud x,
\end{align*}
where the integral of $k$ is absolutely convergent for $0<\Re r<1/6$. Using the Mellin transform formula \cite[6.561(14)]{GR07}
\begin{align*}
\int_0^\infty u^{s-1}J_0(u)\ud u=2^{s-1}\frac{\Gamma(s/2)}{\Gamma(1-s/2)},\qquad 0<\Re s<\frac{1}{2},
\end{align*}
with $u=4\pi\sqrt{kx}$ and $s=2r$, we obtain
\begin{align*}
\widetilde{\check{\Phi}}(r)=(4\pi^2)^{-r}\frac{\Gamma(r)}{\Gamma(1-r)}\int_0^\infty\Phi(x)x^{-r}\ud x=(4\pi^2)^{-r}\frac{\Gamma(r)}{\Gamma(1-r)}\widetilde{\Phi}(1-r).
\end{align*}
This proves the lemma.
\end{proof}

By Proposition \ref{prop:appendix decay of A}, Mellin inversion for $\widecheck{\Phi}_q$ is valid on $\Re r=3/2$. Moreover, \eqref{eq:tilde A(r)} extends to $\Re r>0$ by meromorphic continuation. We can therefore derive that
\begin{align}
    c_5^*(U, V; q)=\frac{1}{\zeta(2)2\pi i}\sum_{k\ge 1}\sigma_{-1}(k)\int_{(3/2)}\widetilde{\check{\Phi}_q}(r)k^{-r}\ud r=\frac{1}{\zeta(2)2\pi i}\int_{(3/2)}\widetilde{\Phi_q}(1-r)\mathcal{F}(r)\ud r,\label{eq:Mellin integral of c5}
\end{align}
where 
\begin{align}\label{eq:F defined in sec 6}
        \mathcal{F}(r)=(4\pi^2)^{-r}\frac{\Gamma(r)}{\Gamma(1-r)}\zeta(r)\zeta(1+r).
 \end{align}

\subsection{From the complex integral to the real integral}
Proposition \ref{prop:J bessel} follows from Lemma \ref{lm:lm 6.2 bessel} below by taking $\Phi=\Phi_q$ and $c=3/2$.

\begin{lemma}\label{lm:lm 6.2 bessel}
    Let $\mathcal{F}$ be defined by \eqref{eq:F defined in sec 6}, $1<c<2$ and  $\Phi\in C_c^{\infty}([0,\infty))$.
    Then we have
    \begin{align*}
        \frac{1}{2\pi i}\int_{(c)}\mathcal{F}(r)\widetilde{\Phi}(1-r)\ud r=&\int_0^{\infty}A(x)\Phi(x)\ud x\\
        &+\frac{1}{2}\int_0^{\infty}\Big(\log x+\gamma+\log(2\pi)\Big)\Phi(x)\ud x\\
        &-\zeta(2)\int_0^{\infty}x\Phi(x)\ud x+\frac{1}{24}\Phi(0),
    \end{align*}
    where the $r$-line of integration is over the vertical line $\Re r=c$ and $A(x)$ is defined by \eqref{eq:def of A(x)}.
\end{lemma}

\begin{proof}
By the functional equation (\ref{eq:FE of zeta}), we have
\begin{align*}
    \mathcal{F}(r)=-\frac{\zeta(-r)\zeta(1-r)}{r},
\end{align*}
with $\Re r=c$. We move the $r$-line of integration to $\Re r=c_{-}$, with $-2<c_{-}<-1$, passing through the poles of the integrand at $r=1, 0, -1$. 
We first compute these residues in turn.

(i) The residue at $r=1$. We have $\mathcal{F}(1)=-\zeta(-1)\zeta(0)=-1/24$ and $\widetilde{\Phi}(1-r)=\Phi(0)(1-r)^{-1}+O(1)$ as $r\to 1$. Hence,
   \begin{align}\label{eq:res in c5 1}
       \underset{r=1}{\operatorname{Res}} \ \mathcal{F}(r)\widetilde{\Phi}(1-r)=\frac{1}{24}\Phi(0).
   \end{align}
   
(ii) The residue at $r=0$. As $r\to 0$, we have 
\begin{align*}
    &\mathcal{F}(r)=-\frac{1}{2r^2}+\frac{\gamma+\log(2\pi)}{2r}+O(1),\\
    &\widetilde{\Phi}(1-r)=\widetilde{\Phi}(1)-r\widetilde{\Phi}'(1)+O(r^2).
\end{align*}
Hence,
\begin{align}\label{eq:res in c5 2}
       \underset{r=0}{\operatorname{Res}}\ \mathcal{F}(r)\widetilde{\Phi}(1-r)=\frac{1}{2}\widetilde{\Phi}'(1)+\frac{\gamma+\log(2\pi)}{2}\widetilde{\Phi}(1)=\frac{1}{2}\int_0^{\infty}\Big(\log x+\gamma+\log(2\pi)\Big)\Phi(x)\ud x.
   \end{align}
   
(iii) The residue at $r=-1$. As $r\to -1$, $\mathcal{F}(r)=-\zeta(2)(r+1)^{-1}+O(1)$. Thus we have
\begin{align}\label{eq:res in c5 3}
     \underset{r=-1}{\operatorname{Res}}\ \mathcal{F}(r)\widetilde{\Phi}(1-r)=-\zeta(2)\widetilde{\Phi}(2)=-\zeta(2)\int_0^{\infty} x\Phi(x)\ud x.
\end{align}

Finally, we evaluate the integral of $\mathcal{F}(r)\widetilde{\Phi}(1-r)$ over the vertical line $\Re r=c_-$. Since $c_{-}<-1$, the product $\zeta(-r)\zeta(1-r)$ has an absolutely convergent Dirichlet series (\ref{eq:product of zeta expansion}). Hence, 
\begin{align}\label{eq:res in c5 4}
    \frac{1}{2\pi i}\int_{(c_{-})}\mathcal{F}(r)\widetilde{\Phi}(1-r)\ud r&=-\frac{1}{2\pi i}\sum_{m,n}\frac{1}{m}\int_{(c_{-})}\frac{(mn)^r}{r}\widetilde{\Phi}(1-r)\ud r\notag\\
    &=\sum_{m,n\ge 1}\frac{1}{m}\int_{mn}^{\infty}\Phi(x)\ud x=\int_0^{\infty}A(x)\Phi(x)\ud x,
\end{align}
where, in the last step, we used Lemma \ref{lm:Mellin} (v).
The lemma follows after combining (\ref{eq:res in c5 1})--(\ref{eq:res in c5 4}).
\end{proof}

\section{The case of $p^{1/2+2\eta}Q\le\n\le\m<p$: Poisson summation}\label{sec:long}
In the range $\m\ge\n\ge p^{1/2+2\eta}Q$, we can obtain a sharper error term by using Poisson summation formula. This transforms the original sums of length $M$ and $N$ to dual sums of lengths $p^{1+\eta}Q/\m$ and $p^{1+\eta}Q/\n$, respectively, which are less than $p^{1/2-\eta}$. This suggests that we would succeed when we use Theorem \ref{thm:short}. Let
\begin{align*}
     X=\frac{p^{1+\eta}Q}{\m},\quad \ Y=\frac{p^{1+\eta}Q}{\n},\quad P=p^\eta.
\end{align*}
For technical reasons, in this section, we require $MQ^{7}\le p^{1-7\eta}$.

We introduce a new family of weight functions. Let $\mathcal{F}_1^{\log}(Q)$ be the set of complex-valued functions $f\in \cC_{c}^{\infty}({\bR^+})$ satisfying conditions (i) and (ii) in Definition \ref{def:F_1 family}, together with the following additional condition
\begin{align*}
    \int_0^{\infty}|f^{(j)}(x)|\ud x\ll_j Q^{j-1}\log(2Q), \quad j\ge 1.
\end{align*} 
Clearly, $\mathcal{F}_1(Q)\subset \mathcal{F}_1^{\log}(Q)$. For any $f\in \mathcal{F}_1^{\log}(Q)$, its Mellin transform satisfies the following analogue of \eqref{eq:rapid decay of mellin}
\begin{align*}
\widetilde{f}(\sigma+it)\ll_{\sigma, A}\frac{Q^{\max\{A-1,-\sigma\}}\log(2Q)}{1+\vert t\vert^A},
\end{align*}
for any integer $A\ge 1$ and real numbers $\sigma, t\in\bR$ with $(\sigma, A)\neq (0, 1)$. And Theorem \ref{theorem:asymptotic of S} remains valid for weight functions in  $\mathcal{F}_1^{\log}(Q)$.

\subsection{The structure of the moment}\label{sec:after poisson}
Let $U, V\in \cF_2(Q)$. Since $N\le M$, we have $X\le Y$. Applying Lemma \ref{lm:poisson-truncated} to $U$ and $V$, with $c=p$, we obtain
\begin{align}\label{eq:B}
\fS_{U, V}(M, N)=\frac{(\m\n)^2}{p^2}\Big(\mathscr{D}_{U, V,1}(M, N)-\mathscr{D}_{U, V, 2}(M, N)\Big)+O(p^{-100}),
\end{align}
where
\begin{align*}
\mathscr{D}_{U, V,1}(M, N)=&\frac{1}{p-1}\underset{\chi\bmod p}{\sum}\Big\vert\sum_{0<\vert m\vert\le X}\hat{U}\Big(\frac{\m m}{p}\Big)\bar{\chi}(m)\Big\vert^2\Big\vert\sum_{0<\vert n\vert\le Y}\hat{V}\Big(\frac{\n n}{p}\Big)\bar{\chi}(n)\Big\vert^2,\\
\mathscr{D}_{U, V, 2}(M, N)=&\frac{1}{p-1}\Big\vert\sum_{0<\vert m\vert\le X}\hat{U}\Big(\frac{\m m}{p}\Big)\chi_0(m)\Big\vert^2\Big\vert\sum_{0<\vert n\vert\le Y}\hat{V}\Big(\frac{\n n}{p}\Big)\chi_0(n)\Big\vert^2.
\end{align*}
The implied constant depends at most on $\eta$, since it suffices to take 
\begin{align}\label{eq:sobolev J-2}
    J=\Big[\frac{2027}{\eta}\Big]+2
\end{align}
in \eqref{eq:Sobolevnorm}.
Using \eqref{eq:f-fouriertransform} with $A=[2027/\eta]+2$, the support of $U$ and the Poisson summation formula, we find
\begin{align}\label{eq:dual principle character contribution}
\sum_{0<\vert m\vert\le X}\hat{U}\Big(\frac{\m m}{p}\Big)\chi_0(m)
&=\sum_{m\in\bZ} \hat{U}\Big(\frac{\m m}{p}\Big)-\widehat{U}(0)+O(p^{-200})\\
&=\frac{p}{M}\sum_{l\in\bZ} U\Big(\frac{p}{M}l\Big)-\hat{U}(0)+O(p^{-200}).\notag
\end{align}
The summation vanishes since $p/M>1$ and $U$ is supported on $(0,1]$. Thus
\begin{align}\label{eq:D2}
\mathscr{D}_{U, V, 2}(M, N)\ll p^{-1}.
\end{align}

As for $\mathscr{D}_{U, V,1}(M, N)$, we have
\begin{align*}
    \mathscr{D}_{U, V,1}(M, N)=\sum_{\substack{m_1n_1=m_2n_2\\0<\vert m_i\vert\le X\\0<\vert n_i\vert\le Y}}\hat{U}\Big(\frac{\m m_1}{p}\Big)\overline{\hat{U}\Big(\frac{\m m_2}{p}\Big)}\hat{V}\Big(\frac{\n n_1}{p}\Big)\overline{\hat{V}\Big(\frac{\n n_2}{p}\Big)}.
\end{align*}
For $i=1, 2$, we write  $m_i=\varepsilon_ia_i$ and $n_i=\delta_ib_i$, where $a_i, b_i>0$ and $\varepsilon_i, \delta_i\in\{\pm1\}$. Now $m_1n_1=m_2n_2$ is equivalent to
\begin{align*}
    a_1b_1=a_2b_2, \ \ \varepsilon_1\delta_1=\varepsilon_2\delta_2.
\end{align*}
Define
\begin{align*}
    \mathscr{E}:=\big\{(\varepsilon_1, \varepsilon_2, \delta_1, \delta_2)\in\{\pm 1\}^4: \varepsilon_1\delta_1=\varepsilon_2\delta_2\big\}.
\end{align*}
Since $\#\mathscr{E}=8$, we may write
\begin{align*}
    \mathscr{D}_{U, V,1}(M, N)=\sum_{\bm{\varepsilon}\in \mathscr{E}}\sum_{\substack{a_1b_1=a_2b_2\\0<a_i\le X\\0<b_i\le Y}}\hat{U}\Big(\frac{\varepsilon_1\m a_1}{p}\Big)\overline{\hat{U}\Big(\frac{\varepsilon_2\m a_2}{p}\Big)}\hat{V}\Big(\frac{\delta_1\n b_1}{p}\Big)\overline{\hat{V}\Big(\frac{\delta_2\n b_2}{p}\Big)}.
\end{align*}
However, the Fourier transform of a compactly supported function is not compactly supported. To apply Theorem \ref{theorem:asymptotic of S}, we need to introduce a new smooth cutoff to localize the dual variables while preserving the required derivative bounds. Let 
\begin{align}\label{eq:R restriction in Possion}
    \max\{10, P^2Q^2\}\le R\le  X^{1-\eta}
    \end{align}
be a parameter which will be chosen later, $g\in\cF_3(R)$ (see the definition in Section \ref{section:bounds for character sums}). We define
\begin{align*}
&G^{\varepsilon_i}\Big(\frac{a_i}{X}\Big)=g\Big(\frac{a_i}{X}\Big)\hat{U}\Big(\frac{\varepsilon_i\m a_i}{p}\Big), \\
&W^{\delta_i}\Big(\frac{b_i}{Y}\Big)=g\Big(\frac{b_i}{Y}\Big)\hat{V}\Big(\frac{\delta_i\n b_i}{p}\Big).
\end{align*}
and
\begin{align*}
    \bm G=(G^{\varepsilon_1}, \overline{G^{\varepsilon_2}}), \ \bm W=(W^{\delta_1}, \overline{W^{\delta_2}}).
\end{align*}
For $\bm{\varepsilon}:=(\varepsilon_1, \varepsilon_2, \delta_1, \delta_2)\in\mathscr{E}$, we also define
\begin{align*}
D^{\bm{\varepsilon}}_{\bm G, \bm W}(X, Y)=\sum_{a_1b_1=a_2b_2}G^{\varepsilon_1}\Big(\frac{a_1}{X}\Big)\overline{G^{\varepsilon_2}\Big(\frac{a_2}{X}\Big)}W^{\delta_1}\Big(\frac{b_1}{Y}\Big)\overline{W^{\delta_2}\Big(\frac{b_2}{Y}\Big)},
\end{align*}
and 
\begin{align*}
    \mathscr{D}_{U, V,1}^*(M, N)=\sum_{\bm{\varepsilon}\in\mathscr{E}}D^{\bm{\varepsilon}}_{\bm G, \bm W}(X, Y).
\end{align*}
One can see that $ \mathscr{D}_{U, V,1}^*(M, N)$ is the counterpart of $\mathscr{D}_{U, V,1}(M, N)$ with the additional smooth weight $g$.

We shall use the following standard Fourier decay estimates. By Definition \ref{def:F_1 family} (i) -(iii) and repeated integration by parts, for all integers $h,A\ge0$, 
\begin{align*}
\sup_{\xi\in\bR}(1+|\xi|)^A|\widehat U^{(h)}(\xi)|\ll_{h, A}Q^{\max\{A-1,0\}}.
\end{align*}
In particular,
\begin{align}
|\widehat U^{(h)}(Qy)|\ll_{h,A}(1+Q|y|)^{-1}(1+|y|)^{-A}.\label{eq:scaled Schwartz}
\end{align}
The same estimates hold with $U$ replaced by $V$. Furthermore, by \eqref{eq:scaled Schwartz}, we have
\[\Vert \widehat{U}^{(h)}\Vert_1, \Vert \widehat{V}^{(h)}\Vert_1\ll_h \log(2Q).\]
Applying Leibniz's rule and using $PQ\le R$, we obtain, for any $i=1,2$ and integer $j\ge0$,
\begin{align}
\Vert(G^{\varepsilon_i})^{(j)}\Vert_{\infty }\ll_jR^j,\qquad  \Vert (W^{\delta_i})^{(j)}\Vert_\infty\ll_jR^j\label{eq:dual derivatives}.
\end{align}
And for $j\ge 1$,
\begin{align}\label{eq:dual derivatives L1 norm}
\Vert(G^{\varepsilon_i})^{(j)}\Vert_{1}\ll_jR^{j-1}\log(2Q),\qquad \Vert (W^{\delta_i})^{(j)}\Vert_1\ll_jR^{j-1}\log(2Q).
\end{align}
Thus $G^{\varepsilon_i}, W^{\delta_i}\in \mathcal{F}_1^{\log}(R)$. In particular, we have $\Vert G^{\varepsilon_i}\Vert_{J, R}, \Vert W^{\varepsilon_i}\Vert_{J, R}\ll \log(2R)$.

\begin{lemma}\label{lm:difference between D_1^* and D_1}
    \begin{align*}
         \mathscr{D}_{U, V,1}(M, N)=\mathscr{D}_{U, V,1}^*(M, N)+O(XYR^{-1}\log^2p).
    \end{align*}
\end{lemma}

\begin{proof}
The proof is a direct application of Lemma \ref{lm:difference of two moments-2} and in this case we only have diagonal terms, so we omit the details.
\end{proof}

Now for each $\varepsilon\in\mathcal{E}$, we can apply Theorem \ref{theorem:asymptotic of S} with
\[(\bm U,\bm V, M, N) \leftarrow (\bm W, \bm G, Y, X). \] 
Hence, we have
\begin{align}\label{eq:asymptotic of B_11}
\mathscr{D}_{U, V,1}^*(M, N)=\sum_{\bm{\varepsilon}\in\mathscr{E}}c_1(\bm W,\bm G)XY\log X+\sum_{\bm{\varepsilon}\in\mathscr{E}}c_2(\bm W,\bm G, r)XY+O(R^3Yp^{\varepsilon}),
\end{align}
where $r=N/M=X/Y$, and $c_j(\bm W, \bm G) \ (j=1, 2)$ are defined by (\ref{eq:rep of c1}) and (\ref{eq:definition of c_2(u, v, r)}), respectively. Here we have used \eqref{eq:dual derivatives} and \eqref{eq:dual derivatives L1 norm} to verify that the weight functions belong to $\mathcal{F}_1^{\log}(R)$, to which Theorem \ref{theorem:asymptotic of S} also applies.

\subsection{Preliminary estimates for removing the cutoff}
The cutoff function $g$ introduced in Section \ref{sec:after poisson} allows us to apply Theorem \ref{theorem:asymptotic of S}, but complicates the evaluation of the coefficients in \eqref{eq:asymptotic of B_11}. To express these coefficients in terms of the original weight functions $U$ and $V$, we first estimate the error arising from the removal of this cutoff.

Let $Q> 1$, $U,V\in \mathcal{F}_2(Q)$. We put
\begin{align*}
{\Delta_0}=\frac{P}{R},\quad L_{\Delta_0}=\log\frac2{\Delta_0}.
\end{align*}
We introduce the following rescaled weight functions. Fix $\bm\varepsilon=(\varepsilon_1, \varepsilon_2, \delta_1, \delta_2)\in\mathcal{E}$, and let
\begin{align*}
    &\bm G_0(t)=(G_{1,0}(t), G_{2,0}(t))=\Big(\widehat U(\varepsilon_1Qt), \overline{\widehat U(\varepsilon_2Qt)}\Big),\\
    &\bm W_0(t)=(W_{1,0}(t), W_{2,0}(t))=\Big(\widehat V(\delta_1Qt), \overline{\widehat V(\delta_2Qt)}\Big).
\end{align*}
Define
\begin{align*}
    &\bm G(t)=(G_1(t), G_2(t))=g(t/P)\bm G_0(t),\\
    &\bm W(t)=(W_1(t), W_2(t))=g(t/P)\bm W_0(t).
\end{align*}
For a pair $\bm F=(F_1, F_2)$, let
\begin{align*}
 B_{\bm F}(s)=\int_0^\infty F_1(t)F_2(st)\ud t.
 \end{align*}
The error arising from the cutoff on the corresponding products of integrals is measured by
\begin{align*}
    K(s)=B_{\bm G}(s)B_{\bm W}(s)-B_{\bm G_0}(s)B_{\bm W_0}(s).
\end{align*}

The integral representations of the coefficients in \eqref{eq:asymptotic of B_11} have the same structure as those of the coefficients in Theorem \ref{theorem:asymptotic of S}, with the original weight functions replaced by the smoothly truncated Fourier transforms. This allows us to adopt the arguments in Appendix \ref{sec:appendix c21} to estimate $K(s)$ and $K'(s)$. For convenience in the subsequent analysis, we state the relevant estimates in the following two lemmas and outline the proofs in the present setting.

\begin{lemma}\label{lm:overlap}
Uniformly in the sign pattern $(\varepsilon_1, \varepsilon_2, \delta_1, \delta_2)\in\mathcal{E}$, for $s>0$, we have
\begin{align}
K(s)\ll_{\eta}\min(1,s^{-2},{\Delta_0}/s). \label{eq:H difference}
\end{align}
\end{lemma}

\begin{proof}
For $0<s\leq1$, we have
\begin{align*}
B_{\bm G}(s)-B_{\bm G_0}(s)=\int_0^\infty\big(G_1(t)-G_{1,0}(t)\bigr)G_2(st)\ud t+\int_0^\infty G_{1,0}(t)\bigl(G_2(st)-G_{2,0}(st)\big)\ud t.
\end{align*}
By the support condition of $g$ and \eqref{eq:scaled Schwartz} with $A=[2/\eta]+2$, we have
\begin{align*}
B_{\bm G}(s)-B_{\bm {G_0}}(s)\ll{\Delta_0}+\int_0^{{\Delta_0}/s}(1+t)^{-A}\ud t+P^{1-A}\ll\min(1,{\Delta_0}/s).
\end{align*}
The same estimate holds with $\bm G$ and $\bm G_0$ replaced by $\bm W$ and $\bm W_0$, respectively. Consequently,
\begin{align}\label{eq:bound K 1}
K(s)=\big(B_{\bm G}(s)-B_{\bm{G_0}}(s)\big)B_{\bm W}(s)+B_{\bm {G_0}}(s)\big(B_{\bm W}(s)-B_{\bm {W_0}}(s)\big)\ll\min(1,{\Delta_0}/s).
\end{align}

For $s>1$, by the change of variable $v=st$, we have
\begin{align*}
B_{\bm G}(s)=s^{-1}\int_0^\infty G_2(v)G_1(v/s)\ud v=s^{-1}B_{(G_2,G_1)}(1/s).
\end{align*}
Analogous identities hold for $\bm W, \bm G_0$ and $\bm W_0$. Consequently,
\[K(s)=s^{-2}[\big(B_{(G_2,G_1)}(1/s)B_{(W_2,W_1)}(1/s)-B_{(G_{2,0},G_{1,0})}(1/s)B_{(W_{2,0},W_{1,0})}(1/s)].\]
By interchanging the two components of each weight function pair, we reduce the estimate of $K(s)$ for $s>1$ to the case $0<1/s<1$, which has already been treated in \eqref{eq:bound K 1}. Hence,
\begin{align}\label{eq:bound K 2}
K(s)\ll s^{-2}\min(1,{\Delta_0} s)=\min(s^{-2},{\Delta_0}/s).
\end{align}
Combining \eqref{eq:bound K 1} and \eqref{eq:bound K 2}, we prove \eqref{eq:H difference}. The implied constant depends at most on $\eta$, since it suffices to take $J=[2/\eta]+3$ in \eqref{eq:Sobolevnorm}.
\end{proof}

\begin{lemma}\label{lm:derivative}
Uniformly for $0<r_0<1$, we have
\begin{align*}
\int_{r_0}^\infty |K'(s)|\ud s \ll_{\eta}\min(1,{\Delta_0}/r_0)+{\Delta_0},
\end{align*}
and
\begin{align*}
\sum_{n\ge1}\frac{1}{n^3} \int_1^\infty \Big| K’\Big(\frac{u}{n}\Big)\Big|\ud u \ll_{\eta}{\Delta_0} L_{\Delta_0}.
\end{align*}
\end{lemma}

\begin{proof}
For each component $F$ of $\bm G$ or $\bm W$, let $F_0$ denote the corresponding component without the cutoff. Put
\begin{align*}
    e_F(t)=F_0(t)-F(t)=(1-g(t/P))F_0(t).
\end{align*}
By the support of $g$, the rapid decay of the Fourier transforms and $Q\dd_0\le 1$, we have
\begin{align}\label{eq:eF}
&e_F(t)\ll\mathbf{1}_{t<{\Delta_0}}+\dd_0(1+t)^{-3},\notag\\
&e_F'(t)\ll{\Delta_0}^{-1}\mathbf{1}_{t<{\Delta_0}}+\dd_0(1+t)^{-3}.
\end{align}
The first statement is a direct consequence of applying the argument of Lemma \ref{lm:overlap} with the bound \eqref{eq:eF} for $e_F'(t)$. (One can also adopt the method of Lemma \ref{lm:F.5}, which is essentially the same). The second statement can be obtained by applying the argument of Corollary \ref{lm:remove c21 lemma 3} with $K(u/n)/n^2$ instead of $A_{n, V}(u)^2-1/\max (n,u)^2$. The implied constants depend at most $\eta$, since we can take $J=[2/\eta]+10$ in \eqref{eq:Sobolevnorm} throughout the proof.
\end{proof}

\subsection{Integral transforms of coefficients}In this section, we analyze the main-term coefficients in \eqref{eq:asymptotic of B_11}. We combine all $\varepsilon\in\mathscr{E}$ and use integral transforms to get some useful expressions. 

\begin{proposition}\label{prop:sum of sigma_1i}
\begin{align}\label{eq:sum of sigma_1i}
\sum_{\bm{\varepsilon}\in\mathscr{E}}c_1(\bm W, \bm G)=\frac{1}{Q^2p^{2\eta}}c_1(U, V)+O\Big(\frac {L_{\Delta_0}}{Rp^{\eta}}\Big).
\end{align}

\end{proposition}

\begin{proof}
For each fixed $\bm\varepsilon=(\varepsilon_1,\varepsilon_2,\delta_1,\delta_2)\in\mathcal E$, we first note that
\begin{align*}
\int_0^\infty W_2(r)W_1(rt)\ud r=B_{(W_2,W_1)}(t),\qquad \int_0^\infty G_1(s)G_2(st)\ud s=B_{(G_1,G_2)}(t).
\end{align*}
Consequently,
\begin{align*}
c_1(\bm W,\bm G)=\frac1{\zeta(2)P^2}\int_0^\infty B_{(W_2,W_1)}(t)B_{(G_1,G_2)}(t)\ud t.
\end{align*}
Applying Lemma~\ref{lm:overlap}, we have
\begin{align*}
B_{(W_2,W_1)}(t)B_{(G_1,G_2)}(t)-B_{(W_{2,0},W_{1,0})}(t)B_{(G_{1,0},G_{2,0})}(t)\ll\min(1,t^{-2},{\Delta_0}/t).
\end{align*}
Thus the error from removing the cutoff function $g$ is bounded by
\begin{align*}
\ll\frac1{P^2}\int_0^\infty\min(1,t^{-2},{\Delta_0}/t)\ud t=\frac{2{\Delta_0}}{P^2}\Big(1+\log\frac1{\Delta_0}\Big)\ll \frac {L_{\Delta_0}}{Rp^{\eta}}.
\end{align*}
Hence,
\begin{align*}
    c_1(\bm W, \bm G)=\frac{1}{\zeta(2)Q^2p^{2\eta}}\iiint_{(\bR^+)^3} \overline{\hat{V}(\delta_2r)}\hat{V}(\delta_1rt)\hat{U}(\varepsilon_1s)\overline{\hat{U}(\varepsilon_2st)}\ud r \ud s\ud t+O\Big(\frac {L_{\Delta_0}}{Rp^{\eta}}\Big),
\end{align*}
where, in the last step, we change $r\mapsto r/Q$ and $s\mapsto s/Q$. 
By changing variables $x=\varepsilon_2st$, $y=\delta_1rt$ and $z=\varepsilon_1\varepsilon_2/t$, we have
\begin{align*}
    c_1(\bm W, \bm G)=\frac{1}{\zeta(2)Q^2p^{2\eta}}\iiint_{\mathcal{O}_{\bm\varepsilon}}\overline{\hat{U}(x)}\hat{U}(xz)\hat{V}(y)\overline{\hat{V}(yz)}\ud x \ud y\ud z+O\Big(\frac {L_{\Delta_0}}{Rp^{\eta}}\Big),
\end{align*}
where
\begin{align*}
    \mathcal{O}_{\bm\varepsilon}=\{(x, y, z): \sgn(x)=\varepsilon_2, \sgn(y)=\delta_1, \sgn(z)=\varepsilon_1\varepsilon_2\}.
\end{align*}
It's easy to see that the map
\begin{align*}
    &\Theta: \mathscr{E} \to \{\pm 1\}^3\\
    &\Theta(\varepsilon_1, \varepsilon_2, \delta_1, \delta_2)\mapsto (\varepsilon_2, \delta_1, \varepsilon_1\varepsilon_2)
\end{align*}
is a bijection. Hence, 
\begin{align*}
\bR^3=\Big(\bigcup_{\bm\varepsilon\in\mathscr{E}}\mathcal{O}_{\bm\varepsilon}\Big)\bigcup \mathcal{N}_0,
\end{align*}
where $\mathcal{N}_0$ is a set of measure zero. Now we have
\begin{align}\label{eq:b_1}
\sum_{\bm{\varepsilon}\in\mathscr{E}}c_1(\bm W, \bm G)=\frac{1}{\zeta(2)Q^2p^{2\eta}}\iiint_{\bR^3} \overline{\hat{U}(x)}\hat{U}(xz)\hat{V}(y)\overline{\hat{V}(yz)}\ud x \ud y\ud z+O\Big(\frac {L_{\Delta_0}}{Rp^{\eta}}\Big).
\end{align}
By Parseval's identity
\[\int_{\bR}\overline{\hat{U}(x)}\hat{U}(xz)\ud x=\int_{\bR} U(x)U(xz)\ud x,\]
we can see that the integral on the RHS of (\ref{eq:b_1}) equals 
\begin{align*}
\iiint_{\bR^3} U(x)U(xz)V(y)V(yz)\ud x\ud y\ud z.
\end{align*}
Thus we complete the proof.
\end{proof}

Now we turn to analyze $\sum_{\bm{\varepsilon}\in\mathscr{E}}c_2(\bm W,\bm G, r)$. Recall that 
\begin{align*}
c_2(\bm W, \bm G, r)=c_{21}(\bm W, \bm G)+\frac{1}{r}c_{21}'(\bm W, \bm G, r)+c_{22}(\bm W, \bm G)+c_{23}(\bm W, \bm G),
\end{align*}
where $c_{21}(\bm W, \bm G)$, $c_{21}'(\bm W, \bm G, r)$, $c_{22}(\bm W, \bm G)$ and $c_{23}(\bm W, \bm G)$ are defined by Proposition \ref{prop:c21 rep}, (\ref{eq:c21' rep}), (\ref{eq:rep c22}) and Proposition \ref{prop:c23 rep}.

\begin{proposition}\label{prop:dual c2 summation}
    \begin{align*}
\sum_{\bm{\varepsilon}\in\mathscr{E}} c_2(\bm W, \bm G, r)&=\sum_{\bm{\varepsilon}\in\mathscr{E}}\big(c_{21}(\bm W, \bm G)+\frac{1}{r}c_{21}'(\bm W, \bm G, r)+c_{22}(\bm W, \bm G)+c_{23}(\bm W, \bm G)\big)\notag\\
&=\frac{1}{Q^2p^{2\eta}}\big(-(\log (Qp^{\eta})+\gamma+\log 2\pi)c_1(U, V)+c_2'(U, V,r)-c_6(V, U) \big)+O\Big(\frac{L^2_{\Delta_0}}{Rp^{\eta}}\Big),
\end{align*}
where 
\begin{align}
    &c_2'(U, V; r)=c_{21}(U, V)+\frac{1}{r}c_{21}'(U, V, r)+c_{22}(U, V),\notag\\
    &c_6(V,U)=\frac{1}{\zeta(2)}\iiint_{\bR^3}V(z)V(xz)U(y)\ud x\ud y\ud z\int_{\bR}\frac{U(xy+r)-U(xy)\mathbf{1}_{\vert r\vert \le 1}}{2\vert r\vert}\ud r.\label{eq:definition of c_6}
\end{align}
\end{proposition}

In fact, Proposition \ref{prop:dual c2 summation} is an immediate consequence of the following lemma.
\begin{lemma}\label{lm:fourier invariant integral 1}
We have
\begin{align}
    &\sum_{\bm{\varepsilon}\in\mathscr{E}}c_{21}(\bm W, \bm G)=\frac{c_{21}(U, V)}{Q^2p^{2\eta}}+O\Big(\frac{L^2_{\Delta_0}}{Rp^{\eta}}\Big),\label{eq:c21 fourier}\\
    &\sum_{\bm{\varepsilon}\in\mathscr{E}}c_{21}'(\bm W, \bm G, r)=\frac{c_{21}'(U,  V, r)}{Q^2p^{2\eta}}+O\Big(\frac{rL^2_{\Delta_0}}{Rp^{\eta}}\Big),\label{eq:c21' fourier}\\
    &\sum_{\bm{\varepsilon}\in\mathscr{E}}c_{22}(\bm W, \bm G)=\frac{1}{Q^2p^{2\eta}}\Big(2\gamma-\frac{\zeta'(2)}{\zeta(2)}\Big)c_1(U, V)+O\Big(\frac{L^2_{\Delta_0}}{Rp^{\eta}}\Big),\label{eq:c22 fourier}\\
    &\sum_{\bm{\varepsilon}\in\mathscr{E}}c_{23}(\bm W, \bm G)=-\frac{(\gamma+\log (2\pi Qp^{\eta}))c_1(U, V)+c_6(V, U)}{Q^2p^{2\eta}}+O\Big(\frac{L^2_{\Delta_0}}{Rp^{\eta}}\Big).\label{eq:c23 fourier}
\end{align}
\end{lemma}

\begin{proof}
\textbf{(i) Proof of \eqref{eq:c21 fourier} and \eqref{eq:c21' fourier}.} We prove \eqref{eq:c21 fourier}, the proof of \eqref{eq:c21' fourier} being analogous. We apply Proposition \ref{prop:c21 rep} with $\bm U\leftarrow\bm W=(W^{\delta_1}, \overline{W^{\delta_2}})$ and $\bm V\leftarrow\bm G=(G^{\varepsilon_1}, \overline{G^{\varepsilon_2}})$. We first estimate the errors arising from removing the cutoff $g$ in these weight functions. To do this, the first and second terms in Proposition \ref{prop:c21 rep} can be handled by the same method as in the proof of Proposition \ref{prop:sum of sigma_1i}, which gives an error term $O (L^2_{\Delta_0}/Rp^{\eta})$. For the third term, one can apply Lemma \ref{lm:derivative} to get an error term $O(L^2_{\Delta_0}/Rp^{\eta})$. Hence, after summing over all the sign patterns, we obtain
\begin{align}\label{eq:sum of mathfrak T}
\zeta(2)Q^2&p^{2\eta}\sum_{\bm{\varepsilon}\in\mathscr{E}}c_{21}(\bm W, \bm G)=\sum_{n\ge 1}\iint_{\bR^2} \overline{\hat{U}(x)}\hat{U}(nx)\hat{V}(y)\overline{\hat{V}(ny)}\ud x\ud y\\
&-\sum_{n\ge 1}\frac{1}{n}\iint_{\bR^3} \mathbf{1}_{[0, 1/n]}(w)\hat{U}(x)\overline{\hat{U}(xw)}\overline{\hat{V}(y)}\hat{V}(yw)\ud x\ud y\ud w\notag\\
&+\sum_{n\ge 1}\int_1^{\infty}\{u\}\ud u \iint_{\bR^2}\hat{U}(nx)\overline{\hat{V}(ny)}\Big(x\overline{\hat{U}'(ux)}\hat{V}(uy)+y\overline{\hat{U}(ux)}\hat{V}'(uy)\Big)\ud x\ud y+O\Big(\frac {Q^2p^{\eta}}{R}L^2_{\Delta_0}\Big)\notag.
\end{align}
By Parseval's identity, for $F, H\in\{U, V\}$ and $a, b\neq 0$, we have
\[\int_{\bR}\widehat{F}(ax)\overline{\widehat{H}(bx)}\ud x=\int_{\bR}F(bx)H(ax)\ud x.\]
Differentiating with respect to $b$, we also have
\[\int_{\bR}x\widehat{F}(ax)\overline{\widehat{H}'(bx)}\ud x=\int_{\bR}xF'(bx)H(ax)\ud x.\]
Applying these identities to the three terms on the RHS of \eqref{eq:sum of mathfrak T} and comparing the resulting expression with Proposition \ref{prop:c21 rep}, we have
\begin{align*}
    Q^2p^{2\eta}\sum_{\bm{\varepsilon}\in\mathscr{E}}c_{21}(\bm W, \bm G)=c_{21}(V, U)+O\Big(\frac {Q^2p^{\eta}}{R}L^2_{\Delta_0}\Big)=c_{21}(U, V)+O\Big(\frac {Q^2p^{\eta}}{R}L^2_{\Delta_0}\Big),
\end{align*}
where the last equality follows from the symmetry of $c_{21}(U, V)$. This proves \eqref{eq:c21 fourier}. The proof of \eqref{eq:c21' fourier} follows similarly, using the integral representation \eqref{eq:c21' rep}.

\textbf{(ii) Proof of \eqref{eq:c22 fourier}.} This is a direct consequence of combining  \eqref{eq:rep c22} and \eqref{eq:sum of sigma_1i}.

\textbf{(iii) Proof of \eqref{eq:c23 fourier}.} For a fixed $\bm\varepsilon\in\mathscr{E}$, Proposition \ref{prop:c23 rep} gives an integral over $\bR^3$. Since all four weight functions are supported on $\bR^+$, the domain of integration reduces to $(\bR^+)^3$. Removing the cutoff $g$ as before, we obtain
\begin{align*}
    \zeta(2)Q^2p^{2\eta}\ c_{23}(\bm W, \bm G)=&\iiint_{(0, \infty)^3} \overline{\hat{V}(\delta_2r)}\hat{V}(\delta_1rt)\hat{U}(\varepsilon_1s)\overline{\hat{U}(\varepsilon_2st)}\log\Big(\frac{st}{Qp^{\eta}}\Big) \ud r \ud s\ud t+O\Big(\frac {Q^2p^{\eta}}{R}L^2_{\Delta_0}\Big).
\end{align*}
By changing variables $x=\delta_2 r$, $y=\varepsilon_1 s$ and $z=\delta_1\delta_2 t$, we have $st=\vert yz\vert$. And the domain of integration becomes $\mathcal{O}'_{\bm\varepsilon}=\{(x, y, z): \sgn(x)=\delta_2, \sgn(y)=\varepsilon_1, \sgn(z)=\delta_1\delta_2\}$. Summing  over all $\bm\varepsilon\in\mathscr{E}$ as in the proof of Proposition \ref{prop:sum of sigma_1i}, we obtain
\begin{align*}
\zeta(2)Q^2p^{2\eta}\sum_{\bm{\varepsilon}\in\mathscr{E}}c_{23}(\bm W, \bm G)=&\iiint_{\bR^3} \overline{\hat{V}(x)}\hat{V}(xz)\hat{U}(y)\overline{\hat{U}(yz)}\log \vert yz\vert \ud x \ud y\ud z\notag\\
&-\log (Qp^{\eta})\iiint_{\bR^3} \overline{\hat{V}(x)}\hat{V}(xz)\hat{U}(y)\overline{\hat{U}(yz)}\ud x\ud y\ud z+O\Big(\frac {Q^2p^{\eta}}{R}L^2_{\Delta_0}\Big).
\end{align*}
In fact, the second integral on the RHS equals $\zeta(2)c_1(\bm U, \bm V)$, as argued in the proof of Proposition \ref{prop:sum of sigma_1i}. By the argument used in the proof of Proposition \ref{prop:c23 rep} and the identity $\hat{U}(-x)=\overline{\hat{U}(x)}$, we deduce that
\begin{align*}
    \iiint_{\bR^3} \overline{\hat{V}(x)}\hat{V}(xz)\hat{U}(y)\overline{\hat{U}(yz)}\log \vert z\vert \ud x \ud y\ud z=0.
\end{align*}
Hence, we have
\begin{align*}
\zeta(2)Q^2p^{2\eta}\sum_{\bm{\varepsilon}\in\mathscr{E}}c_{23}(\bm W, \bm G)=&\iiint_{\bR^3} \overline{\hat{V}(x)}\hat{V}(xz)\hat{U}(y)\overline{\hat{U}(yz)}\log \vert y\vert \ud x \ud y\ud z\notag\\
&\quad\quad -\zeta(2)\log (Qp^{\eta})c_1(U, V) +O\Big(\frac {Q^2p^{\eta}}{R}L^2_{\Delta_0}\Big).
\end{align*}
Then \eqref{eq:c23 fourier} follows by Lemma \ref{lm:fourier of log} below and the symmetry $c_1(U, V)=c_1(V, U)$.
\end{proof}

\begin{lemma}\label{lm:fourier of log}
\begin{align*}
\iiint_{\bR^3} \overline{\hat{V}(x)}\hat{V}(xz)\hat{U}(y)\overline{\hat{U}(yz)}\log\vert y\vert\ud x\ud y\ud z=-\zeta(2)\big((\gamma+\log(2\pi)) c_1(V, U)+c_6(V, U)\big).
\end{align*}
\end{lemma}

\begin{proof}
For $z\in\bR-\{0\}$, we define $f_z(w)=U(-w/z)/\vert z\vert$ and 
\[U* f_z(y)=\int_{\bR} U(y-t)f_z(t)\ud t.\]
Noting that\[\hat{U}(y)\overline{\hat{U}(yz)}=\widehat{U*f_z}(y),\]
we can apply Lemma \ref{lm:fourier of lnx} by taking $\varphi=U* f_z$ to get
\begin{align}\label{eq:lemma log fourier}
&\int_{-\infty}^{\infty}\log\vert y\vert \ \widehat{U* f_z}(y)\ud y\notag\\
=&-(\gamma+\log (2\pi))  U* f_z(0)-\int_{\vert y\vert\le 1}\frac{U* f_z(y)-U* f_z(0)}{2\vert y\vert}\ud y-\int_{\vert y\vert\ge 1}\frac{U* f_z(y)}{2\vert y\vert}\ud y\notag\\
=&-(\gamma+\log (2\pi)) \int_{\bR} U(tz)U(t)\ud t-\int_{\bR}U(t)\ud t\int_{\bR}\frac{U(y+tz)-U(tz)\mathbf{1}_{\vert y\vert \le 1}}{2\vert y\vert}\ud y.
\end{align}
We then multiply both sides of (\ref{eq:lemma log fourier}) by $\overline{\hat{V}(x)}\hat{V}(xz)$ and integrate over $x$ and $z$. By Parseval's identity, the first term in \eqref{eq:lemma log fourier} becomes
\begin{align*}
-(\gamma+\log (2\pi)) \iiint_{\bR^3}\hat{V}(x)\overline{\hat{V}(xz)}U(tz)U(t)\ud x\ud z\ud t=-(\gamma+\log (2\pi)) \zeta(2)c_1(V, U).
\end{align*}
And the second term in \eqref{eq:lemma log fourier} becomes $-\zeta(2)c_6(V, U)$. Thus we complete the proof.
\end{proof}

\subsection{The fourth moment $\fS_{U, V}(M, N)$}
Define
\begin{align}\label{eq:def of c2 bar}
\overline{c_2}(U, V; r)=(-\gamma-\log 2\pi)c_1(U, V)+c_2'(U, V; r)-c_6(V, U).
\end{align}
Combining Lemma \ref{lm:difference between D_1^* and D_1},  Propositions \ref{prop:sum of sigma_1i} and \ref{prop:dual c2 summation}, we have
\begin{equation}\label{eq:sum of B_1i}
\begin{split}
\mathscr{D}_{U, V,1}^*(M,N)=
c_1(U, V)\frac{p^2}{\m\n}\log\frac{p}{\m}+\overline{c_2}(U, V; r)\frac{p^2}{\m\n}+O\Big(R^3Yp^{\varepsilon}+\frac{XYp^{\varepsilon}}{R} \Big).
\end{split}
\end{equation}
\begin{theorem}\label{thm:long}
Let $\eta> 0$ be fixed, $U, V\in\cF_2(Q)$ and $p^{1/2+2\eta}Q\le\n\le\m<p$. Then, for any $\varepsilon>0$, we have
\begin{align*}
\fS_{U, V}(M, N)=c_1(U, V)\m\n\log\frac{p}{\m}+\overline{c_2}(U, V; r)\m\n+O(Q^{7/4}M^{5/4}Np^{-1/4+\varepsilon}),
\end{align*}
where implied constants depend at most on $(\varepsilon, \eta)$.
\end{theorem}
\begin{proof}
When $MQ^{7}>p^{1-7\eta}$, the result is trivial. Suppose that $MQ^{7}\le p^{1-7\eta}$, by taking $R=X^{1/4}$ in \eqref{eq:sum of B_1i}, which satisfies \eqref{eq:R restriction in Possion}, we obtain an error term $O(Q^{7/4}M^{5/4}Np^{-1/4+7\eta/4+\varepsilon})$. To remove the factor $p^{7\eta/4}$ from the error term, for any fixed $\varepsilon>0$, we choose $\eta_0=\min\{\eta,2\varepsilon/7\}$. Repeating the arguments in this section with $\eta$ replaced by $\eta_0$ and $\varepsilon$ replaced by $\varepsilon/2$, we see the dependence on $p^{O(\eta)}$ can be absorbed into the $p^{\varepsilon}$ term. The proof is completed by combining (\ref{eq:B}), (\ref{eq:D2}) and (\ref{eq:sum of B_1i}). The implied constant depends at most on $(\varepsilon, \eta)$, since we only need $\Vert U\Vert_{J, Q}$ and $\Vert V\Vert_{J, Q}$ with $J=[2027/\eta]+10$, as mentioned in \eqref{eq:sobolev J-2}. 
\end{proof}

\section{Analysis of Coefficients’ Variation}\label{section: transition}

In this section, we assume $U, V\in\cF_2(Q)$. Recall that $q=MN/p$. In Theorems \ref{thm:short}, \ref{thm:mid} and \ref{thm:long}, we have established asymptotic formulas for $\fS_{U, V}(M, N)$ in different ranges of $M$ and $N$:

\begin{itemize}
    \item When $1\le\n\le\m$ and $MN\le p$,
    \[\fS_{U, V}(M, N)\sim c_1(U, V)\m\n\log\n+c_2(U, V, r)\m\n-c_3(U, V)\frac{(\m\n)^2}{p}.\]
    \item When $p^{1/2-\eta}\le\n\le\m\le p^{1/2+2\eta}Q$,
    \begin{align*}
         \fS_{U, V}(M, N)\sim& \Big(c_1(U, V)-c_1^*(U, V; q)\frac{\log q}{\log\n}\Big)\m\n\log\n\\
         &\ \ \ \ +\widetilde{c_2}(U, V; r, q)\m\n-c_3^{\flat}(U, V; q)\frac{(\m\n)^2}{p}+2c_7^*(U, V; q)p.
    \end{align*}
    \item When $p^{1/2+2\eta}Q\le\n\le\m<p$,
    \[\fS_{U, V}(M, N)\sim c_1(U, V)\Big(1-\frac{\log q}{\log\n} \Big)\m\n\log\n+\overline{c_2}(U, V; r)\m\n.\]
\end{itemize}

In the following, we will show that when $MN\le p$, the second formula above matches the first one, and when $\m\ge \n\ge p^{1/2+\eta}Q$, the second formula matches the third one. To prove this, we should analyze how each coefficient in the second formula changes when $\m$ and $\n$ are in these two ranges.

\begin{proposition}\label{prop:transition 1}
When $MN\le p$, we have

\begin{enumerate}[label={\rm (\roman*)}]

\item $c_1(U, V)-c_1^*(U, V; q)\log q/\log\n=c_1(U, V).$
\item $\widetilde{c_2}(U, V; r, q)=c_2(U, V, r).$
\item $c_3^{\flat}(U, V; q)=c_3(U, V).$
\item $c_7^*(U, V; q)=0.$
\end{enumerate}
\end{proposition}
\begin{proof}
If $MN\le p$, then $q^{-1}\ge 1$. Since the supports of $U$ and $V$ are contained in $(0,1]$, we have $xy\le 1$ whenever $U(x)V(y)\neq 0$. Moreover $xyz=(xz)y\le 1$ whenever $U(z)U(xz)V(y)V(xy)\neq 0$. It follows that $c_1^*(U, V; q)=0$, and thus the first statement holds. The remaining statements follow similarly.
\end{proof}

To observe the transition phenomenon of the coefficients when $\m\ge \n\ge p^{1/2+\eta}Q$, we need to discuss certain integrals. We define
\begin{align*}
c_{25}^{*}(U, V; q)&=\frac{1}{\zeta(2)}\underset{xyz>q^{-1}}{\iiint}U(z)U(xz)V(y)V(xy)\log z\ud x\ud y\ud z,\\
c_6^*(U, V; q)&=\frac{1}{\zeta(2)}\underset{xyz>q^{-1}}{\iiint}U(z)U(xz)V(y)\ud x\ud y\ud z\int_0^{\infty}\frac{V(xy-r)-V(xy)\one (r)}{r}\ud r.
\end{align*}
In fact, by changing variables in \eqref{eq:c24*} with $(x, y, z)\mapsto (x^{-1}, xy, xz)$ and interchanging $y$ and $z$, one can derive that 
\begin{align}\label{eq:c25 and c24 relation}
    c_{24}^*(U, V; q)=c_{25}^*(U, V; q)+c_{25}^*(V, U; q).
\end{align}

\begin{lemma}\label{lm:c24-c4}
\begin{align*}
c_{24}^*(U,V; q)-c_4^*(U,V; q)&= \gamma c_1^*(U,V; q)+c_{25}^*(U, V; q)+c_6^*(U,V; q).
\end{align*}
In particular, 
\begin{align*}
\frac{1}{2}c_{24}^*(V,V; q)-c_4^*(V,V; q)&= \gamma c_1^*(V,V; q)+c_6^*(V,V; q).
\end{align*}
\end{lemma}

\begin{proof}
By definition, 
\begin{align}\label{eq:c24-c4 def}
\zeta(2)(c_{24}^*(U,V; q)-c_4^*(U,V; q))=\iiint_{xyz>q^{-1}}&U(z)U(xz)V(y)\notag\\
&\times\int_0^\infty\Big(\frac{1}{1+t}V\Big(\frac{xy}{1+t}\Big)-V(xy)e^{-xyzt}\Big)\frac{\ud t}{t}\ud x \ud y \ud z.
\end{align}
We first write the inner integral as
\begin{align*}
\int_0^\infty\Big(\frac{1}{1+t}V\Big(\frac{xy}{1+t}\Big)-V(xy)e^{-xyzt}\Big)\frac{\ud t}{t} &= \int_0^\infty\frac{V(\frac{xy}{1+t})-V(xy)}{t(1+t)}\ud t+V(xy)\int_0^\infty\Big(\frac{1}{1+t}-e^{-xyzt}\Big)\frac{\ud t}{t}.
\end{align*}
Both integrals on the RHS absolutely converge. In the first integral, by changing variables $r=xyt/(1+t)$, we have
\begin{align*}
\int_0^\infty\frac{V(\frac{xy}{1+t})-V(xy)}{t(1+t)}\ud t&= \int_0^\infty\frac{V(xy-r)-V(xy)\mathbf{1}_{(0,xy)}(r)}{r}\ud r\\
&=\int_0^\infty\frac{V(xy-r)-V(xy)\mathbf{1}_{(0,1)}(r)}{r}\ud r-V(xy)\log(xy),
\end{align*}
where, in the last step, we use
\begin{align*}
\int_0^\infty\frac{\mathbf{1}_{(0,xy)}(r)-\mathbf{1}_{(0,1)}(r)}{r}\ud r=\log(xy).
\end{align*}
For the second integral, we write
\begin{align*}
    \int_0^\infty\Big(\frac{1}{1+t}-e^{-xyzt}\Big)\frac{\ud t}{t}=\int_0^\infty\Big(\frac{1}{1+t}-\mathbf{1}_{(0,1)}(t)\Big)\frac{\ud t}{t} +\int_0^\infty\Big(\mathbf{1}_{(0,1)}(t)-e^{-t}\Big)\frac{\ud t}{t}+\int_0^\infty\Big(e^{-t}-e^{-xyzt}\Big)\frac{\ud t}{t}.
\end{align*}
The first integral on the RHS above equals zero. For the remaining two integrals, we use
\begin{align*}
\int_0^\infty\Big(\mathbf{1}_{(0,1)}(t)-e^{-t}\Big)\frac{dt}{t}=\gamma,
\end{align*}
and
\begin{align*}
\int_0^\infty\Big(e^{-t}-e^{-xyzt}\Big)\frac{dt}{t} &= \log(xyz),
\end{align*}
(see \cite[(8.367.12)]{GR07} and \cite[(1.3.28)]{SC11}, respectively), getting
\begin{align*}
\int_0^\infty\Big(\frac{1}{1+t}-e^{-xyzt}\Big)\frac{\ud t}{t}= \gamma+\log(xyz).
\end{align*}
Hence,
\begin{align*}
\int_0^\infty\Big(\frac{1}{1+t}V\Big(\frac{xy}{1+t}\Big)-V(xy)e^{-xyzt}\Big)\frac{\ud t}{t}= \int_0^\infty\frac{V(xy-r)-V(xy)\mathbf{1}_{(0,1)}(r)}{r}\ud r+\gamma V(xy)+V(xy)\log z.
\end{align*}
Substituting this into \eqref{eq:c24-c4 def} and using the definitions of $c_1^*(U,V; q)$, $c_{25}^*(U,V; q)$ and $c_6^*(U,V; q)$, we get the first statement. The second statement follows from \eqref{eq:c25 and c24 relation}.
\end{proof}

\begin{lemma}\label{lm:c5 transition}
If $MN\le p$, then
\[c_5^*(U, V; q)=0.\]
If $\m\ge \n\ge p^{1/2+\eta}Q$, then for any half-integer $A>2$,
\begin{align*}
c_5^*(U, V; q)\ll_{A}Q^2(Q^2/q)^A,
\end{align*}
in particular,
\begin{align}\label{eq:c5<p^-2027}
c_5^*(U, V; q)\ll_{\eta}p^{-2027}.
\end{align}
\end{lemma}
\begin{proof}
The first statement is straightforward due to the supports of $U$ and $V$. When $\m\ge \n\ge p^{1/2+\eta}Q$, the restriction $xy>q^{-1}$ in (\ref{eq:c_5}) can be removed. By \eqref{eq:Y Mellin representation}, we may rewrite (\ref{eq:c_5}) as
\begin{align*}
c_5^*(U,V; q) &= \frac{1}{2\pi i\zeta(2)}\int_{(-1-\varepsilon)}\widetilde Y_{U,V}(r)\zeta(r)\zeta(1+r)q^r\ud r, \qquad 0<\varepsilon<1.
\end{align*}
Applying \eqref{eq:Y Mellin decay} with $J=2A+2$, we obtain
\begin{align*}
\widetilde Y_{U,V}(-A+i\tau)\ll_A Q^{2A+2}(1+|\tau|)^{-2A-2}.
\end{align*}
Now we shift the $r$-line of integration to $\Re r=-A$. The possible poles of $\widetilde Y_{U,V}(r)$ are simple and occur at negative integers $r=-j$ with $j\ge 2$. At each such point, either $\zeta(r)$ or $\zeta(1+r)$ vanishes. Consequently, all possible poles between the two contours are removable.
On $\Re r=-A$, by Lemma \ref{lm:zeta}, 
\[\zeta(r)\zeta(1+r)\ll (1+|\tau|)^{2A}.\]
Combining these estimates, we have
\begin{align*}
c_5^*(U,V; q)&\ll_A q^{-A}Q^{2A+2}\int_{\bR}(1+|\tau|)^{-2}\ud \tau \ll_A Q^2\Big(\frac{Q^2}{q}\Big)^A.
\end{align*}
This proves the bound for any half-integer $A>2$. For the last bound, we choose $A=[2029/(2\eta)]+3/2$ so that $2\eta A\ge 2029$. Since $q\ge p^{2\eta}Q^2$ and $Q<p$, we obtain
\begin{align*}
c_5^*(U,V; q)\ll_A Q^2p^{-2\eta A}\le p^{2-2\eta A}\le p^{-2027}.
\end{align*}
This completes the proof.
\end{proof}

Now we begin to analyze the transition process when $\m\ge \n\ge p^{1/2+\eta}Q$. We first claim some formulas which will be used below in this range. Firstly, by changing variables $(x, y, z)\mapsto (x^{-1}, xy, xz)$ and then exchanging $y$ and $z$, we obtain 
\begin{align}\label{eq:c23 and c25}
    c_{23}(U, V)=c_{25}^*(V, U; q).
\end{align}
Moreover, $c_1^*(U, V; q)$ and $c_{24}^*(U, V; q)$ are symmetric in $U, V$, and by (\ref{eq:simplify c4^*}), we also have $c_4^*(U, V; q)=c_4^*(V, U; q)$. Applying Lemma \ref{lm:c24-c4} with $(U, V)$ and $(V, U)$, respectively, and then subtracting them, we get
\begin{align}\label{eq:c6 and c25}
    c_6^*(U, V; q)-c_6^*(V, U; q)=c_{25}^*(V, U; q)-c_{25}^*(U, V; q).
\end{align}
Combining \eqref{eq:c23 and c25} and \eqref{eq:c6 and c25}, we get
\begin{align}\label{eq:relation c6 and -c6}
    c_{23}(U, V)-c_{25}^*(U, V; q)-c_6^*(U, V; q)=-c_6^*(V, U; q).
\end{align}

\begin{proposition}\label{prop:transition 2}
When $\m\ge \n\ge p^{1/2+\eta}Q$, we have
\begin{enumerate}[label={\rm (\roman*)}]
\item  $c_1(U, V)-c_1^*(U, V; q)\log q/\log\n=c_1(U, V)(1-\log q/\log\n ).$
\item  $c_3^{\flat}(U, V; q)=0.$
\item  $c_6^*(U, V; q)=c_6(U, V)$. 
\item  $\widetilde{c_2}(U, V; r, q)=\overline{c_2}(U, V; r)+O_\eta(p^{-2027}).$
\item  $c_7^*(U, V; q)=0.$
\end{enumerate}
\end{proposition}
\begin{proof}
The first and the second statements are trivial. 
For (iii), the support conditions on $U$ and $V$ imply that $xyz=(xz)y\gg Q^{-2}$ whenever $U(z)U(xz)V(y)\neq 0$. Since $q=MN/p\ge p^{2\eta}Q^2$, we have $q^{-1}<Q^{-2}$ . Thus the restriction $xyz>q^{-1}$ in the definition of $c_6^*(U ,V; q)$ can be removed. Let $C_-$ denote the integral with the restriction $xyz>q^{-1}$ removed. Then
\begin{align*}
    c_6^*(U, V; q)=C_-.
\end{align*}
It remains to show that
\begin{align}\label{eq:C+=C-}
    C_-=C_+,
\end{align}
where
\begin{align*}
    C_+=\frac{1}{\zeta(2)}\iiint_{\bR^3} &U(z)U(xz)V(y)\ud x\ud y\ud z\int_{0}^{\infty}\frac{V(xy+r)-V(xy)\mathbf{1}_{(0,1)}(r)}{r}\ud r.
\end{align*}
If so, then by (\ref{eq:definition of c_6}), one can see that
\begin{align*}
    c_6(U, V)=\frac{1}{2}(C_-+C_+)=C_-.
\end{align*}
To prove (\ref{eq:C+=C-}), for $0<\varepsilon<1$, we put
\begin{align*}
    C_{\pm}(\varepsilon)&=\frac{1}{\zeta(2)}\iiint_{\bR^3}U(z)U(xz)V(y)\Big(\int_{\varepsilon}^{\infty}\frac{V(xy\pm r)-V(xy)\one(r)}{r}\ud  r\Big)\ud x\ud y\ud z\\
    &=\frac{1}{\zeta(2)}\iiint_{\bR^3}U(z)U(xz)V(y)\Big(\int_{\varepsilon}^{\infty}\frac{V(xy\pm r)}{r}\ud  r+V(xy)\log\varepsilon\Big)\ud x\ud y\ud z
\end{align*}
Then $C_{\pm}(\varepsilon)\to C_{\pm}$ as $\varepsilon\to 0^+$, since $V(xy\pm r)-V(xy)\ll r\Vert V'\Vert_{\infty}$. In the second line of the above for $C_{-}(\varepsilon)$, we change variables $(x, y, z, r)\mapsto(xz, xy-r, x^{-1}, r/x)$ in the term containing the $r-$integral, and $(x, y, z)\mapsto(xz,xy, x^{-1})$ in the logarithmic term. These substitutions give
\begin{align*}
    C_{-}(\varepsilon)=\frac{1}{\zeta(2)}\iiint_{\bR^3}U(x)U(xz)V(y)\Big(\int_{\varepsilon z}^{\infty}\frac{V(yz+r)}{r}\ud r+V(yz)\log\varepsilon\Big)\ud x\ud y\ud z.
\end{align*}
On the other hand, interchanging $x$ and $z$ in $C_{+}(\varepsilon)$, we obtain the same expression with the lower limit $\varepsilon$. Hence,
\begin{align*}
    \underset{\varepsilon\to 0^+}{\lim}(C_-(\varepsilon)-C_+(\varepsilon))=-\frac{1}{\zeta(2)}\iiint_{\bR^3}U(x)U(xz)V(y)V(yz)\log z\ud x\ud y\ud z.
\end{align*}
Finally, by changing $(x, y, z)\mapsto (xz, yz, z^{-1})$, one can see the integral vanishes and thus $C_-=C_+$. This proves (iii).

For (iv), by \eqref{eq:define of tilde c2} and Lemma \ref{lm:c5 transition}, we have
\begin{align*}
\widetilde{c_2}(U, V; r, q)=-\log (2\pi)  c_1^{*}(U, V; q)&+c_2'(U, V; r)+ c_{23}(U, V)\\
&-c_{24}^*(U, V; q)+c_4^*(U, V; q)+O_{\eta}(p^{-2027}).
\end{align*}
Then by Lemma \ref{lm:c24-c4} and $c_1^*(U, V; q)=c_1(U, V)$ when $q\ge p^{2\eta}Q^2$, we have
\begin{align*}
    \widetilde{c_2}(U, V; r, q)=-(\gamma+\log (2\pi))c_1(U, V)&+c_2'(U, V; r)+ c_{23}(U, V)\\
    &-c_{25}^*(U, V; q)-c_6^*(U, V; q)+O_{\eta}(p^{-2027}).
\end{align*}
Moreover, by \eqref{eq:relation c6 and -c6} and (iii),
\begin{align*}
    \widetilde{c_2}(U, V; r, q)&=-(\gamma+\log (2\pi))c_1(U, V)+c_2'(U, V; r)-c_6^*(V, U; q)+O_\eta(p^{-2027})\\
    &=-(\gamma+\log (2\pi))c_1(U, V)+c_2'(U, V; r)-c_6(V, U)+O_\eta(p^{-2027}).
\end{align*}
Thus the desired result follows by the definition of $\bar{c}_2(U ,V; r)$ (see \eqref{eq:def of c2 bar}). The implied constant depends at most on $\eta$, since the same choice of $J$ as in the proof of Lemma \ref{lm:c5 transition} is enough for the Sobolev norms of $U$ and $V$.

For (v), firstly, we recall the original representation (\ref{eq:R_-1}) of $c_7^*(U, V; q)$. If $\m\ge \n\ge p^{1/2+\eta}Q$, then the restriction $xy>q^{-1}$ can be removed. Thus, 
\[c_7^*(U, V; q)=\frac{\zeta(0)\zeta(-1)}{2\zeta(2)\pi i}\int_{(-10)}v\widetilde{U}(v)\widetilde{U}(-v)\widetilde{V}(v)\widetilde{V}(-v)\ud v.\]
By changing $v\to -v$ and moving the $v$-line of integration back to $\Re v=-10$, we see that $c_7^*(U, V; q)=-c_7^*(U, V; q)$ and thus $c_7^*(U, V; q)=0$.
\end{proof}

\section{Removing the smooth weights}\label{section: remove weight}

Throughout this section, we assume $M=N$, $U=V$ with $V\in\cF_3(Q)$ (see the definition in Section \ref{section:bounds for character sums}). We derive explicit sharp-cutoff formulas and estimate the errors introduced by replacing the smooth weights by characteristic functions. We remind the reader that the integral representations of coefficients are summarized in Appendix \ref{section: integral}.
We will use the special values:
\begin{align*}
\zeta(0)=-\frac{1}{2},\  \zeta(2)=\frac{\pi^2}{6}\  \text{and}\  \zeta(-1)=-\frac{1}{12}.
\end{align*}
And we use the notation 
\[L_\dd=\log\frac{2}{\dd}.\]
We also use the symbol $\sharp$ to denote the sharp-cutoff counterparts of the coefficients.

\subsection{The coefficient of the leading term}

\begin{proposition}\label{prop:The leading term's coefficient}
\begin{align}\label{eq:c1 asymptotic}
c_1(V,V)=\frac{12}{\pi^2}+O(\Delta L_\dd).
\end{align}
Moreover, for $q\ge 1$,
\begin{align}
c_1^*(V,V;q)=\frac{12}{\pi^2}-\frac{6}{\pi^2q}\Big(\log^2q+2\log q+2\Big)+O(\Delta L_\dd)\label{eq:c1^* remove}.
\end{align}
\end{proposition}

\begin{proof}
We first show that
\begin{align} \label{eq:c1 claim proof}
c_1^*(V, V; q)=\frac{1}{\zeta(2)}\iint_{(0,1)^2}\mathfrak{F}^\sharp_q(x,y)\,dx\,dy+O(\Delta\LD),
\end{align}
where
\begin{align*} 
\mathfrak{F}^\sharp_q(x,y):=\Big(\frac{1}{\max(x,y)}-\frac{1}{qxy}\Big)_+.
\end{align*}
Recall that
\begin{align*}
    c_1^*(V, V; q)=\frac{1}{\zeta(2)}\iiint_{xyz>q^{-1}}V(x)V(y)V(xz)V(yz)\ud x\ud y\ud z.
\end{align*}
Replacing $V(xz)V(yz)$ with $\one(xz)\one(yz)$ in the $z$-integral, we obtain
\begin{align*}
\int_{(qxy)^{-1}}^\infty\one(xz)\one(yz)\ud z=\mathfrak{F}^\sharp_q(x,y).
\end{align*}
For the error term produced by this process, by Lemma \ref{lm:telescoping}, we have
\[0\le\one(xz)\one(yz)-V(xz)V(yz)\leq e_V(xz)+e_V(yz),\]
and thus
\begin{align}\label{eq:inner uniform error}
&\int_{(qxy)^{-1}}^\infty V(xz)V(yz)\ud z=\mathfrak{F}^\sharp_q(x,y)+O\Big(\frac{\Delta}{x}+\frac{\Delta}{y}\Big).
\end{align}
Multiplying by $V(x)V(y)$ and integrating, we have
\begin{align*}
c_1^*(V, V; q)=\frac{1}{\zeta(2)}\iint V(x)V(y)\mathfrak{F}^\sharp_q(x,y)\ud x\ud y+O(\Delta\LD).
\end{align*}
Indeed, $V$ is supported in $(\Delta/2,1)$, so the integrated error in (\ref{eq:inner uniform error}) is
\[\ll\Delta\int_{\Delta/2}^1\int_{\Delta/2}^1\Big(\frac{1}{x}+\frac{1}{y}\Big)\ud x\ud y\ll\Delta\LD.
\]

We next remove the weights $V(x)V(y)$.  Since $0\leq \mathfrak{F}^\sharp_q(x,y)\leq1/\max\{x,y\}$, by symmetry, we have
\begin{align*}
\iint_{(0,1)^2}&(\one(x)\one(y)-V(x)V(y))\mathfrak{F}^\sharp_q(x,y)\ud x\ud y\\
&\quad\ll \int_0^1e_V(x)
\Big(\int_0^1\frac{\ud y}{\max\{x,y\}}\Big)\ud x\ll\int_0^1 e_V(x)\Big(1+\log\frac{1}{x}\Big)\ud x\ll \Delta\LD.
\end{align*}
Here we use the identity
\begin{align*}
\int_0^1\frac{\ud s}{\max\{t,s\}}
=1+\log\frac{1}{t},\ 0<t<1,
\end{align*}
together with Lemma \ref{lm:moment of error} with $m=1$.

We now evaluate the double integral in \eqref{eq:c1 claim proof}. By symmetry, we have
\begin{align*}
\iint_{(0,1)^2}\mathfrak{F}^\sharp_q(x,y)\ud x\ud y=2\iint_{q^{-1}<y<x<1}\Big(\frac{1}{x}-\frac{1}{qxy}\Big)\ud x\ud y.
\end{align*}
It's easy to show that
\begin{align*}
&\mathcal L_1^\sharp(q):=\iint_{q^{-1}<y<x<1}\frac{\ud x\ud y}{x}=1-\frac{1}{q}-\frac{\log q}{q},\\
&\mathcal L_2^\sharp(q):=\iint_{q^{-1}<y<x<1}\frac{\ud x\ud y}{xy}=\frac{1}{2}\log^2q.
\end{align*}
Consequently,
\begin{align*}
\iint_{(0,1)^2}\mathfrak{F}^\sharp_q(x,y)\ud x\ud y=2\mathcal L_1^\sharp(q)-\frac{2}{q}\mathcal L_2^\sharp(q)=
2-\frac{\log^2q+2\log q+2}{q}.
\end{align*}
This proves \eqref{eq:c1^* remove}. One can see \eqref{eq:c1 asymptotic} also follows by letting $q\to\infty$ in \eqref{eq:c1^* remove}. 
\end{proof}

\subsection{The coefficients of the secondary terms}
We first consider $c_2(V, V)$. By (\ref{eq:definition of c_2(u, v, r)}), it suffices to evaluate $c_{2i}(V, V)$ with $i=1, 2, 3$. In addition, we will show that $2c_{23}(V, V)$ is the limit of $c_{24}^*(V, V; q)$ as $q\to\infty$.

Firstly, by the relation between $c_1(V, V)$ and $c_{22}(V, V)$ (see \eqref{eq:c22 mellin}) and Proposition \ref{prop:The leading term's coefficient}, we have 
\begin{align}\label{eq:c22 remove}
c_{22}(V, V)=\frac{24\gamma}{\pi^2}-\frac{72\zeta'(2)}{\pi^4}+O(\Delta\LD).
\end{align}
In the following, we evaluate other coefficients.

\begin{proposition}
\begin{align}\label{eq:c21 remove}
 c_{21}(V,V)=\frac{6}{\pi^2}-1+O(\Delta\LD^2). 
 \end{align}
\end{proposition}
\begin{proof}
By Proposition \ref{prop:c21 rep}, we can write
\begin{align*} 
c_{21}(V,V)=\frac{1}{\zeta(2)}(S_1-S_2+S_3),
\end{align*}
where
\begin{align*} 
&S_1:=\sum_{n\ge1}\Big(\int_0^\infty V(x)V(nx)\ud x\Big)^2,\\
&S_2:=\sum_{n\ge1}\frac{1}{n}\int_0^{1/n}\Big(\int_0^\infty V(x)V(xw)\ud x\Big)^2\ud w,\\
&S_3:=\sum_{n\ge1}\int_1^\infty\{u\}\Big(\frac{\ud}{\ud u}A_{n,V}(u)^2\Big)\ud u,
\end{align*}
where
\[A_{n,V}(u)=\int_0^{\infty}V(nx)V(ux)\ud x.\]
By Lemmas \ref{lm:remove c21 lemma 1} and \ref{lm:remove c21 lemma 2}, respectively, we have
\begin{align*} 
S_1=\zeta(2)+O(\Delta\LD),\ \ S_2=\zeta(2)+O(\Delta\LD^2). 
\end{align*}
By Corollary \ref{lm:remove c21 lemma 3}, replacing $V$ with $\one$ in $S_3$ produces an error term $O(\Delta\LD)$. Let $A_n^\sharp(u)=1/\max(n,u)$ be the sharp cutoff counterpart of $A_{n,V}(u)$ and $S_3^\sharp$ be the sharp cutoff counterpart of $S_3$. The derivative of $(A_n^\sharp(u))^2$ is zero for $1\le u<n$ and equals $-2u^{-3}$ for $u>n$. Hence,
\begin{align*} 
S_3^\sharp=-2\sum_{n\ge1}\int_n^\infty\frac{\{u\}}{u^3}\ud u=-2\int_1^\infty\frac{[u]\{u\}}{u^3}\ud u=-2\sum_{k\ge1}k\int_k^{k+1}\frac{u-k}{u^3}\ud u=1-\zeta(2).
\end{align*}
Combining these estimates for $S_1, S_2, S_3$, we prove the proposition.
\end{proof}

\begin{proposition}\label{prop:c24 remove}
For $q\ge 1$, we have
\begin{align*}
c_{24}^{*}(V, V; q)=-\frac{36}{\pi^2}+\frac{6}{\pi^2q}\Big((\log q)^3+3(\log q)^2+6\log q+6\Big)+O(\Delta \LD^2).
\end{align*}
\end{proposition}
\begin{proof}
We first notice that for $0<s<1$ and $q\ge 1$, 
\begin{align*}
\mathbf 1_{s>q^{-1}}\log s=-(\log q)\mathbf 1_{s>q^{-1}}+\int_1^q\mathbf 1_{s>t^{-1}}\frac{\ud t}{t}.
\end{align*}
Combining this with \eqref{eq:c1*} and \eqref{eq:c24*}, we obtain
\begin{align}
c_{24}^*(V,V;q)=-(\log q)c_1^*(V,V;q)+\int_1^q\frac{c_1^*(V,V;t)}{t}\ud t.\label{eq:c24 reduction to c1}
\end{align}
We denote the sharp cutoff counterpart of $c_{24}^*(V, V; q)$ by $c_{24}^{\sharp}(q)$. By (\ref{eq:c1^* remove}), 
\begin{align}
c_{24}^{\sharp}(q)=-\frac{6}{\pi^2}\int_1^q\frac{(\log t)^3}{t^2}\ud t=-\frac{36}{\pi^2}+\frac{6}{\pi^2q}\Big((\log q)^3+3(\log q)^2+6\log q+6\Big).\label{eq:c24 sharp value}
\end{align}

It remains to consider the error by removing the smooth weights in $c_{24}^*(V, V;q)$. We put $e_V(t)=\mathbf 1_{(0,1)}(t)-V(t)$. By Lemma \ref{lm:telescoping}, we have
\begin{align*}
0\le 1-V(z)V(b)V(y)V(by/z)\le e_V(z)+e_V(b)+e_V(y)+e_V(by/z).
\end{align*}
Hence,
\begin{align*}
c_{24}^*(V,V;q)-c_{24}^{\sharp}(q)\ll\int_0^1\int_0^1\int_{by}^1\frac{-\log(by)}{z}\Big(e_V(z)+e_V(b)+e_V(y)+e_V(by/z)\Big)\ud z\ud y\ud b.
\end{align*}
The contribution from $e_V(y)$ equals that of $e_V(b)$ by the symmetry in $b,y$. And the contribution from $e_V(by/z)$ equals that of $e_V(z)$ by changing $z\mapsto by/z$. Thus it  suffices to estimate the following two terms:
\begin{align*}
I_z=\int_0^1\frac{e_V(z)}{z}\int_0^1\int_0^1\mathbf 1_{by<z}(-\log(by))\ud b\ud y\ud z=\int_0^1e_V(z)\Big(\log^2\frac{1}{z}+2\log\frac{1}{z}+2\Big)\ud z.
\end{align*}
\begin{align*}
I_b=\int_0^1e_V(b)\int_0^1\int_{by}^1\frac{-\log(by)}{z}\ud z\ud y\ud b=\int_0^1e_V(b)\Big(\log^2\frac{1}{b}+2\log\frac{1}{b}+2\Big)\ud b.
\end{align*}
Applying Lemma \ref{lm:moment of error} with $m=2$, we have
\begin{align*}
c_{24}^*(V,V;q)-c_{24}^{\sharp}(q)\ll I_z+I_b\ll\Delta L_\Delta^2.
\end{align*}
This completes the proof.
\end{proof}

\begin{proposition}
We have
\begin{align}
c_{23}(V,V)=-\frac{18}{\pi^2}+O(\Delta L_\Delta^2).\label{eq:c23 remove}
\end{align}
\end{proposition}

\begin{proof}
By Proposition \ref{prop:c23 rep}, we know
\[\iiint_{\bR^3}U(x)U(xz)V(y)V(yz)\log (z)\ud x \ud y\ud z=0.\]
Moreover, by symmetry between $x$ and $y$, we may replace $\log x$ by $\log y$ in the integral. Hence,
\begin{align*}
    2c_{23}(V, V)=\frac{1}{\zeta(2)}\iiint_{\bR^3}U(x)U(xz)V(y)V(yz)\log (xyz)\ud x \ud y\ud z=\underset{q\to\infty}{\lim}c_{24}^*(V, V;q).
\end{align*}
Thus the proposition follows from Proposition \ref{prop:c24 remove} by letting $q\to\infty$.
\end{proof}

Combining (\ref{eq:c21 V,V}), (\ref{eq:definition of c_2(u, v, r)}), (\ref{eq:c22 remove}), (\ref{eq:c21 remove}) and (\ref{eq:c23 remove}), we have
\begin{align*}
    c_2=2c_{21}+c_{22}+c_{23}=C_{ACZ}+O(\Delta L_\Delta^2),
\end{align*}
where $C_{ACZ}$ is defined by \eqref{eq:def of C_ACZ}.

We next consider $c_5^*(q)$. Proposition \ref{prop:c_5^* error term} bounds the error term arising from removing the smooth weights, Proposition \ref{prop:c_5 remove} evaluates the sharp-cutoff coefficient, and Proposition \ref{prop:D(q) cancellation} describes its behavior as $q\to\infty$. For $V\in \mathcal{F}_3(Q)$, we define the sharp cutoff counterpart of \eqref{eq:W convolution} by
 \begin{align}\label{eq:W_0 convolution}
        W_0(t)=\int_0^{\infty}\one (z)\one(t/z)\frac{\ud z}{z}=
        \begin{cases}
            -\log t, & 0<t<1,\\
            0, & t\ge 1.
        \end{cases}
    \end{align}
And we also let $W(t)=W_{V, V}(t)$.
For $q\ge 1$, recall that 
\begin{align*}
    \Phi_{q}(x)=\frac{1}{q}\int_{\max\{1/q,x/q\}}^\infty W_{U, V}(t)W'_{U, V}(t-x/q)\ud t.
\end{align*}
Its sharp-cutoff counterpart is defined by
\begin{align}\label{eq:Phi_q,0}
\Phi_{q,0}(x)=-\frac{1}{q}C_{W_0}'(x/q), \quad x\ge 0, \ x\neq 1,
\end{align}
with
\begin{align}\label{eq:def of Cw_0}
C_{W_0}(h)=\int_{q^{-1}}^\infty W_0(t)W_0(t-h)\ud t, \quad h\ge 0.
\end{align}
Here $W_0$ is extended by zero outside $(0,1)$, and the derivative in \eqref{eq:Phi_q,0} at $x=0$ is understood as a right derivative. We set $\Phi_{q,0}(1)=0$, which does not affect any of the integrals below. Differentiating at $h=0$, we have
\begin{align*}
    \Phi_{q,0}(0)=-\frac{1}{q}C_{W_0}'(0+)=-\frac{(\log q)^2}{2q}.
\end{align*}

\begin{proposition}\label{prop:c_5^* error term}
Uniformly for $q\ge1$, we have
\begin{align*} 
c_5^*(V,V;q)=c_5^\sharp(q)+O(\Delta\LD((\log(2+q))^{2/3})).
\end{align*}
In particular, when $1\le q\ll\Delta^{-1}$, we have
\begin{align*}
c_5^*(V,V;q)=c_5^\sharp(q)+O(\Delta\LD^{5/3}). 
\end{align*}
\end{proposition}

\begin{proof}
In Appendix \ref{section:appendix error c5}, in particular \eqref{eq:c5 remainder}, we prove
\begin{align*}
     \zeta(2)c_5^*(V,V;q)=\int_0^\infty R(x)\Phi_q(x)\ud x+\frac{\gamma+\log(2\pi)}{2} \int_0^{\infty}\Phi_q(x)\ud x+\frac{1}{24}\Phi_{q}(0),
\end{align*}
where $R$ is defined by \eqref{eq:R(x) error def}. And we define the sharp cutoff coefficient by 
\begin{align*}
    \zeta(2)c_5^\sharp(q)=\int_0^\infty R(x)\Phi_{q,0}(x)\ud x+\frac{\gamma+\log(2\pi)}{2} \int_0^{\infty}\Phi_{q,0}(x)\ud x+\frac{1}{24}\Phi_{q,0}(0).
\end{align*}
Hence,
\begin{align*} 
\zeta(2)\Big(c_5^*(V,V;q)-c_5^\sharp(q)\Big)=&\int_0^\infty R(x)\Big(\Phi_q(x)-\Phi_{q,0}(x)\Big)\ud x\\
&+\frac{\gamma+\log(2\pi)}{2}\int_0^{\infty}\Big(\Phi_q(x)-\Phi_{q,0}(x)\Big)\ud x+\frac{1}{24}(\Phi_{q}(0)-\Phi_{q,0}(0)). 
\end{align*}
Both $\Phi_q$ and $\Phi_{q,0}$ vanish for $x>q$. Using $|R(x)|\ll1+\log(1/x)$ and \eqref{eq:dc variation} for $0<x<1$, $|R(x)|\ll(\log(2+q))^{2/3}$ and \eqref{eq:dc weighted} for $1\le x\le q$, we get 
\begin{align*}
    \int_0^\infty R(x)\Big(\Phi_q(x)-\Phi_{q,0}(x)\Big)\ud x\ll\dd\LD(\log(2+q))^{2/3}.
\end{align*}
For the second term,  by \eqref{eq:dc weighted}, we have
\begin{align*} 
 \int_0^\infty \Big(\Phi_q(x)-\Phi_{q,0}(x)\Big)\ud x\ll\dd\LD.
\end{align*}
Finally, we have
\begin{align*}
\Phi_{q,W}(0)=\frac{1}{q}\int_{q^{-1}}^\infty W(t)W'(t)\ud t=-\frac{1}{2q}W(1/q)^2.
\end{align*}
Combining this with $\Phi_{q,0}(0)$ computed above, and using $E=W-W_0$ and $0\le W(q^{-1})\le \log q$, we obtain
\begin{align*} 
|\Phi_{q}(0)-\Phi_{q,0}(0)|=\frac{|E(1/q)|(W(1/q)+W_0(1/q))}{2q}\le \frac{\log q}{q}|E(1/q)|\le|E(1/q)|H_0(1/q)\ll\Delta\LD.
\end{align*}
Here the second inequality follows from $H_0(q^{-1})=q^{-1}(1+\log q)$, as given in \eqref{eq:H_0 def in appendix}, and the final estimate follows from Lemma \ref{lm:E(t) bound} (iv). Combining the three estimates proves the first statement. The second follows from $\log(2+q)\ll L_{\dd}$ when $1\le q\ll \dd^{-1}$.
\end{proof}

\begin{proposition}\label{prop:c_5 remove}
For $q\ge 1$, we have
\begin{align}\label{eq:c_5 remove}
c_5^\sharp(q)=D(q)-\frac{q}{2}+\frac{6\log q}{\pi^2}+\frac{1}{2}+\frac{6\big(\gamma+\log(2\pi)-3\big)}{\pi^2}+\frac{P_2(\log q)}{q},
\end{align}
where
\begin{align*}
D(q)=\frac{6}{\pi^2}\sum_{1\le k\le q}\sigma_{-1}(k)\mathcal{I}\Big(\frac{q}{k}\Big),
\end{align*}
with $\mathcal{I}(1)=0$,
\begin{align}\label{eq:I rho}
\mathcal{I}(\rho)&=\int_{1/\rho}^1\log t\log\Big(t-\frac{1}{\rho}\Big)\ud t\notag\\
&=\frac{1}{\rho}\Big[\operatorname{Li}_2(1-\rho)-\log^2\rho+\log\rho\log(\rho-1)+(\rho-2)\log\rho\\
&\ \ \ \ -(\rho-1)\log(\rho-1)+2(\rho-1)\Big],
\qquad \rho> 1,\notag
\end{align}
and $\Li_2(z)$ denotes the dilogarithm function, defined by
\begin{align*}
    \Li_2(z)=-\int_0^z \log(1-u)\frac{\ud u}{u}, \quad z\in\bC\setminus[1,\infty),
\end{align*}
and
\begin{align*}
P_2(\log q)&=
\Big(\frac{1}{2}+\frac{23-24\big(\gamma+\log(2\pi)\big)}{8\pi^2}
\Big)\log^2 q\\
&\quad+\Big(\frac{1}{2}+\frac{6\big(2-\gamma-\log(2\pi)\big)}{\pi^2}\Big)\log q
+\frac{6\big(3-\gamma-\log(2\pi)\big)}{\pi^2}.
\end{align*}
\end{proposition}

\begin{proof}
By the definition of $c_5^\sharp(q)$,
\begin{align*}
    \zeta(2)c_5^\sharp(q)=\int_0^\infty R(x)\Phi_{q,0}(x)\ud x+\frac{\gamma+\log(2\pi)}{2} \int_0^{\infty}\Phi_{q,0}(x)\ud x+\frac{1}{24}\Phi_{q,0}(0),
\end{align*}
where $R(x)=A(x)-\zeta(2)x+(\log x)/2$. Using \eqref{eq:def of A(x)} and \eqref{eq:Phi_q,0}, we have
    \begin{align*}
       \int_0^{\infty}A(x)\Phi_{q,0}(x)\ud x=&\sum_{1\le k\le q}\sigma_{-1}(k)C_{W_0}(k/q)\\
        =&\sum_{1\le k<q}\sigma_{-1}(k)\int_{k/q}^1\log t\log(t-k/q)\ud t\\
        =&\zeta(2)D(q).
    \end{align*}
After changing variable $t=(1+u)/\rho$ and integrating by parts, we obtain
\[\int_{1/\rho}^1 \log t\log(t-1/\rho)\ud t=\mathcal{I}(\rho),\]
with $\mathcal{I}(\rho)$ as stated.

For the remaining contributions, integrating by parts using \eqref{eq:Phi_q,0}--\eqref{eq:def of Cw_0}, followed by an interchange of integrals, we obtain
\begin{align*}
\int_0^\infty g(x)\Phi_{q,0}(x)\ud x=\int_{q^{-1}}^1 W_0(t)
\Big(W_0(t)g(qt)+q\int_0^t\big(W_0(s)-W_0(t)\big)g'(q(t-s))\ud s\Big)\ud t,
\end{align*}
for $g(x)=1,x,\log x$. By \eqref{eq:W_0 convolution}, the expression in brackets becomes, respectively,
\[-\log t, \quad qt(1-\log t), \quad -\log t\log(qt)+\zeta(2).\]
For the last expression, we use
\begin{align*}
    \int_0^t\frac{W_0(s)-W_0(t)}{t-s}\ud s=-\int_0^1\frac{\log u}{1-u}\ud u=\zeta(2).
\end{align*}
Consequently, 
\begin{align*}
    \int_0^{\infty}\Phi_{q,0}(x)\ud x&=\int_{q^{-1}}^1(-\log t)^2\ud t=2-\frac{\log^2 q+2\log q+2}{q},\\
    \int_0^{\infty}x\Phi_{q,0}(x)\ud x&=q\int_{q^{-1}}^{1}(-\log t)t(1-\log t)\ud t=\frac{q}{2}-\frac{(\log q+1)^2}{2q},\\
    \int_0^{\infty}\log x\Phi_{q,0}(x)\ud x&=\int_{q^{-1}}^1\Big((\log t)^2\log(qt)-\zeta(2)\log t\Big)\ud t\\
    &=2\log q-6+\zeta(2)+\frac{(\log q)^2+4\log q+6-\zeta(2)(\log q+1)}{q}.
\end{align*}
Finally, recalling that
\begin{align*}
    \Phi_{q,0}(0)=-\frac{\log^2q}{2q},
\end{align*}
we substitute these evaluations into $c_5^\sharp(q)$. Simplifying and using $\zeta(2)=\pi^2/6$, we obtain (\ref{eq:c_5 remove}). The RHS of \eqref{eq:I rho} tends to zero as $\rho\to 1^+$. We therefore extend $\mathcal{I}$ continuously to $\rho=1$ by setting $\mathcal{I}(1)=0$. With this convention, the sum $D(q)$ may be taken over $1\le k\le q$, since the term $k=q$ vanishes. This completes the proof.
\end{proof}

The terms involving $q$ and $\log q$ in \eqref{eq:c_5 remove} cancel with the corresponding terms in the asymptotic formula of $D(q)$. The next proposition makes this cancellation explicit and establishes the decay of  $c_5^\sharp(q)$ when $q\to\infty$.

\begin{proposition}\label{prop:D(q) cancellation}
 For any $\varepsilon>0$, we have
    \begin{align*}
        D(q)=\frac{q}{2}-\frac{6\log q}{\pi^2}-\frac{1}{2}-\frac{6\big(\gamma+\log(2\pi)-3\big)}{\pi^2}+O(q^{-1+\varepsilon}).
    \end{align*}
Consequently,
    \begin{align*}
        c_5^{\sharp}(q)=O(q^{-1+\varepsilon}).
    \end{align*}
\end{proposition}

\begin{proof}
For $u>0$, define
\begin{align*}
f(u)=\int_u^1\log t\log(t-u)\ud t\quad (0<u<1),\qquad f(u)=0\quad (u\ge1).
\end{align*}
For $\Re s>0$, the Mellin transform of $f$ is
\begin{align*}
    \widetilde{f}(s)=\int_0^1 u^{s-1}\int_u^1\log t\log(t-u)\ud t\ud u
=\int_0^1 t^s\log t\int_0^1 v^{s-1}\big(\log t+\log(1-v)\big)\ud v\ud t.
\end{align*}
To evaluate the term involving $\log(1-v)$, differentiating the beta integral
\begin{align*}
    B(s,b)=\int_0^1 v^{s-1}(1-v)^{b-1}\ud v=\frac{\Gamma(s)\Gamma(b)}{\Gamma(s+b)},
\end{align*}
with respect to $b$ at $b=1$, we obtain
\begin{align*}
\int_0^1 v^{s-1}\log(1-v)\ud v=B(s,1)(\psi(1)-\psi(s+1))=-\frac{\gamma+\psi(s+1)}{s},
\end{align*}
where $\psi=\Gamma'/\Gamma$, $\gamma$ is Euler's constant, and we use $B(s,1)=1/s$ and $\psi(1)=-\gamma$. After evaluating other integrals in $\widetilde{f}(s)$, we obtain
\begin{align}
\widetilde f(s)= \frac{2}{s(s+1)^3}+\frac{\gamma+\psi(s+1)}{s(s+1)^2}.\label{eq:weight mellin transform}
\end{align}
And the RHS of \eqref{eq:weight mellin transform} permits the meromorphic continuation of $\widetilde{f}(s)$. For any fixed real  $\sigma>-1$ with $\sigma\ne0$, using the asymptotic formula \[\psi(\sigma+1+it)=\log(\sigma+1+it)+O\big((1+|t|)^{-1}\big)\] for large $|t|$ (see \cite[Theorem C.1]{MV07}), one can derive that
\begin{align*}
\widetilde f(\sigma+it)\ll_{\sigma}\frac{\log(2+|t|)}{(1+|t|)^3}.
\end{align*}
Hence, by Mellin inversion, we have
\begin{align*}
D(q)=\frac{1}{2\pi i\zeta(2)}\int_{(3/2)}\zeta(s)\zeta(s+1)\widetilde f(s)q^s\ud s. 
\end{align*}
For $0<\delta<\min\{1,\varepsilon\}$, we move the $s$-line of integration to $\Re s=-1+\delta$. By \eqref{eq:weight mellin transform}, we only pass a simple pole at $s=1$ and a double pole at $s=0$. 
Since $\psi(2)=1-\gamma$ and $\zeta(s)$ has residue $1$ at $s=1$, we have $\widetilde{f}(1)=1/2$ and
\begin{align*}
\frac{1}{\zeta(2)}\operatorname*{Res}_{s=1}\Big(\zeta(s)\zeta(s+1)\widetilde f(s)q^s\Big)=\frac{q}{2}.
\end{align*}
To compute the residue at $s=0$, we first recall the expansions around $s=0$:
\begin{align*}
&\psi(1+s)=-\gamma+\zeta(2)s+O(s^2),\\
&\zeta(s)=-\frac{1}{2}-\frac{1}{2}\log(2\pi)s+O(s^2),\\
&\zeta(1+s)=\frac{1}{s}+\gamma+O(s).
\end{align*}
It follows from \eqref{eq:weight mellin transform} that
\begin{align*}
\widetilde f(s) &= \frac{2}{s}+\zeta(2)-6+O(s).
\end{align*}
Hence,
\begin{align*}
\frac{1}{\zeta(2)}\operatorname*{Res}_{s=0}\Big(\zeta(s)\zeta(s+1)\widetilde f(s)q^s\Big) &= -\frac{\log q}{\zeta(2)}-\frac{1}{2}-\frac{\gamma+\log(2\pi)-3}{\zeta(2)}.
\end{align*}
Consequently, the residue theorem gives
\begin{align*}
D(q)=\frac{q}{2}-\frac{\log q}{\zeta(2)}-\frac{1}{2}-\frac{\gamma+\log(2\pi)-3}{\zeta(2)}+\frac{1}{2\pi i\zeta(2)}\int_{(-1+\delta)}\zeta(s)\zeta(s+1)\widetilde f(s)q^s\ud s. 
\end{align*}
By Lemma \ref{lm:zeta}, we have
\begin{align*}
\zeta(-1+\delta+it) &\ll(1+|t|)^{3/2-\delta},\qquad \zeta(\delta+it)\ll(1+|t|)^{1/2}.
\end{align*}
Combining these with \eqref{eq:weight mellin transform}, we get
\begin{align*}
\frac{1}{2\pi i\zeta(2)}\int_{(-1+\delta)}\zeta(s)\zeta(s+1)\widetilde f(s)q^s\ud s= O(q^{-1+\delta}).
\end{align*}
Since $\delta<\varepsilon$, this proves the first statement.  The second statement follows from \eqref{eq:c_5 remove}, since $P_2(\log q)/q=O(q^{-1+\varepsilon})$.
\end{proof}

We next evaluate $c_6^*(V, V; q)$. Proposition \ref{prop:c_6^* error term} bounds the error term arising from removing the smooth weights, and Proposition \ref{prop:c_6 remove} evaluates the sharp-cutoff coefficient. Firstly, by definition of $c_6^*(V, V; q)$, we can write
\begin{align*}
c_6^*(V, V;q)=\frac{1}{\zeta(2)}\iiint_{xyz>q^{-1}}V(z)V(xz)V(y)K_V(xy)\ud x\ud y\ud z,
\end{align*}
where 
\begin{align*}
K_V(s):=\int_0^\infty\frac{V(s-r)-V(s)\one(r)}{r}\ud r. 
\end{align*}
Then the sharp cutoff value is
\begin{align}\label{eq:c6 sharp def}
c_6^{\sharp}(q)=&\frac{1}{\zeta(2)}\iiint_{xyz>q^{-1}}\one(z)\one(xz)\one(y)K(xy)\ud x\ud y\ud z\\
=&\frac{1}{\zeta(2)}\int_0^{\infty} K(s)G_{q^{-1}}(s)\ud s,\notag
\end{align}
where $K(s)$ and $G_{q^{-1}}(s)$ are defined by \eqref{eq:sharp cutoff of Kv} and \eqref{eq:appendix G_a(s)}, respectively. The second equality above follows by changing the variable $s=xy$ and integrating over $z$.

\begin{proposition}\label{prop:c_6^* error term}
Uniformly for $q\ge 1$, we have
\begin{align*}
    c_6^*(V, V; q)=c_6^{\sharp}(q)+O(\dd\LD^2).
\end{align*}
\end{proposition}
\begin{proof}
    Let
\begin{align*} 
\mathcal A(x,y,z):=V(z)V(xz)V(y),\qquad \mathcal A_0(x,y,z):=\one(z)\one(xz)\one(y),
\end{align*}
and $E_K=K_V-K$. Since $0\le\mathcal A\le\mathcal A_0$, we have
\begin{align} 
|\mathcal A K_V-\mathcal A_0K|\le(\mathcal A_0-\mathcal A)|K|+\mathcal A_0|E_K|. \label{eq:c6 error change to two term}
\end{align}

We first estimate the error term arising from the replacement of the smooth cutoffs by $\mathbf 1_{(0,1)}$, namely
\begin{align}\label{eq:bound c6 difference}
\iiint_{xyz>q^{-1}}(\mathcal A_0-\mathcal A)|K(xy)|\ud x\ud y\ud z.
\end{align}
By Lemma \ref{lm:telescoping}, we have
\begin{align*}
\mathcal A_0-\mathcal A\leq e_V(z)\mathbf 1_{(0,1)}(xz)\mathbf 1_{(0,1)}(y)+\mathbf 1_{(0,1)}(z)e_V(xz)\mathbf 1_{(0,1)}(y)+\mathbf 1_{(0,1)}(z)\mathbf 1_{(0,1)}(xz)e_V(y).
\end{align*}
Since each term on the right-hand side is nonnegative, we may discard the restriction $xyz>q^{-1}$ when taking an upper bound for \eqref{eq:bound c6 difference}. By Lemma \ref{lm:cutoff three product}, we obtain that \eqref{eq:bound c6 difference} is bounded by $O(\Delta\LD^2)$.

We now estimate the contribution from the second term on the RHS of \eqref{eq:c6 error change to two term}. Indeed, by the same change of the variable as in \eqref{eq:c6 sharp def}, we have
\begin{align*} 
\iiint_{xyz>q^{-1}}\mathcal A_0(x,y,z)|E_K(xy)|\ud x\ud y\ud z=\int_{q^{-1}}^\infty G_{q^{-1}}(s)|E_K(s)|\ud s.
\end{align*}
Using the majorant $G_0$ defined in \eqref{eq:majorant G_0}, together with \eqref{eq:E_K weighted}, we obtain
\begin{align*} 
\int_{q^{-1}}^\infty G_{q^{-1}}(s)|E_K(s)|\ud s\le\int_0^\infty G_0(s)|E_K(s)|\ud s\ll\Delta\LD^2. 
\end{align*}
This completes the proof.
\end{proof}

\begin{proposition}\label{prop:c_6 remove}
For $q\ge1$, we have
\begin{align} 
c_6^\sharp(q)=1-\frac{18}{\pi^2}+\frac{6}{q\pi^2}\Big((3-\frac{\pi^2}{6})(1+\log q)+\frac{3}{2}\log^2q+\frac{1}{2}\log^3 q\Big).\label{eq:c6 remove}
\end{align}
\end{proposition}

\begin{proof}
By \eqref{eq:c6 sharp def} and \eqref{eq:K low}--\eqref{eq:Ga upper}, we have
\begin{align*} 
\zeta(2) c_6^\sharp(q)&=\int_{q^{-1}}^1\Big(1-\log s-\frac{q^{-1}(1+\log q)}{s}\Big)\log s\ud s+(1-q^{-1}(1+\log q))\int_1^\infty\frac{1}{s}\log\frac{s}{s-1}\ud s\\
&=-3+q^{-1}\Big(3+3\log q+\frac{3}{2}\log^2 q+\frac{1}{2}\log^3 q\Big)+\zeta(2)(1-q^{-1}(1+\log q)).
\end{align*}
This completes the proof.
\end{proof}

To evaluate $c_7^*(q)$, we first prove two lemmas.

\begin{lemma}\label{lm:exact reduction}
Let $W$ be the function defined by \eqref{eq:W convolution}.
Then $W(q^{-1})=0$ unless
\begin{align}\label{eq:q support}
\Big(1-\frac{\Delta}{2}\Big)^{-2}<q<4\Delta^{-2}.
\end{align}
Moreover,
\begin{align}\label{eq:c7 square}
c_7^*(V,V;q)=\frac{1}{8\pi^2}W(q^{-1})^2.
\end{align}
\end{lemma}

\begin{proof}
Recall that
\begin{align}\label{eq:KV definition}
W(q^{-1})=\int_0^\infty V(t)V\Big(\frac{1}{qt}\Big)\frac{\ud t}{t}.
\end{align}
We note that if the integrand in \eqref{eq:KV definition} is nonzero, then $\Delta/2<t<1-\Delta/2$ and $\Delta/2<1/qt<1-\Delta/2$. These inequalities imply \eqref{eq:q support}. 
To prove \eqref{eq:c7 square}, we use
\begin{align*}
\int_0^\infty W(r)r^{s-1}\ud r =\widetilde{V}(s)^2.
\end{align*}
Differentiating the Mellin inversion formula, we obtain
\begin{align*}
\frac{1}{2\pi i} \int_{(v)}\widetilde V(v)^2v r^{-v-1}\ud v =-W'(r).
\end{align*}
Hence,
\begin{align*}
\frac{\zeta(2)}{\zeta(0)\zeta(-1)}c_7^*(V,V;q)&=-\iint_{xy>q^{-1}}V(x)V(y)W'(xy)\ud x\ud y,\\
&=-\int_{q^{-1}}^\infty W'(r)\Big(\int_0^\infty V(x)V\Big(\frac{r}{x}\Big)\frac{\ud x}{x}\Big)\ud r\\
&=-\int_{q^{-1}}^\infty W'(r)W(r)\ud r\\
&=\frac{1}{2}W(q^{-1})^2.
\end{align*}
Using $\zeta(0)\zeta(-1)/\zeta(2)=1/(4\pi^2)$, we get \eqref{eq:c7 square}.
\end{proof}

\begin{lemma}\label{lm:sharp integral}
Let $W_0$ be the function defined by \eqref{eq:W_0 convolution}. Then for $q\ge 1$, 
\begin{align*}
W_0(q^{-1})=\log q.
\end{align*}
Thus the sharp cutoff coefficient is
\begin{align}\label{eq:c7sharp} 
c_{7}^\sharp(q)=\frac{1}{8\pi^2}\log^2q.
\end{align}
\end{lemma}

\begin{proof}
Recall that the two characteristic functions in \eqref{eq:W_0 convolution} are simultaneously nonzero when $0<t<1, \ 0<1/qt<1$, or equivalently when $q^{-1}<t<1$.  Hence,
\begin{align*}
W_0(q^{-1})=\int_{q^{-1}}^1\frac{\ud t}{t}=\log q.
\end{align*}
Then \eqref{eq:c7sharp} follows by replacing $V$ in \eqref{eq:c7 square} by $\one$.
\end{proof}

\begin{proposition}\label{prop:uniform deweighting}
For any $q\ge1$,
\begin{align}\label{eq:c_7 remove} 
c_7^*(V,V;q)=c_7^\sharp(q)+O\Big(\log q\min(\log q,\log^+(q\Delta)+\Delta)\Big),
\end{align}
where $\log^+(x)=\max\{0,\log x\}$. 
\end{proposition}

\begin{proof}
By Lemmas \ref{lm:exact reduction} and \ref{lm:sharp integral},
\begin{align*}
c_7^*(V,V;q)-c_7^\sharp(q)=\frac{1}{8\pi^2}\Big(W(q^{-1})-W_0(q^{-1})\Big)\Big(W(q^{-1})+W_0(q^{-1})\Big).
\end{align*}
Since $0\le W(q^{-1})\le W_0(q^{-1})=\log q$, we have
\begin{align*}
W(q^{-1})+W_0(q^{-1})\le2\log q.
\end{align*}
Applying Lemma \ref{lm:deweight K} proves \eqref{eq:c_7 remove}.
\end{proof}

\begin{corollary}\label{cor:bulk deweighting}
For $1\le q\le\Delta^{-1}$,
\begin{align*}
c_7^*(V,V;q)=\frac{1}{8\pi^2}\log^2q+O(\Delta\log q).
\end{align*}
\end{corollary}

\begin{proof}
If $q\le\Delta^{-1}$, then $\log^+(q\Delta)=0$.  Thus the result follows from Proposition \ref{prop:uniform deweighting}.
\end{proof}

\begin{remark}\label{rem:ranges}
Other behaviors of $c_7^*(V, V; q)$ can be summarized as follows. Lemma \ref{lm:exact reduction} gives
\begin{align*}
c_7^*(V,V;q)=0, \qquad 1\le q\le\Big(1-\frac{\Delta}{2}\Big)^{-2}.
\end{align*}
For $\Delta^{-1}\le q\le\Delta^{-2}$, Lemmas \ref{lm:exact reduction} and  \ref{lm:transition} give
\begin{align*}
c_7^*(V,V;q)=\frac{1}{8\pi^2}\log^2\frac{1}{q\Delta^2}+O\Big(\log\frac{1}{q\Delta^2}+1\Big).
\end{align*}
For $\Delta^{-2}\le q\le4\Delta^{-2}$, we have
\begin{align*}
c_7^*(V,V;q)=O\Big(\log^2\frac{4}{q\Delta^2}\Big)=O(1).
\end{align*}
Finally,
\begin{align*}
c_7^*(V,V;q)=0, \qquad q\ge4\Delta^{-2}.
\end{align*}
\end{remark}

\subsection{The third term's coefficient}

\begin{proposition}We have
\label{prop:The third term's coefficient}
\begin{align*}
c_3(V, V)=1+O(\Delta),
\end{align*}
and for $q\ge 1$,
\begin{align}
c_3^\flat(V, V; q)=\frac{(\log q+1)^2}{q^2}+O\Big(\frac{\Delta\LD}{q}\Big)\label{eq:c_3^* remove}.
\end{align}
\end{proposition}

\begin{proof}
The first statement is obvious, since
\[\hat{V}(0)=1+O(\Delta).\]

We now prove \eqref{eq:c_3^* remove}. By \eqref{eq:definition c_3 flat}, the symmetry between $(x,y)$ and $(z, w)$, and the definition of $W$ in \eqref{eq:W convolution}, we have
\begin{align*}
    c_3^{\flat}(V, V; q)=&2\underset{zw<xy<q^{-1}}{\iiiint}
V(x)V(y)V(z)V(w)\ud x\ud y\ud z\ud w\\
&=2\underset{0<s<t<q^{-1}}{\iint}W(s)W(t)\ud s\ud t\\
&=\Big(\int_0^{q^{-1}}W(t)\ud t\Big)^2.
\end{align*}

Let $E=W-W_0$ and $H_0(a)=\int_0^a W_0(t)\ud t$, where $W_0$ is defined by \eqref{eq:W_0 convolution}. Then 
\[H_0(q^{-1})=\frac{\log q+1}{q}.\]
Since $0\le W\le W_0$, it follows that
\begin{align*}
    |c_3^\flat(V,V;q)-H_0(q^{-1})^2|\le 2H_0(q^{-1})\int_0^{q^{-1}}|E(t)|\ud t=\frac{2(1+\log q)}{q}\int_0^{q^{-1}}|E(t)|\ud t.
\end{align*}
By Lemma \ref{lm:E(t) bound} (iii) and (iv), we have
\begin{align*}
(1+\log q)\int_0^{q^{-1}}|E(t)|\ud t=\int_0^{q^{-1}}|E(t)|\ud t +W_0(q^{-1})\int_0^{q^{-1}}|E(t)|\ud t\ll\Delta L_\Delta.
\end{align*}
This completes the proof.
\end{proof}

\section{Proofs of Theorems \ref{thm:main 1} and \ref{thm:main 2}}

\subsection{Proof of Theorem \ref{thm:main 1}}
Combining Theorems \ref{thm:short}, \ref{thm:mid} and  \ref{thm:long} with  Propositions \ref{prop:transition 1} and \ref{prop:transition 2}, and letting $\alpha(U, V; q)=c_3^{\flat}(U, V; q)$ and $\beta(U, V; q)=2c_7^*(U, V; q)$, we obtain the asymptotic formula in Theorem \ref{thm:main 1}.

Note that the implied constants in these theorems and propositions are uniform in $U$ and $V$. Indeed, in the proofs of these results, we only need the Sobolev norms $\Vert U\Vert_{J,Q}$ and $\Vert V\Vert_{J,Q}$ with
\[J=\Big[\frac{10000}{\min\{\eta, 2\varepsilon/7\}}\Big].\]
By Definition \ref{def:F_1 family}, we know $\Vert U\Vert_{J,Q}, \Vert V\Vert_{J,Q}\ll_{\varepsilon,\eta} 1$. This completes the proof.

\subsection{Proof of Theorem \ref{thm:main 2}}
Let $\varepsilon>0$ be fixed and take
\begin{align}\label{eq:choice of eta in thm 1.2}
    \eta=\min\{10^{-2027}, \varepsilon/1000\}.
\end{align}
We may assume $N\ge 10^4$. Otherwise, the result is trivial. We first consider the range $N\le p^{1-8\eta}$. The remaining range $p^{1-8\eta}<N<p$ will be treated separately at the end of the proof.

Recall that $q=N^2/p$. For convenience, in the following, we only keep the $q$-dependence in each coefficient. We apply Theorem \ref{thm:main 1} with $\m=\n$, $U=V$ with $U, V\in \cF_3(Q)$ (see the definition in Section \ref{section:bounds for character sums}). By the analysis in Section \ref{section: transition}, we can use (\ref{eq:mid}) to represent the asymptotic formula of $\fS(N)$. Hence, we have
\begin{align}\label{eq:before final asymp}
\fS_{V, V}(N, N)=\n^2\Big(\widetilde{c_1}\log\n+\widetilde{c_2}-c_3^{\flat}q+2c_7^*q^{-1}\Big)+\text{error term}.
\end{align}

In the following, we give the explicit values of each coefficient above. Firstly, by (\ref{eq:define of tilde c1}) and Proposition \ref{prop:The leading term's coefficient}, we have
\begin{align}\label{eq:c1 in final proof}
\widetilde{c_1}=c_1-c_1^* \frac{\log q}{\log\n}=\frac{12}{\pi^2}\Big(1-\mathbf{1}_{q\ge 1}\frac{\log q}{\log N}\Big)+\mathbf{1}_{q\ge 1}\frac{6\log q(\log^2 q+2\log q+2)}{\pi^2 q\log\n}+O(\dd\LD).
\end{align} 
Secondly, by (\ref{eq:definition of c_2(u, v, r)}), (\ref{eq:c22 remove}), (\ref{eq:c23 remove}) and (\ref{eq:c21 remove}), we have
\begin{align*}
    c_2=C_{ACZ}+O(\dd\LD^2),
\end{align*}
where
\begin{align}\label{eq:explicit value of c2}
C_{ACZ}:=\frac{2}{\pi^2}\Big(12\gamma-\frac{36}{\pi^2}\zeta'(2)-3\Big)-2.
\end{align}
By (\ref{eq:definition of c_4'}), (\ref{eq:c25 and c24 relation}), Lemma \ref{lm:c24-c4}, (\ref{eq:c1^* remove}), (\ref{eq:c_5 remove}) and (\ref{eq:c6 remove}), we have for $q\ge 1$
\begin{align}\label{eq:explicit value of c4'}
c_2^{\dagger}&=(-\gamma-\log 2\pi)c_1^*-\frac{1}{2}c_{24}^*+2c_5^*(q)-c_6^*(q)\notag\\
&=2D(q)-q+\frac{12}{\pi^2}\log q+\frac{1}{q}\Big(1+(2-\frac{12}{\pi^2})\log q+(1-\frac{49}{4\pi^2})\log^2 q-\frac{6}{\pi^2}\log^3 q\Big)\\
&\quad+O\Big(\Delta L_\Delta^2+\Delta L_\Delta(\log(2+q))^{2/3}\Big).\notag
\end{align}
Hence, by (\ref{eq:define of tilde c2}), (\ref{eq:explicit value of c2}) and (\ref{eq:explicit value of c4'}), we have
\begin{align*}
\widetilde{c_2}&=C_{ACZ}+\mathbf{1}_{q\ge 1}c_2^{\dagger}+O(\dd\LD^2).
\end{align*}
Thirdly, by (\ref{eq:definition c_3 flat}) and Proposition \ref{prop:The third term's coefficient}, we have
\begin{align}\label{eq:c3 in final proof}
c_3^{\flat}(q)=1-\mathbf{1}_{q>1}\Big(1-\frac{(\log q+1)^2}{q^2}\Big)+O\Big(\frac{\dd\LD}{q}\Big).
\end{align}
Finally, by (\ref{eq:c7sharp}) and (\ref{eq:c_7 remove}), we have
\begin{align}\label{eq:c7 in final proof}
2\frac{c_7^*(q)}{q}=\mathbf{1}_{q\ge 1}\frac{\log^2q}{4\pi^2q}+O(\dd\LD).
\end{align}

Combining \eqref{eq:before final asymp}--\eqref{eq:c7 in final proof}, we have
\begin{align}
&\widetilde c_1\log N+\widetilde c_2-c_3^\flat q+2c_7^*q^{-1}=\frac{12}{\pi^2}\log N+C_{ACZ}+2D(q)-q+O(\dd\log^2 p),\label{eq:remove error final}
\end{align}
since all the terms involving $q^{-1}$ equal 0. This proves the main term of \eqref{eq:asymp in theorem 2}.

Now we begin to give the error terms of $\fS(N)$. Recall that all error terms come from one of the following:

\begin{itemize}
 \item The difference between $\fS(N)$ and $\fS_{V, V}(N, N)$ is $O(N^2\dd \log^2 p \min\{\dd^{-1/2},  1+N^2p^{-1}\})$ by Lemma \ref{lm:mixed bound for difference of two moments}.

\item The error terms produced by removing the smooth weights in all coefficients are $O(N^2\dd \log^2 p)$ by \eqref{eq:remove error final}.

\item The error term coming from the asymptotic formula of $\fS_{V, V}(N, N)$ is $E(N, N)$ defined by (\ref{eq:error of thm 1}).
\end{itemize}
Hence,
\[\fS(N)=N^2\Big(\frac{12}{\pi^2}\log N+C_{ACZ}+2D(q)-q\Big)+E(N, N)+O(N^2\dd \log^2 p \min\{\dd^{-1/2},  1+N^2p^{-1}\}).\]
Recall that $\theta=7/64$, we choose
\begin{align*}
\Delta=
\begin{cases}
N^{-1/4}, & 1<N\le p^{1/2}+p^{5/12},\\[2pt]
N^{-1/6}(1-q^{-1})^{1/2}, & p^{1/2}+p^{5/12}<N\le p^{12/23},\\[2pt]
p^{-2/5}N^{3/5}, & p^{12/23}<N\le p^{451/864},\\[2pt]
p^{-537/1568}N^{24/49}, & p^{451/864}<N\le p^{1203/2176},\\[2pt]
p^{-441/1216}N^{10/19}, & p^{1203/2176}<N \le p^{2753/4544+133\eta/71},\\[2pt]
p^{-1/9+7\eta/9}N^{1/9}, & p^{2753/4544+133\eta/71}<N<p^{1-8\eta}.\\[2pt]
\end{cases}
\end{align*}
Hence, we obtain \eqref{eq:final error term}. This completes the proof when $N\le p^{1-8\eta}$.

It remains to consider the range $p^{1-8\eta}<N<p$. In this range, we no longer need to introduce a smooth weight function. By Lemma \ref{lm:upper bounds of character sums}, we have
\[\fS(N)\ll N^2\log^2 p.\]
On the other hand, Proposition \ref{prop:D(q) cancellation} implies that
\[2D(q)-q=-\frac{12}{\pi^2}\log q+O(1),\]
since $q=N^2/p>p^{1-16\eta}$. Hence, by (\ref{eq:remove error final}), the main term in (\ref{eq:before final asymp})  is
\[N^2\Big(\frac{12}{\pi^2}\log\frac{p}{N}+O(1)\Big)\ll N^2\log p.\]
Since $N>p^{1-8\eta}$, we have $p^{-1/18}N^{37/18}=N^2(N/p)^{1/18}\ge N^2p^{-4\eta/9}$.
Hence, by choosing $\eta>0$ sufficiently small in terms of $\varepsilon$, we obtain
\[N^2\log^2p\ll_\varepsilon p^{\varepsilon-1/18}N^{37/18},\]
which implies that the required error bound in (\ref{eq:final error term}) also holds for $p^{1-8\eta}<N<p$.

Since the error terms near transition points differ by at most a factor of $p^{O(\eta)}$, by our choice of $\eta$ in \eqref{eq:choice of eta in thm 1.2}, this factor can be absorbed into $p^\varepsilon$. Hence, we may remove $\eta$ from the transition points and the final error terms. It remains to clarify the dependence of the implied constants. By the proof of Theorem \ref{thm:main 1}, it suffices to consider the scaled Sobolev norm $\Vert V\Vert_{J,Q}$ with
\begin{align*}
    J=\Big[\frac{10000}{\min\{\eta,\varepsilon/7\}}\Big]= \Big[\frac{10000}{\eta}\Big]=[\max\{10^{2031}, 10^7\varepsilon^{-1}\}].
\end{align*}
Since $\Vert V\Vert_{J, Q}\ll_{\varepsilon}1$, all the implied constants depend at most on $\varepsilon$. This completes the proof.

\section{Comments and connections with other problems}

\subsection{The number of solutions of $n_1n_2\equiv n_3n_4\bmod p$}
By (\ref{eq:SN n1n2 equiv n3n4}) and (\ref{eq:S_1 N}), we can connect the number of solutions of $n_1n_2\equiv n_3n_4\bmod p$ with the fourth moment of character sums. For previous results, we refer the reader to Ayyad, Cochrane and Zheng \cite{ACZ96}, Shi \cite{Ss08}, Garaev and Garcia \cite{GG08}, Cochrane and Shi \cite{CS10}.  By Theorem \ref{thm:main 2}, we can derive the following result.
\begin{theorem}Let $1\le N<p$ and $q=N^2/p$. Then we have
\begin{align*}
\underset{\substack{n_1n_2\equiv n_3n_4\bmod p\\n_i\le N}}{\sum}1=N^2\Big(\frac{12}{\pi^2}\log N+C_{ACZ}+2D(q)\Big)+\frac{N^4}{p(p-1)}+E(N),
\end{align*}
where $E(N)$ is defined as in Theorem \ref{thm:main 2}.
\end{theorem}

\subsection{The fourth moment of Dirichlet $L$-functions}
Our methods also suggest a possible connection with the fourth moment of Dirichlet $L$-functions. 
Young \cite{Yo11} obtained a power-saving asymptotic formula for prime moduli, using the spectral theory of automorphic forms. He obtained the following result:
\begin{align}\label{eq:young}
\frac{1}{p-1}\underset{\chi\neq \chi_0}{\sum}\vert L(1/2, \chi)\vert^4=\sum_{i=0}^4c_i(\log p)^i+O(p^{-5/512+\varepsilon}),
\end{align}
where $c_i$ are absolute constants and $c_4=1/(2\pi^2)$. To describe this connection precisely, we start from the approximate functional equation \cite[Proposition 2.4]{Yo11}. For each nonprincipal character $\chi\bmod p$ with $\chi(-1)=(-1)^a$, $a=0, 1$, we have
\begin{align*}
|L(1/2,\chi)|^4=2\sum_{m,n\ge1}\frac{\tau(m)\tau(n)\chi(m)\overline{\chi(n)}}{\sqrt{mn}}V_a\Big(\frac{mn}{p^2}\Big),
\end{align*}
where
\begin{align*}
    V_a(x)=\frac{1}{2\pi i}\int_{(1)}\frac{e^{s^2}}{s}\pi^{-2s}\Big(\frac{\Gamma\big((1/2+a+s)/2\big)}{\Gamma\big((1/2+a)/2\big)}\Big)^4x^{-s}\ud s.
\end{align*}
Consequently,
\begin{align*}
\frac{1}{p-1}&\sum_{\substack{\chi\bmod p\\\chi\ne\chi_0}}|L(1/2,\chi)|^4\\
&=\sum_{a=0,1}\sum_{\substack{m,n\ge1\\p\nmid mn}}\frac{d(m)d(n)}{\sqrt{mn}}V_a\Big(\frac{mn}{p^2}\Big)\Big(\mathbf 1_{m\equiv n\bmod p}+(-1)^a\mathbf 1_{m\equiv -n\bmod p}-\frac{2}{p-1}\mathbf 1_{a=0}\Big).
\end{align*}
Expanding the divisor functions and writing $m=n_1n_2$ and $n=n_3n_4$, we obtain congruence conditions 
\[n_1n_2\equiv \pm n_3n_4\bmod p.\]
However, the corresponding weight is
\[\frac{1}{\sqrt{n_1n_2n_3n_4}}V_a\Big(\frac{n_1n_2n_3n_4}{p^2}\Big),\]
which depends on the product of all four variables. After a smooth dyadic decomposition, Mellin inversion of $V_a$ separates its dependence on the four variables. This provides a possible starting point for applying the methods in Sections \ref{section:m1n1=m2n2}--\ref{section: middle}. 

Such an extension would require us to consider weights that are not compactly supported and do not vanish at the origin. In particular, the weights $V_a$ above tend to $1$ as $x\to 0^+$ and decay rapidly as $x\to\infty$. Their Mellin transforms have a simple pole at $s=0$, as well as possible poles of the Gamma factors. These should be taken into account when we move the line of integration. We leave this extension to future work, since it may lead to an alternative proof of Young's asymptotic formula (\ref{eq:young}).

\subsection{Error terms under the Quasi-Riemann Hypothesis}\label{sec:quasi RH}
Recent work on the quasi-Riemann Hypothesis, in particular the zero-free region $\Re s>7/8$ given in \cite{Op26}, motivates us to examine how a fixed zero-free region affects the error terms in Theorems \ref{thm:main 1} and \ref{thm:main 2}. Suppose that $\zeta(s)$ has no zeros in $\Re s>\beta$, where $1/2\le\beta<1$. In the case $M=N<p^{1/2}$, we may move the $s_1$-line of integration in Proposition \ref{prop:W=I_1+I_2} to 
\[\Re s_1=\beta-3/2+\delta,\]
where $\delta>0$ is fixed and sufficiently small, while keeping the other three lines of integration at real parts $1/2+O(\llll^{-1})$. Then $\zeta(s_1+s_2+t_1+t_2)$ still stays inside the zero-free region. Similarly, in the proofs of Lemma \ref{lm:I1=I11+I12}, Proposition \ref{prop:I1 asymp} and \eqref{eq:I21}, we also move the corresponding lines of integration to the vertical line with real part $\beta-3/2+\delta$.

Applying the same argument in Sections \ref{section:m1n1=m2n2} and \ref{section: short}, we can obtain the same main term with an error term $E_1(N, N)=O_{\varepsilon}(Q^3N^{\beta}p^{\varepsilon})$ for Theorem \ref{thm:main 1}. And for Theorem \ref{thm:main 2}, when $1<N\le p^{1/2}$, we can obtain
\begin{align*}
    E(N)\ll_{\varepsilon}N^{(6+\beta)/4+\varepsilon}.
\end{align*}
In particular, for $\beta=7/8$, this gives $E(N)\ll_{\varepsilon} N^{55/32+\varepsilon}$. Under the Riemann Hypothesis, we obtain $E(N)\ll_{\varepsilon} N^{13/8+\varepsilon}$.

The quasi-Riemann Hypothesis also permits us to move the line of integration in Proposition \ref{prop:asymp of A_2+}. However, we don't pursue this refinement because the bound in Proposition \ref{prop:bound for A_2,3} already gives an error of the same order as Proposition \ref{prop:asymp of A_2+}. Thus improving the error term in Proposition \ref{prop:asymp of A_2+} doesn't change the final result.

\subsection{Generalization of the results}
It may be possible to apply our method to consider the more general fourth moment of character sums 
\begin{align*}
\frac{1}{p-1}\underset{\chi\neq \chi_0}{\sum}\Big\vert\sum_{n\le N}a_n\chi(n) \Big\vert^4,
\end{align*}
where $a_n$ is an arithmetic weight. For example, Liu--Zhai \cite{LZ12} succeeded in proving asymptotic formulas for this weighted fourth moment in the range $N\le \sqrt{p}$ with $a_n=(-1)^n$ and $a_n=n$. 

It may also be possible to study the asymptotic formula for the sixth moment of character sums. For $U, V, W\in \mathcal{F}_1(Q)$, we define
\begin{align}\label{eq:sixth moment def}
    \fS_{U, V, W}(M, N ,L)=\frac{1}{p-1}\underset{\chi\neq \chi_0}{\sum}\Big\vert\sum_{m\ge 1}U\Big(\frac{m}{M}\Big)\chi(m) \Big\vert^2\Big\vert\sum_{n\ge 1}V\Big(\frac{n}{N}\Big)\chi(n) \Big\vert^2\Big\vert\sum_{l\ge 1}W\Big(\frac{l}{L}\Big)\chi(l) \Big\vert^2,
\end{align}

For the sixth moment of sharp-cutoff character sums, Granville and Soundararajan \cite{GS01} obtained the upper bound
\begin{align}\label{eq:sixth moment upper bound}
    \frac{1}{p-1}\sum_{\chi\neq \chi_0}\Big\vert \sum_{n\le N}\chi(n)\Big\vert^{6}\ll N^3(\log N)^{4},
\end{align}
for $1< N\le p^{1/3}$. In the same range, Heap and Lindqvist \cite{HL16} subsequently established the asymptotic formula
\begin{align*}
    \frac{1}{p-1}\sum_{\chi\neq \chi_0}\Big\vert \sum_{n\le N}\chi(n)\Big\vert^{6}\sim C_3N^3(\log N)^{4},
\end{align*}
where $C_3$ is an explicit absolute constant. More recently, Szabó \cite{Sz24a} extended \eqref{eq:sixth moment upper bound} to the range $1< N\le p^{1/2}$ under the Generalized Riemann Hypothesis, and established a unconditional lower bound in \cite{Sz24b}. In fact, these results are established for general $2k$-th moments, with fixed integers $k\ge 2$ in \cite{GS01, HL16} in the range $N\le p^{1/k}$, and with fixed real $k>2$ in \cite{Sz24a} and $k\ge 2$ in \cite{Sz24b}, respectively.

For the mixed moment \eqref{eq:sixth moment def}, if $X:=MNL\ll p^{1-\eta}$ for some $\eta>0$, the analysis reduces to counting weighted solutions of the diagonal equation $m_1n_1l_1=m_2n_2l_2$. A further challenge will be the case that $X\gg p$ since in this case the off-diagonal terms may also contribute, and one needs to count the solutions of the equation
\begin{align}\label{eq:six moment off-diag equation}
    m_1n_1l_1=m_2n_2l_2+kp, \quad k\neq 0.
\end{align}
This problem is closely related to the shifted convolution problem for the ternary divisor function, which concerns the asymptotic formula for 
\[\sum_{n\sim X}\tau_3(n)\tau_3(n+h).\]
By introducing an additional average over $1\le h\le H$, Baier, Browning, Marasingha and Zhao \cite[Theorem 1.1]{BBMZ12} obtained an asymptotic formula in the range $X^{1/6+\varepsilon}\le H\le X^{1-\varepsilon}$.
More generally, Walsh \cite{Wa26} recently proved an asymptotic formula for the shifted convolution sum of the divisor functions $\tau_k$ and $\tau_l$, for any fixed positive integers $k$ and $l$ and fixed nonzero shifts. However, in our setting, the shifts $kp$ can grow with $p$, which leads to a different problem.

As we have seen, $M=N=\sqrt{p}$ is a critical threshold for the fourth moment $\fS_{U, V}(M, N)$. It would be interesting to investigate whether our methods can be extended to obtain an asymptotic formula for the sixth moment $\fS_{U, V, W}(M, N ,L)$ in the range $M\asymp N\asymp L\asymp\sqrt{p}$.

\appendix

\section{Construction of auxiliary smooth functions}\label{sec:smooth functions appendix}
Define a non-negative function
\begin{align*}
\xi(x)=\begin{cases}
e^{-1/x},\ \ &x>0,\\
0,&x\leqslant0.\end{cases}
\end{align*}
This allows us to construct various smooth functions with prescribed supports. 
\begin{itemize}
\item For $x\in\bR$, put
\begin{align*}
\phi_1(x)=\frac{\xi(x-1/2)}{\xi(x-1/2)+\xi(1-x)}.
\end{align*}
One can check that $\phi_1$ is smooth and $\phi_1(x)\in[0,1]$ for all $x\in\bR$. Also, $\phi_1(x)=0$ for $x\leqslant 1/2,$ and $\phi_1(x)=1$ for $x\geqslant1.$

\item For $x\in\bR$, put
\begin{align*}
\phi_2(x)=\frac{\xi((x-1/2)(5/2-x))}{\xi((x-1/2)(5/2-x))+\xi((x-1)(x-2))}.
\end{align*}
Clearly, $\phi_2$ is smooth and $\phi_2(x)\in[0,1]$ for all $x\in\bR$. Furthermore, $\phi_2$ is identically 1 in $[1,2]$ and vanishes in $]-\infty,1/2]\cup[5/2,+\infty[$.

\item Let $N_1\geqslant N_2>1.$
For $x\in\bR$, put
\begin{align*}
\Phi(x)=\phi_2\Big(\frac{x}{2N_1}+\frac{3}{2}\Big)\phi_1\Big(\frac{x}{N_2}\Big).
\end{align*}
Clearly, $\Phi$ is smooth and $\Phi(x)\in[0,1]$ for all $x\in\bR$. Note that $\Phi$ is identically 1 in $[N_2,N_1]$ and vanishes in $]-\infty,N_2/2]\cup[2N_1,+\infty[$. Furthermore, the derivative satisfies
\begin{align*}
\Phi^{(j)}\ll N_2^{-j}
\end{align*}
for all $j\geqslant 0,$ with an implied constant depending only on $j.$
\end{itemize}

\section{Integral coefficients}\label{section: integral}
Throughout this appendix, we present all integrals that appear in this paper. We use
\begin{align*}
q=\frac{MN}{p},\qquad r=\frac{N}{M}, \qquad \sigma_{-1}(k)=\sum_{d\mid k}\frac{1}{d}.
\end{align*}
All integrals depending on $q$ are written with a superscript $*$. The symbol $\flat$ indicates that the integral is truncated by $xy<q^{-1}$. Since $U, V$ have compact supports, the domain of integration of each variable in the integrals can be viewed as $\bR$.
\subsection{Untruncated coefficients}
\begin{align*}
&c_1(U,V)=\frac{1}{\zeta(2)}\iiint U(x)U(xz)V(y)V(yz)\ud x\ud y\ud z.\\
&c_{21}'(U,V;r)=\frac{1}{\zeta(2)}\Bigg(r^2\sum_{n\ge1}\iint U(rx)U(ry)V(nx)V(ny)\ud x\ud y\\
&\quad \quad\quad \quad\quad\quad \  -r\sum_{n\ge1}\frac{1}{n}\iiint\ind_{[0,r/n]}(w)U(xw)U(yw)V(x)V(y)\ud x\ud y\ud w\\
& \quad \quad\quad \quad\quad\quad \ +r^3\sum_{n\ge1}\int_1^\infty\{u\}\iint V(nx)V(ny)\Big(xU'(urx)U(ury)+yU(urx)U'(ury)\Big)\ud x\ud y\ud u\Bigg).\\
&c_{21}(V, V)=c_{21}'(V, V; 1).\\
&c_{22}(U,V)=\Bigg(2\gamma-\frac{\zeta'(2)}{\zeta(2)}\Bigg)c_1(U,V).\\
&c_{23}(U,V)=\frac{1}{\zeta(2)}\iiint U(x)U(xz)V(y)V(yz)\log y\ud x\ud y\ud z.\\
&c_2'(U,V;r)=c_{21}(U,V)+r^{-1}c_{21}'(U,V;r)+c_{22}(U,V).\\
&c_2(U,V;r)=c_2'(U,V;r)+c_{23}(U,V).\\
&c_3(U,V)=\big|\widehat U(0)\widehat V(0)\big|^2.
\end{align*}

\subsection{Truncated coefficients}
\begin{align*}
&c_1^*(U,V;q)=\frac{1}{\zeta(2)}\iiint_{xyz>q^{-1}}U(z)U(xz)V(y)V(xy)\ud x\ud y\ud z.\\
&c_{24}^*(U,V;q)=\frac{1}{\zeta(2)}\iiint_{xyz>q^{-1}}U(z)U(xz)V(y)V(xy)\log(xyz)\ud x\ud y\ud z.\\
&c_{25}^*(U,V;q)=\frac{1}{\zeta(2)}\iiint_{xyz>q^{-1}}U(z)U(xz)V(y)V(xy)\log z\ud x\ud y\ud z.\\
&c_3^*(U,V;q)=\iiiint_{xy>zw,\,xy>q^{-1}}U(x)V(y)U(z)V(w)\ud x\ud y\ud z\ud w.\\
&c_3^{\flat}(U,V;q)=2\iiiint_{zw<xy<q^{-1}}U(x)V(y)U(z)V(w)\ud x\ud y\ud z\ud w.\\
&2c_3^*(U,V;q)+c_3^{\flat}(U,V;q)=c_3(U,V).
\end{align*}

\subsection{The coefficients $c_4^*,c_5^*,c_6,c_6^*,c_7^*$}
\begin{align*}
&c_4^*(U,V;q)=\frac{1}{\zeta(2)}\iiint_{xyz>q^{-1}}U(z)U(xz)V(y)\int_0^{\infty}\frac{V(xy)e^{-h}-(1+h)^{-1}V(\frac{xy}{1+h})}{h}\ud h\ud x\ud y\ud z.\\
&\zeta(2)c_5^*(U,V;q)=\int_0^\infty\mathcal A(x)\Phi_q(x)\ud x\\
&\quad\quad\quad\quad\quad\quad\quad\quad\quad +\frac{1}{2}\int_0^\infty\Big(\log x+\gamma+\log(2\pi)\Big)\Phi_q(x)\ud x-\zeta(2)\int_0^\infty x\Phi_q(x)\ud x+\frac{1}{24}\Phi_q(0).\\
&c_6(U,V)=\frac{1}{\zeta(2)}\iiint U(z)U(xz)V(y)\int_{-\infty}^{\infty}\frac{V(xy+h)-V(xy)\ind_{|h|<1}}{2|h|}\ud h\ud x\ud y\ud z.\\
&c_6^*(U,V;q)=\frac{1}{\zeta(2)}\iiint_{xyz>q^{-1}}U(z)U(xz)V(y)\int_0^{\infty}\frac{V(xy-h)-V(xy)\ind_{0<h<1}}h\ud h\ud x\ud y\ud z.\\
&c_7^*(U,V;q)=\frac{1}{4\pi^2}\iiiint_{xy>q^{-1},\,zw\ge xy}\frac{U(x)V(y)U'(z)V'(w)}{xy}\ud x\ud y\ud z\ud w.
\end{align*}
Here, for $t>0$, the multiplicative convolution is defined by
\begin{align*}
&W_{U, V}(t)=\int_0^\infty U(z)V(t/z)\frac{\ud z}{z},\\
&W(t)=W_{V, V}(t),
\end{align*}
and is extended by zero for $t\le0$. And
\begin{align*}
\Phi_q(x)=\frac{1}{q}\int_{\max\{1/q,x/q\}}^\infty W_{U, V}(t)W_{U, V}'\Big(t-\frac{x}{q}\Big)\ud t,
\end{align*}
\begin{align*}
\mathcal A(x)=\sum_{1\le k<x}\sigma_{-1}(k).
\end{align*}

\subsection{Composite coefficients}
\begin{align}
&c_2^{\dagger}(U,V;q)=-\log(2\pi)c_1^*(U,V;q)-c_{24}^*(U,V;q)+c_4^*(U,V;q)+2c_5^*(U,V;q).\notag\\
&\widetilde c_1(U,V;q,N)=c_1(U,V)-\frac{\log q}{\log N}c_1^*(U,V;q).\notag\\
&\widetilde c_2(U,V;r,q)=c_2(U,V;r)+c_2^{\dagger}(U,V;q).\label{eq:c2 in main thm}\\
&\overline c_2(U,V;r)=-\Big(\gamma+\log(2\pi)\Big)c_1(U,V)+c_2'(U,V;r)-c_6(V,U).\notag\\
&\alpha(U,V;q)=c_3^{\flat}(U,V;q).\notag\\
&\beta(U,V;q)=2c_7^*(U,V;q).\notag\\
&\mathcal P^*(U,V;r,q,N)=c_1(U,V)\log N-c_1^*(U,V;q)\log q+\widetilde c_2(U,V;r,q).\notag
\end{align}

\section{Special functions}\label{section:appendix special functions}
Bessel functions were originally introduced to solve a differential equation of second order:
\begin{align}\label{eq:Bessel equation}
    \frac{\ud^2 J_v}{\ud z^2}+\frac{1}{z}\frac{\ud J_v}{\ud z}+\Big(1-\frac{v^2}{z^2}\Big)J_v=0.
\end{align}
The Bessel function of the first kind of order $v$ is defined by
\begin{align}\label{eq:definition of j-bessel}
J_v(z)=\sum_{k\ge 0}\frac{(-1)^k}{k!\Gamma(v+k+1)}\Big(\frac{z}{2}\Big)^{2k+v}
\end{align}
for $\vert\arg z\vert<\pi$ and $v\in \bC$. 
We need the recurrence relation of $J$-Bessel functions, which can be found in \cite[(9.1.27)]{AS72}.
\begin{align*} 
\frac{\partial}{\partial z}J_v(z)=\frac{1}{2}\Big(J_{v-1}(z)-J_{v+1}(z)\Big).
\end{align*}
For real $v>0$ and $x>0$, Landau's bounds \cite[Section 3]{La00} give,
\begin{align*}
    J_v(x)\ll \vert x\vert^{-1/3},
\end{align*}
uniformly in $v$, and
\begin{align*}
J_v(x)\ll \vert v\vert^{-1/3},
\end{align*}
uniformly in $x$.

For $v\notin \bZ$, the modified Bessel function of the second kind is given by
\begin{align*}
    K_v(z)=\frac{\pi}{2}(\sin \pi v)^{-1}(I_{-v}(z)-I_v(z)),
\end{align*}
for $\vert\arg z\vert<\pi$, where
\begin{align*}
    I_v(z)=\sum_{k\ge 0}\frac{1}{k!\Gamma(k+1+v)}\Big(\frac{z}{2}\Big)^{2k+v},
\end{align*}
is the modified Bessel function of the first kind. For an integer $v$, the formula is understood as the limit as the order approaches $v$.

\begin{lemma}\label{lm:appendix convergence 1}
    Let
    \begin{align*}
        \mathscr{L}_r:=-\frac{1}{r}\frac{\ud }{\ud r}\Big(r\frac{\ud }{\ud r}\Big).
    \end{align*}
    Then for any $r, \rho>0$, we have
    \begin{align*}
        \mathscr{L}_r J_0(\rho r)=\rho^2J_0(\rho r).
    \end{align*}
\end{lemma}
\begin{proof}
    Taking $v=0$ and $z=\rho r$ in \eqref{eq:Bessel equation}, we obtain
    \begin{align*}
         \mathscr{L}_r J_0(\rho r)=-\rho^2J_0''(\rho r)-\frac{\rho}{r}J_0'(\rho r)=\rho^2J_0(\rho r).
    \end{align*}
    This proves the lemma.
\end{proof}

\begin{lemma}\label{lm:appendix convergence 2}
    Let $f\in \cC_c^{\infty}({\bR})$ and $h\in \cC^{\infty}(\bR)$ be even functions. Then
    \begin{align*}
        \int_{0}^{\infty}rf(r)\mathscr{L}_rh(r)\ud r=\int_{0}^{\infty}r(\mathscr{L}_rf)(r)h(r)\ud r.
    \end{align*}
\end{lemma}
\begin{proof}
    Integrating by parts twice, we have
    \begin{align*}
        \int_{0}^{\infty}rf(r)\mathscr{L}_rh(r)\ud r=&-\int_0^{\infty}f(r)(rh'(r))'\ud r\\
        =&-[rf(r)h'(r)]_0^{\infty}+\int_0^{\infty}rf'(r)h'(r)\ud r\\
        =&-[r(f(r)h'(r)-f'(r)h(r))]_0^{\infty}-\int_0^{\infty}(rf'(r))'h(r)\ud r.
    \end{align*}
The boundary term at infinity vanishes because $f$ is compactly supported. At the origin, since both $f$ and $h$ are even functions, we have $f'(0)=h'(0)=0$. Thus the boundary term at $0$ also vanishes. This proves the lemma.
\end{proof}

\begin{proposition}\label{prop:appendix decay of A}
For $\Phi\in \cC_c^{\infty}([0,\infty))$ and $\xi>0$, we define the Hankel transform of $\Phi$ by
    \begin{align*}
        \widecheck{\Phi}(\xi)=\int_0^{\infty}\Phi(x)J_0(4\pi\sqrt{\xi x})\ud x.
    \end{align*}
    Then for any integer $j\ge 0$, we have
    \begin{align*}
        \widecheck{\Phi}(\xi)\ll_{\Phi,j} (1+\xi)^{-j}.
    \end{align*}
    Moreover, the Mellin transform $\widetilde{\check{\Phi}}(s)$ is holomorphic in $\Re s>0$.
\end{proposition}
\begin{proof}
Put $f(r)=\Phi(r^2)$, $\rho=4\pi\sqrt{\xi}$. Then $f$ is a smooth and even function with compact support on $\bR$, and 
\[\widecheck{\Phi}(\xi)=2\int_0^{\infty}r f(r)J_0(\rho r)\ud r.\]
Applying Lemmas \ref{lm:appendix convergence 1} and \ref{lm:appendix convergence 2} repeatedly, we obtain, for any integer $j\ge 0$ and $\xi\ge 1$,
\[\widecheck{\Phi}(\xi)\ll 2\rho^{-2j}\int_0^{\infty}r|(\mathscr{L}_r^jf)(r)|\ud r\ll \xi^{-j}.\]
For $0<\xi\le 1$, the bound $|J_0(x)|\le 1$ gives $\widecheck{\Phi}(\xi)\ll 1$. Combining the two ranges proves the bound for all $\xi>0$.

Finally, since $(x\Phi(x))'$ also belongs to $\cC_c^{\infty}([0,\infty))$, this implies that $(\xi\frac{\ud }{\ud \xi})^j\widecheck{\Phi}(\xi)$ is bounded near zero and decays faster than any polynomials as $\xi\to\infty$. Hence, applying integration by parts repeatedly, we see the Mellin transform $\widetilde{\check{\Phi}}(s)$ is holomorphic in $\Re s>0$. 
\end{proof}

Applying Proposition \ref{prop:appendix decay of A} with $\Phi=\Phi_q$, which is defined by \eqref{eq:Phi_q(x)}, we obtain for any integer $j\ge 0$,
\begin{align*}
    \widecheck{\Phi}_q(mn)\ll (mn)^{-j}.
\end{align*}
Consequently, the series
\begin{align*}
    \sum_{k\ge 1}\sigma_{-1}(k)\widecheck{\Phi}_q(k)
\end{align*}
converges absolutely, and the Mellin inversion for $\widecheck{\Phi}_q$ is valid on $\Re s=3/2$.

\section{An integral transform formula}
\begin{lemma}\label{lm:fourier of lnx}Let $\varphi$ be a Schwartz function. Then we have
\begin{align*}
\int_{-\infty}^{\infty}\log\vert x\vert\hat{\varphi}(x)\ud x=-(\gamma+\log(2\pi))\varphi(0)-\int_{\vert x\vert\le 1}\frac{\varphi(x)-\varphi(0)}{2\vert x\vert}\ud x-\int_{\vert x\vert\ge 1}\frac{\varphi(x)}{2\vert x\vert}\ud x,
\end{align*}
where $\gamma$ is Euler's constant.
\end{lemma}
\begin{proof}By the definition of the Fourier transform, we have
\begin{align*}
&\int_{-\infty}^{\infty}\log\vert x\vert\hat{\varphi}(x)\ud x\\
=&2\int_0^{\infty}\log x\ud x\int_{-\infty}^{\infty}\varphi(k)\cos(2\pi kx)\ud k\\
=&2\int_0^{\infty}\log x\ud x\int_{-\infty}^{\infty}\varphi(0)\mathbf{1}_{[-1, 1]}(k)\cos(2\pi kx)\ud k\\
&+2\int_0^{\infty}\log x\ud x\int_{-\infty}^{\infty}\Big(\varphi(k)-\varphi(0)\mathbf{1}_{[-1, 1]}(k)\Big)\cos(2\pi kx)\ud k.
\end{align*}
The first integral on the RHS equals
\begin{align}\label{eq:appendix 3 1}
\frac{2\varphi(0)}{\pi}\int_0^{\infty}\log x\sin(2\pi x)\frac{\ud x}{x}=\frac{2\varphi(0)}{\pi}\int_0^{\infty}(\log t-\log 2\pi)\sin t\frac{\ud t}{t}=-(\gamma+\log 2\pi)\varphi(0),
\end{align}
by 
\[\int_0^{\infty}\frac{\log x\sin x}{x}\ud x=-\frac{\gamma\pi}{2}, \quad \int_0^{\infty }\frac{\sin x}{x}\ud x=\frac{\pi }{2}.\]
Both identities follow from the Mellin transform formula \cite[(3.721.1), (4.421.1)]{GR07}
\[\int_0^{\infty}x^{s-1}\sin x \ud x=\Gamma(s)\sin\frac{\pi s}{2}. \]
As for the second integral, we can calculate by using Fubini's theorem and the dominated convergence theorem as follows:
\begin{align}
&2 \underset{L\to\infty}{\lim}\int_{-\infty}^{\infty}\varphi(k)-\varphi(0)\mathbf{1}_{[-1, 1]}(k)\ud k\int_0^{L}\log x\cos(2\pi kx)\ud x\notag\\
=&2 \underset{L\to\infty}{\lim}\int_{-\infty}^{\infty}\frac{\varphi(k)-\varphi(0)\mathbf{1}_{[-1, 1]}(k)}{2\pi k}\ud k\Big(\log L\sin(2\pi kL)-\int_0^L\frac{\sin(2\pi kx)}{x}\ud x\Big)\notag\\
=&-\int_{-\infty}^{\infty}\frac{\varphi(k)-\varphi(0)\mathbf{1}_{[-1, 1]}}{2\vert k\vert}\ud k.\label{eq:appendix 3 2}
\end{align}
Combining (\ref{eq:appendix 3 1}) and (\ref{eq:appendix 3 2}), we complete the proof.
\end{proof}

\section{Errors when removing the smooth weights}
Throughout this section, we let $0<\Delta\le1/10$, $V\in\mathcal{F}_3(Q)$ and
\begin{align*} 
\LD:=\log\frac{2}{\Delta}. 
\end{align*}
We define the error between the smooth function and the indicator function by
\begin{align*} 
\epsV(t):=\one(t)-V(t). \end{align*}
Then $e_V$ is supported in $(0,\Delta)\cup(1-\Delta,1)$, $0\le\epsV\le1$ and $\lVert\epsV\rVert_1\ll\Delta$. We call $(0,\dd)$ the lower range and $(1-\dd, 1)$ the upper range.

\subsection{Preliminary lemmas}
We first estimate the moments of errors arising when the smooth weight $V$ is replaced by $\mathbf1_{(0,1)}$ in the integral representations of coefficients.
\begin{lemma}\label{lm:moment of error}
For any fixed integer $m\ge0$ and $V\in\mathcal{F}_3(Q)$, we have
\begin{align*} 
\int_0^1 e_V(t)\Big(1+\log\frac{1}{t}\Big)^m\,dt\ll\Delta\LD^m. 
\end{align*}
\end{lemma}

\begin{proof}
Due to the support of $e_V$,
\begin{align*} \int_0^1 e_V(t)\Big(1+\log\frac{1}{t}\Big)^m\,dt\le\int_0^\Delta\Big(1+\log\frac{1}{t}\Big)^m\,dt+\int_{1-\Delta}^1\Big(1+\log\frac{1}{t}\Big)^m\,dt. \end{align*}
For the first integral, putting $t=\Delta u$ and using $(a+b)^m\ll a^m+b^m$, we get
\begin{align*}\int_0^\Delta\Big(1+\log\frac{1}{t}\Big)^m \ud t=\Delta\int_0^1\Big(1+\log\frac{1}{\Delta}+\log\frac{1}{u}\Big)^m\ud u\ll\Delta\Big(1+\log\frac{1}{\Delta}\Big)^m+\Delta\int_0^1\Big(\log\frac{1}{u}\Big)^m\ud u\ll\Delta L_\Delta^m,
\end{align*}
since $\int_0^1(\log(1/u))^mdu=m!$. For the second integral, when $1-\Delta<t<1$, one has $1+\log(1/t)\ll1$, and therefore
\begin{align*}
\int_{1-\Delta}^1\Big(1+\log\frac{1}{t}\Big)^m\ud t\ll\Delta.
\end{align*}
Thus the lemma follows.
\end{proof}

The following inequality allows us to bound the difference between two products by a sum of simpler terms.
\begin{lemma}\label{lm:telescoping}
If $0\le f_j\le g_j\le1$ for $1\le j\le m$, then
\begin{align*} 0\le\prod_{j=1}^m g_j-\prod_{j=1}^m f_j\le\sum_{j=1}^m\Big(g_j-f_j\Big)\prod_{k\ne j}g_k. \end{align*}
\end{lemma}

\begin{proof}
Let $P_j:=\prod_{k\le j}f_k\prod_{k>j}g_k$ for $0\le j\le m$. Then
\begin{align*}
P_0&=\prod_{j=1}^m g_j,\qquad P_m=\prod_{j=1}^m f_j.
\end{align*}
Hence,
\begin{align*}
\prod_{j=1}^m g_j-\prod_{j=1}^m f_j=\sum_{j=1}^m(P_{j-1}-P_j)=\sum_{j=1}^m(g_j-f_j)\prod_{k<j}f_k\prod_{k>j}g_k.
\end{align*}
Since $0\le f_k\le g_k\le1$, we have
\begin{align*}
0\le\prod_{j=1}^m g_j-\prod_{j=1}^m f_j\le\sum_{j=1}^m(g_j-f_j)\prod_{k\ne j}g_k.
\end{align*}
This completes the proof.
\end{proof}

\subsection{Error estimates for $c_{21}$}\label{sec:appendix c21}
For $V\in\mathcal{F}_3(Q)$, define
\begin{align*} 
a_{n,V}:=\int_0^\infty V(x)V(nx)\ud x. 
\end{align*}
For $r>0$, define
\begin{align*} 
B_V(r):=\int_0^\infty V(t)V(rt)\ud t. 
\end{align*}
The sharp cut-off counterparts are $a_n^\sharp=1/n$ and $B_0(r)=1/\max(1,r)$.

\begin{lemma}\label{lm:remove c21 lemma 1}
\begin{align*} 
\sum_{n\ge1}\Big|a^2_{n,V}-\frac{1}{n^2}\Big|\ll\Delta\LD. 
\end{align*}
\end{lemma}

\begin{proof}
Note that $0\le V\le\one$ and $0\le a_{n,V}\le1/n$ for all $n\ge1$. Hence, by Lemma \ref{lm:telescoping}, we have
\begin{align*} 
\frac{1}{n}-a_{n,V}=&\int_0^{1/n}\Big(1-V(x)V(nx)\Big)\ud x\\
&\le\int_0^{1/n}e_V(x)\ud x+\int_0^{1/n}e_V(nx)\ud x\\
&\le\int_0^{1/n}e_V(x)\ud x+\frac{\lVert e_V\rVert_1}{n}.
\end{align*}
Since
\begin{align*} 
\frac{1}{n^2}-a^2_{n,V}\le\frac{2}{n}\Big(\frac{1}{n}-a_{n,V}\Big),
\end{align*}
we have
\begin{align*}
    \sum_{n\ge1}\Big|a^2_{n,V}-\frac{1}{n^2}\Big|&\ll\sum_{n\ge1}\frac{1}{n}\int_0^{1/n}e_V(x)\ud x+\sum_{n\ge 1}\frac{\Vert e_V\Vert_1}{n^2}\\
    &\ll\int_0^1e_V(x)\Big(1+\log\frac{1}{x}\Big)\ud x\\
    &\ll\Delta\LD,
\end{align*}
where, in the last step, we apply Lemma \ref{lm:moment of error} with $m=1$. Thus the lemma follows.
\end{proof}

Applying the same argument as in the proof of Lemma \ref{lm:remove c21 lemma 1}, one can also prove the following lemma.

\begin{lemma}\label{lm:remove c21 lemma 2}
We have
\begin{align*} 
\sum_{n\ge1}\frac{1}{n}\int_0^{1/n}|B_V(w)^2-1|\ud w\ll\Delta\LD^2. 
\end{align*}
\end{lemma}

\begin{lemma}\label{lm:F.5}
Uniformly for $0<r_0\le1$, we have
\begin{align*} 
\int_{r_0}^\infty|(B_V^2)'(r)-(B_0^2)'(r)|\ud r\ll\min\Big(1,\frac{\Delta}{r_0}\Big)+\Delta.
\end{align*}
\end{lemma}

\begin{proof}
The lemma follows from the following two estimates,
\begin{align} 
&\int_{r_0}^1|(B_V^2)'(r)-(B_0^2)'(r)|\ud r\ll\min\Big(1,\frac{\Delta}{r_0}\Big),\label{eq:difference H H0 1}\\
&\int_{1}^\infty|(B_V^2)'(r)-(B_0^2)'(r)|\ud r\ll\Delta.\label{eq:difference H H0 2}
\end{align}

To prove \eqref{eq:difference H H0 1}, we note that for $0<r\le\dd/2$, the support conditions on $V$ give $B_V(r)=B_V'(r)=0$. Thus we can restrict $\dd/2<r\le 1$.
By definition, we have $V\le\one$, $0\le B_V(r)\le1$,
\begin{align*}
B_V'(r)=\int_0^\infty tV(t)V'(rt)\ud t. 
\end{align*}
The derivative $V'$ is supported in the lower range $(\Delta/2,\Delta)$ and the upper range $(1-\Delta,1-\Delta/2)$. For the lower range, $V'(rt)\ne0$ implies $\Delta/2r<t<\Delta/r$. 
Since the $t$-interval has length $O(\Delta/r)$ and $\lVert V'\rVert_\infty\ll\Delta^{-1}$, we have in this range
\begin{align} 
\int_{\dd/2<rt<\dd}tV(t)V'(rt)\ud t\ll\frac{\Delta}{r^2}. \label{eq:lower range B_v'}
\end{align}
For the upper range, we have $rt\asymp1$. Since $t<1$ can occur only when $r>1-\Delta$, we have $r\asymp1$. The corresponding $t$-interval has length $O(\Delta)$ with $t\asymp1$, and $|V'(rt)|\ll\Delta^{-1}$, so
\begin{align} 
\int_{1-\dd<rt<1-\dd/2}tV(t)V'(rt)\ud t\ll 1.\label{eq:upper range B_v'}
\end{align}
Consequently,
\begin{align*} 
\int_{r_0}^1|B_V'(r)|\ud r\ll\min\Big(1,\frac{\Delta}{r_0}\Big).
\end{align*}
Since $(B_V^2)'(r)=2B_V'(r)B_V(r)$ and $0\le B_V\le1$, one has $|(B_V^2)'|\le2|B_V'|$. When $r\in(0,1)$, $B_0^2(r)=1$ and $(B_0^2)'(r)=0$. Hence,
\begin{align*} 
\int_{r_0}^1|(B_V^2)'(r)-(B_0^2)'(r)|\ud r\ll\min\Big(1,\frac{\Delta}{r_0}\Big),
\end{align*}
which proves \eqref{eq:difference H H0 1}.

For \eqref{eq:difference H H0 2}, we first note that $B_V(r)=B_V(r^{-1})r^{-1}$. Letting $s=r^{-1}$, we obtain $(B_V^2)'(r)=-2r^{-3}B_V(s)^2-r^{-4}(B_V^2)'(s)$. Since $(B_0^2)'(r)=-2r^{-3}$ for $r>1$, it follows that
\begin{align*} 
\int_1^\infty|(B_V^2)'(r)-(B_0^2)'(r)|\ud r\ll\int_0^1s|1-B_V(s)^2|\ud s+\int_0^1s^2|(B_V^2)'(s)|\ud s. 
\end{align*}
For the first integral on the RHS above, when $0<s<1$, we have
\begin{align*} 
1-B_V^2(s)\ll\Vert e_V\Vert_1+\frac{1}{s}\int_0^s e_V(t)\ud t.
\end{align*}
Multiplying by $s$ and integrating, we have
\begin{align*}
\int_0^1s(1-B_V(s)^2)\ud s\ll\Vert e_V\Vert_1+\int_0^1\int_0^s e_V(t)\ud t\ud s\ll\Delta.
\end{align*}
On the other hand, \eqref{eq:lower range B_v'} and \eqref{eq:upper range B_v'} also imply
\begin{align*} 
\int_0^1s^2|(B_V^2)'(s)|\ud s\ll\int_{\Delta/2}^1s^2\frac{\Delta}{s^2}\ud s+\int_{1-\Delta}^1s^2\ud s\ll\Delta. 
\end{align*}
Therefore $\int_0^1s^2|(B_V^2)'(s)|\ud s\ll\Delta$, which proves \eqref{eq:difference H H0 2}.
\end{proof}

\begin{corollary}\label{lm:remove c21 lemma 3}
Define
\begin{align*} 
A_{n,V}(u):=\int_0^\infty V(nx)V(ux)\ud x. 
\end{align*}
Then
\begin{align*} 
\sum_{n\ge1}\int_1^\infty\Big|\frac{\ud}{\ud u}A_{n,V}^2(u)-\frac{\ud}{\ud u}\frac{1}{\max(n,u)^2}\Big|\ud u\ll\Delta\LD.
\end{align*}
\end{corollary}

\begin{proof}
Since $ A_{n,V}(u)=B_V(u/n)/n$, we have
\begin{align*} 
\int_1^\infty\Big|\cdots\Big|\ud u=\frac{1}{n^2}\int_{1/n}^\infty|(B_V^2)'(r)-(B_0^2)'(r)|\ud r\ll\frac{1}{n^2}\min\Big(1,\Delta n\Big)+\frac{\Delta}{n^2}. 
\end{align*}
The corollary follows after summing $n\le\Delta^{-1}$ and $n>\Delta^{-1}$ separately.
\end{proof}

\subsection{Estimates for the multiplicative convolution integral}
We emphasize that Lemmas \ref{lm:auxiliary weight W}--\ref{lm:auxiliary weight Y Mellin transform} require only $U,V\in\mathcal{F}_1(Q)$, rather than the stronger assumption $V\in \mathcal{F}_3(Q)$. For $t>0$, define
\begin{align*}
Y_{U,V}(a):= \iint_{\bR^2} U(x)V(y)W_{U,V}(xy-a)\ud x\ud y,
\end{align*}
where $W_{U, V}$ is the function defined by \eqref{eq:W convolution}. And we also let $W=W_{V, V}$. The sharp cut-off counterpart of $W(t)$ is $W_0(t):=(-\log t)\one(t)$, as mentioned in \eqref{eq:W_0 convolution}.
We also define 
\[E=W-W_0,\]
and for $0<t<1$,
\begin{align}\label{eq:H_0 def in appendix}
H_0(t):=\int_0^tW_0(s)\ud s=t\Big(1+\log\frac{1}{t}\Big). 
\end{align}

\begin{lemma}\label{lm:auxiliary weight W}
For any integer $j\ge 1$,
\begin{align*}
W_{U,V}^{(j)}(t) &\ll_j Q^jt^{-j/2}.
\end{align*}
\end{lemma}

\begin{proof}
Splitting the integral at $z=\sqrt{t}$ and changing $z=t/y$, one can see that
\begin{align*}
W_{U,V}(t) &= \int_{\sqrt t}^\infty \Big(U(x)V(t/x)+V(x)U(t/x)\Big)\frac{\ud x}{x}.
\end{align*}
By Leibniz's rule, for any integer $j\ge 1$, we have
\begin{align*}
W_{U,V}^{(j)}(t) &= \int_{\sqrt t}^\infty \Big(U(x)V^{(j)}(t/x)+V(x)U^{(j)}(t/x)\Big)\frac{\ud x}{x^{j+1}}\\
&\ \ \ \ + \sum_{\substack{k,\ell\ge 0,\ k+\ell\le j-1}} c_{j,k,\ell}t^{(k+\ell)/2-j}U^{(k)}(\sqrt t)V^{(\ell)}(\sqrt t),
\end{align*}
for some constant $c_{j,k,l}$. The integral above is bounded by
\begin{align*}
\ll Q^j\int_{\sqrt t}^\infty \frac{\ud x}{x^{j+1}} &\ll_j Q^jt^{-j/2}.
\end{align*}
Each term in the summation satisfies $Q\sqrt t\ge 1$ whenever $U^{(k)}$ and $V^{(l)}$ are nonzero, and is therefore bounded by
\begin{align*}
\ll Q^{k+\ell}t^{(k+\ell)/2-j} &= \frac{Q^jt^{-j/2}}{(Q\sqrt t)^{j-k-\ell}} \le Q^jt^{-j/2}.
\end{align*}
This proves the lemma.
\end{proof}

\begin{lemma}\label{lm:auxiliary weight Y derivatives}
For any integer $j\ge 1$ and $a>0$, 
\begin{align*}
Y_{U,V}^{(j)}(a) &\ll_j Q^ja^{-j/2}.
\end{align*}
\end{lemma}

\begin{proof}
Changing $b=xy-a$ in the $y$-integral, we obtain
\begin{align*}
Y_{U,V}(a) &= \int_0^\infty W_{U,V}(b)\Big(\int_0^\infty U(x)V\Big(\frac{b+a}{x}\Big)\frac{\ud x}{x}\Big)\ud b = \int_0^\infty W_{U,V}(b)W_{U,V}(b+a)\ud b.
\end{align*}
For $a>0$, by Lemma \ref{lm:auxiliary weight W}, we have
\begin{align*}
|Y_{U,V}^{(j)}(a)| &\le \int_0^\infty |W_{U,V}(b)W_{U,V}^{(j)}(b+a)|\ud b \ll_j Q^ja^{-j/2}\|W_{U,V}\|_1 \ll_j Q^ja^{-j/2}
\end{align*}
as claimed.
\end{proof}

\begin{lemma}
For any $A>2$, $A\notin\bZ$ and $J>2A$, $J\in\bZ$, we have
\begin{align}\label{eq:Y Mellin decay}
\widetilde Y_{U,V}(-A+i\tau) &\ll_{A,J} Q^{J}(1+|\tau|)^{-J}.
\end{align}
\end{lemma}

\begin{proof}

For \eqref{eq:Y Mellin decay}, repeated integration by parts when $\Re r>0$ gives
\begin{align}\label{eq:Y integration by parts}
\widetilde Y_{U,V}(r) &= \frac{(-1)^J}{r(r+1)\cdots(r+J-1)}\int_0^\infty Y_{U,V}^{(J)}(a)a^{r+J-1}\ud a.
\end{align}
The integral on the right is holomorphic for $\Re r>-J$. Thus \eqref{eq:Y integration by parts} gives the meromorphic continuation of $\widetilde{Y}_{U, V}$, with at most simple poles at negative integers.
Let $A>2$ with $A\notin\bZ$. For any integer $J>2A$, by Lemma \ref{lm:auxiliary weight Y derivatives}, we have
\begin{align*}
\widetilde Y_{U,V}(-A+i\tau)&\ll(1+|\tau|)^{-J}\int_0^\infty |Y_{U,V}^{(J)}(a)|a^{-A+J-1}\ud a \\
&\ll_J Q^J(1+|\tau|)^{-J}\int_0^{O(1)}a^{J/2-A-1}\ud a \ll_{A,J} Q^J(1+|\tau|)^{-J}.
\end{align*}
This proves \eqref{eq:Y Mellin decay}.
\end{proof}

We also give an explicit representation for $\widetilde{Y}_{U, V}$ which is relative to $c_5^*(U, V; q)$.
\begin{lemma}\label{lm:auxiliary weight Y Mellin transform}
The Mellin transform of $Y_{U, V}$ is
\begin{align}\label{eq:Y Mellin representation}
\widetilde Y_{U,V}(r) &= \frac{1}{2\pi i}\int_{(-10)}\widetilde U(v)\widetilde V(v)\frac{\Gamma(r)\Gamma(1-v)}{\Gamma(1-v+r)}\Big(\iint_{\bR^2} U(x)V(y)(xy)^{r-v}\ud x\ud y\Big)\ud v,
\end{align}
which extends meromorphically to $\mathbf{C}$. 
\end{lemma}
\begin{proof}
    Using Lemma \ref{lm:Mellin} (iii) to $W_{U, V}(t)$ and interchanging the order of integrals, we obtain
\begin{align*}
\widetilde Y_{U,V}(r) &= \frac{1}{2\pi i}\int_{(-10)}\widetilde U(v)\widetilde V(v)\Big(\iint U(x)V(y)\Big(\int_0^{xy}(xy-a)^{-v}a^{r-1}\ud a\Big)\ud x\ud y\Big)\ud v.
\end{align*}
Using the Mellin transform identity corresponding to (\ref{eq:1-x}), we find that
\begin{align*}
\int_0^{xy}(xy-a)^{-v}a^{r-1}\ud a &= (xy)^{r-v}\int_0^1(1-u)^{-v}u^{r-1}\ud u = (xy)^{r-v}\frac{\Gamma(r)\Gamma(1-v)}{\Gamma(1-v+r)},
\end{align*}
since $\Re r>0$ and $\Re v=-10<1$. This proves \eqref{eq:Y Mellin representation}. The right-hand side of \eqref{eq:Y Mellin representation} also continues meromorphically in $r$, by using the Stirling's formula and rapid decay of the Mellin transforms.
\end{proof}

Recall that 
\[W(t)=\int_0^\infty V(z)V(t/z)\frac{\ud z}{z} \quad\text{and} \quad W_0(t)=(-\log t)\mathbf{1}_{(0,1)}(t),\]
and
\[E(t)=W(t)-W_0(t).\]
Now we prove several bounds for $E$ and $E'$.

\begin{lemma}\label{lm:E(t) bound}
Uniformly for $0<a\le1$,
\begin{enumerate}[label=\textnormal{(\roman*)}]
\item For $t\ge \Delta$, $\vert E(t)\vert\ll \Delta$. For any fixed $C>1$, $\Delta/C\le t<\Delta$, $\vert E(t)\vert\ll 1$.
    \item  For $0<t<1$, $|E'(t)|\ll t^{-1}$.
\item For every fixed integer $m\ge0$,
\begin{align*} 
\int_0^1|E(t)|\Big(1+\log\frac{1}{t}\Big)^m\ud t\ll\Delta\LD^m.
\end{align*}
\item 
\begin{align*} 
|E(a)|H_0(a)+W_0(a)\int_0^a|E(u)|\ud u\ll\Delta\LD. 
\end{align*}
\item 
\begin{align*} 
\int_a^1|E'(x)|H_0(x)\ud x\ll\Delta\LD. 
\end{align*}
\item 
\begin{align*} 
W_0(a)\int_0^a|E(u)|\Big(1+\log\frac{a}{a-u}\Big)\ud u\ll\Delta\LD. 
\end{align*}
\item 
\begin{align*} 
a\Big(1+\log\frac{1}{a}\Big)\int_a^1|E'(x)|\ud x\ll\Delta\LD. 
\end{align*}
\end{enumerate}
\end{lemma}

\begin{proof}

For (i), we first note that
\begin{align}
0\le W_0(t)-W(t)\le B(t):=2\int_t^1\frac{\epsV(u)}{u}\ud u.
\label{eq:conv pointwise}
\end{align}
If $t\ge\Delta$, then the integral contributes only when $u\in [1-\Delta, 1]$. Hence $E(t)\ll\Delta$. If $\Delta/C\le t<\Delta$, we have another contribution which is at most
\begin{align*}
    \ll \int_t^{\Delta}\frac{1}{r}\ud r=\log\frac{\Delta}{t}\ll 1.
\end{align*}

For (ii), we have
 \begin{align*}
  |E'(t)|\ll |W'(t)|+t^{-1}\ll\frac{1}{t}\int_0^\infty V(t/y)|V'(y)|\ud y+t^{-1}\ll t^{-1}.
\end{align*}

For (iii), by \eqref{eq:conv pointwise}, we have
\begin{align*} 
\int_0^1|E(t)|\Big(1+\log\frac{1}{t}\Big)^m\ud t\le\int_0^1B(t)\Big(1+\log\frac{1}{t}\Big)^m\ud t\ll\int_0^1\frac{\epsV(u)}{u}\Big(\int_0^u\Big(1+\log\frac{1}{t}\Big)^m\ud t\Big)\ud u\ll\Delta\LD^m,
\end{align*}
by using Lemma \ref{lm:moment of error}.

For (iv),  we first consider $\Delta\le a\le 1$. Using (i), we have $|E(a)|\ll\Delta$, while $H_0(a)\le1$. Also (iii) with $m=0$ gives $\int_0^a|E(u)|\ud u\ll\Delta$, and $W_0(a)\le\LD$. Thus both terms are $O(\Delta\LD)$. Now we assume $0<u<a<\Delta$. Again by \eqref{eq:conv pointwise}, we have $|E(u)|\ll1+\log\Delta/u$. Hence,
\begin{align*} 
\int_0^a|E(u)|\ud u\ll a\Big(1+\log\frac{\Delta}{a}\Big).
\end{align*}
Since $H_0(a)=a(1+\log(1/a))$, we have $|E(a)|H_0(a)\ll\Delta\LD$. Similarly, $W_0(a)\int_0^a|E(u)|\ud u\ll\Delta\LD$.
This proves (iv).

For (v), using (ii), we have
\begin{align*}
    \int_a^1\vert E'(x)\vert H_0(x)\ud x&\ll\mathbf{1}_{a<\dd}\int_a^\Delta |E'(x)|H_0(x)\ud x+\int_{(1-\Delta)^2}^1|E'(x)|H_0(x)\ud x\\
    &\ll\int_0^\Delta\Big(1+\log\frac{1}{x}\Big)\ud x+\Delta\\
    &\ll\Delta\LD.
\end{align*}

For (vi), we put
\begin{align*}
I(a):=\int_0^a |E(u)|\Big(1+\log\frac{a}{a-u}\Big)\ud u.
\end{align*}
Suppose that $0<a<\Delta$. By $|E(u)|\ll 1+\log(\Delta/u)\ (0<u<a)$, we have
$I(a)\ll a(1+\log(\Delta/a))$. Since $W_0(a)=\log(1/a)$, we have $W_0(a)I(a)\ll a\log(1/a)(1+\log\Delta/a)\ll\Delta L_\Delta.$ Now suppose $\Delta\leq a<2\Delta$. it's similar to get $I(a)\ll\Delta$, while $W_0(a)\ll L_\Delta$. Thus $W_0(a)I(a)\ll\Delta L_\Delta$. Finally, suppose $a\ge2\Delta$. Splitting the integral at $u=\Delta$ and using $\log(a/(a-u))\ll u/a$ for $0<u\leq\Delta$, and $|E(u)|\ll\Delta$ for $\Delta\leq u<a$, one has $I(a)\ll\Delta$. And since $a\geq2\Delta$ implies $W_0(a)=\log(1/a)\ll L_\Delta$, we obtain
$W_0(a)I(a)\ll\Delta L_\Delta.$ This proves (vi).

For (vii), when $a\ge\Delta$, due to the support of $E'$, we have $\int_a^1|E'(x)|\ud x\ll\Delta$.
Thus $a(1+\log(1/a))\int_a^1|E'|\ll\Delta$. When $a<\Delta$, the derivative bound (ii) gives $\int_a^1|E'(x)|\ud x\ll1+\log(\Delta/a)$ and thus we obtain (vii).
\end{proof}

\subsection{Error estimates for $c_5^*$}\label{section:appendix error c5}
Define
\begin{align} 
&A(x):=\sum_{n< x}\sigma_{-1}(n),\notag\\
&R(x):=A(x)-\zeta(2) x+\frac{1}{2}\log x.\label{eq:R(x) error def}
\end{align}
The classical estimate gives, as $x\to\infty$,
\begin{align*} 
A(x)=\zeta(2)x-\frac{1}{2}\log x+O((\log x)^{2/3}).
\end{align*}
See \cite[(3.54)]{Wa63}, \cite[p.12]{Bo10}.
For $0<x<1$, $A(x)=0$. Thus,
\begin{align*}
|R(x)|\ll1+\log\frac{1}{x}. 
\end{align*}
For $q\ge1$, recall that $W(x)=W_{V, V}(x)$ and $W_0(x)$ are defined in \eqref{eq:W convolution} and \eqref{eq:W_0 convolution}, respectively. $\Phi_{q}(x)$, $\Phi_{q}(x)$ and $C_{W_0}(h)$ are defined in \eqref{eq:Phi_q(x)}, \eqref{eq:Phi_q,0} and \eqref{eq:def of Cw_0}. For $h\ge 0$, we now define
\begin{align}
    C_W(h):=\int_{1/q}^{\infty}W(t)W(t-h)\ud t,\label{eq:def of Cw}
\end{align}
and
\begin{align}
    D_C(h):=C_W(h)-C_{W_0}(h). \label{eq:def of D_C}
\end{align}
Both $W$ and $W_0$ are extended by zero outside $(0,1)$. We also recall that
\[E(t)=W(t)-W_0(t), \quad H_0(t)=\int_0^tW_0(u)\ud u.\]

\begin{lemma}
For every $q\ge1$ and $h>0$ with $h\neq q^{-1}$,
\begin{align}\label{eq:relation c5 in appendix}
q\Phi_{q,W}(qh)=-C_W'(h),
\end{align}
and
\begin{align}\label{eq:relation Phi and D_C}
q\Big(\Phi_{q,W}(qh)-\Phi_{q,0}(qh)\Big)=-D_C'(h).
\end{align}
Moreover,
\begin{align}
\zeta(2)c_5^*(V,V;q)=\int_0^\infty R(x)\Phi_{q}(x)\ud x+\frac{\gamma+\log(2\pi)}{2}\int_0^{\infty}\Phi_q(x)\ud x+\frac{1}{24}\Phi_{q}(0).\label{eq:c5 remainder}
\end{align}
\end{lemma}

\begin{proof}
In fact,
\eqref{eq:relation c5 in appendix} follows by differentiating (\ref{eq:def of Cw}) with respect to $h$. And \eqref{eq:relation Phi and D_C} follows from \eqref{eq:def of D_C} and \eqref{eq:relation c5 in appendix}. Finally, \eqref{eq:c5 remainder} follows from (\ref{eq:R(x) error def}) and Proposition \ref{prop:J bessel}.
\end{proof}

\begin{lemma}
Uniformly for $q\ge 1$, we have
\begin{align}
&\int_0^\infty|\Phi_{q,W}(x)-\Phi_{q,0}(x)|\ud x\ll\Delta L_\Delta,\label{eq:dc weighted}\\
&\int_0^1\Big(1+\log\frac{1}{x}\Big)|\Phi_{q,W}(x)-\Phi_{q,0}(x)|\ud x\ll\Delta L_\Delta.\label{eq:dc variation}
\end{align}
\end{lemma}

\begin{proof}
Let $a=1/q$. By \eqref{eq:def of D_C} and \eqref{eq:relation Phi and D_C}, it suffices to show that
\begin{align*}
\int_0^\infty|D_C'(h)|\ud h\ll \Delta\LD, \quad \int_0^a\Big(1+\log\frac{a}{h}\Big)|D_C'(h)|\ud h\ll\Delta L_\Delta.
\end{align*}
We prove the first one, and the second one can be obtained similarly. Changing variables $t=u+h$ in \eqref{eq:def of Cw}, we obtain 
    \begin{align*}
 C_W(h)=\int_{(a-h)_+}^\infty W(u+h)W(u)\ud u,
\qquad (a-h)_+:=\max(a-h,0).
\end{align*}
An easy calculation shows that
\begin{align*}
 C_W'(h)=\mathbf{1}_{0<h<a}W(a)W(a-h)
+\int_{(a-h)_+}^\infty W'(u+h)W(u)\ud u,
\end{align*}
and 
\begin{align}\label{eq:D'(h)}
D'_C(h)=&\mathbf{1}_{0<h<a}\big[E(a)W(a-h)+W_0(a)E(a-h)\big]\notag\\
&+\int_{(a-h)_+}^\infty
\big[E'(u+h)W(u)+W_0'(u+h)E(u)\big]\ud u.
\end{align}
We estimate the integrals of the four terms in (\ref{eq:D'(h)}). The two boundary terms contribute at most
\begin{align*}
    |E(a)|H_0(a)+W_0(a)\int_0^a|E(u)|\ud u\ll\dd\LD,
\end{align*} 
by Lemma \ref{lm:E(t) bound} (iv). For the third term, changing variables $x=u+h$ and interchanging the order of integration gives
\begin{align*}
\int_0^\infty\int_{(a-h)_+}^\infty|E'(u+h)|W(u)\ud u\ud h=\int_a^1|E'(x)|\int_0^xW(u)\ud u\ud x\le\int_a^1|E'(x)|H_0(x)\ud x.
\end{align*}
This is $O(\dd\LD)$ by Lemma \ref{lm:E(t) bound} (v).
Finally, the contribution from the fourth term can be handled similarly, and we finish the proof.
\end{proof}

\subsection{Error estimates for $c_6$}
For $s>0$, we define
\begin{align*}
K_V(s):=\int_0^\infty\frac{V(s-r)-V(s)\one(r)}{r}\ud r,
\end{align*}
and the sharp cutoff kernel
\begin{align} \label{eq:sharp cutoff of Kv}
K(s):=\int_0^\infty\frac{\one(s-r)-\one(s)\one(r)}{r}\ud r.
\end{align}
An easy calculation shows that for $s>0$, $s\neq1$,
\begin{align}
K(s)=\log s,\qquad 0<s<1,\label{eq:K low}
\end{align}
and
\begin{align}
K(s)=\log\frac{s}{s-1},\qquad s>1.\label{eq:K high}
\end{align}
For $0<a\le1$, define
\begin{align}\label{eq:appendix G_a(s)}
G_a(s)=\int_s^{\infty}\Big(\min(1,x^{-1})-\frac{a}{s}\Big)_+\frac{\ud x}{x}, \ s>0,
\end{align}
where $u_+:=\max\{u,0\}$.

\begin{lemma}
Let $0<a\le 1$ and $L_a=\log(1/a)$. Then $G_a(s)=0$ for $0<s\le a$.
For $a<s<1$, we have
\begin{align}
G_a(s)=1+\log\frac{1}{s}-\frac{a}{s}(1+L_a).\label{eq:Ga middle}
\end{align}
For $s\ge 1$, we have
\begin{align}
G_a(s)=\frac{1-a(1+L_a)}{s}.\label{eq:Ga upper}
\end{align}
\end{lemma}

\begin{proof}
If $0<s\le a$, then $a/s\ge 1$, so the integrand in \eqref{eq:appendix G_a(s)} vanishes.
Now we suppose $a<s<1$ to get
\begin{align*} 
G_a(s)=\Big(1-\frac{a}{s}\Big)\int_s^1\frac{\ud x}{x}+\int_1^{s/a}\Big(\frac{1}{x}-\frac {a}{s}\Big)\frac{\ud x}{x}=1+\log\frac{1}{s}-\frac{a}{s}\Big(1+\log\frac{1}{a}\Big). 
\end{align*}
If $s\ge1$, only the second integral above remains and thus
\begin{align*} 
G_a(s)=\int_s^{s/a}\Big(\frac{1}{x}-\frac{a}{s}\Big)\frac{\ud x}{x}=\frac{1-a(1+\log(1/a))}{s}. 
\end{align*}
Thus the lemma follows.
\end{proof}

Let $G_0(s)$ be a majorant satisfying $0\le G_a(s)\le G_0(s)$, which is defined by 
\begin{align} \label{eq:majorant G_0}
G_0(s)=\begin{cases}
    1+\log(1/s), &0<s<1,\\
    1/s,& s\ge1. 
\end{cases}
\end{align}

\begin{lemma}
Let
\begin{align*}
E_K(s):=K_V(s)-K(s)=-\int_0^\infty\frac{e_V(s-r)-e_V(s)\mathbf 1_{(0,1)}(r)}{r}\ud r.
\end{align*}
Then, 
\begin{align}
\int_0^\infty G_0(s)|E_K(s)|\ud s\ll\Delta\LD^2.\label{eq:E_K weighted}
\end{align}
\end{lemma}

\begin{proof}
We first show that, for any $r>0$,
\begin{align}
\int_{\bR}|e_V(u-r)-e_V(u)|\ud u\ll\min(r,\Delta).\label{eq:translation estimate}
\end{align}
Since $e_V=\mathbf 1_{(0,1)}-V$, by the triangle inequality, we have
\begin{align}\label{eq:translation estimate proof}
\int_{\bR}|e_V(u-r)-e_V(u)|\ud u\le\int_{\bR}|V(u-r)-V(u)|\ud u+\int_{\bR}|\mathbf 1_{(0,1)}(u-r)-\mathbf 1_{(0,1)}(u)|\ud u.
\end{align}
Since $V(u-r)-V(u)=-\int_{u-r}^uV'(v)\ud v$, we get
\begin{align*}
\int_{\bR}|V(u-r)-V(u)|\ud u\le r\int_{\bR}|V'(v)|\ud v\ll r.
\end{align*}
Moreover, the second term on the RHS of \eqref{eq:translation estimate proof} is $O(r)$ by the definition of $\one$. Hence,
\begin{align*}
\int_{\bR}|e_V(u-r)-e_V(u)|\ud u\ll r.
\end{align*}
On the other hand,
\begin{align*}
\int_{\bR}|e_V(u-r)-e_V(u)|\ud u\le 2\Vert e_V\Vert_1\ll\Delta.
\end{align*}
Combining the two estimates, we have
\begin{align*}
\int_{\bR}|e_V(u-r)-e_V(u)|\ud u\ll\min(r,\Delta).
\end{align*}

Now, to prove \eqref{eq:E_K weighted}, it suffices to prove
\begin{align}
&\int_0^1\Big(1+\log\frac{1}{s}\Big)|E_K(s)|\ud s\ll\Delta\LD^2,\label{eq:weighted E_K proof 1}\\
&\int_1^\infty\frac{|E_K(s)|}{s}\ud s\ll\Delta L_\Delta^2\label{eq:weighted E_K proof 2}.
\end{align}
For \eqref{eq:weighted E_K proof 1}, we first bound $E_K(s)$ in three different ranges. Suppose that $0<s<2\Delta$. For $0<r<s$, both $s-r$ and $s$ lie in $(0,1)$. Thus
$|e_V(s-r)-e_V(s)|=|V(s-r)-V(s)|\ll r/\Delta$.
For $s<r<1$, one has $e_V(s-r)=0$ and $|e_V(s)|\le 1$. Therefore,
\begin{align*}
|E_K(s)|\ll\int_0^s\frac{1}{\Delta}\ud r+\int_s^1\frac{\ud r}{r}\ll1+\log\frac{1}{s}.
\end{align*}
It follows that
\begin{align*}\int_0^{2\Delta}\Big(1+\log\frac{1}{s}\Big)|E_K(s)|\ud s\ll\int_0^{2\Delta}\Big(1+\log\frac{1}{s}\Big)^2\ud s\ll\Delta L_\Delta^2.
\end{align*}
Next suppose that $2\Delta<s<1-2\Delta$. In this case $e_V(s)=0$, and $e_V(s-r)\neq 0$ only when $0<s-r<\Delta$. Thus we obtain
\begin{align*}
E_K(s)=-\int_0^\Delta\frac{e_V(u)}{s-u}\ud u\ll\frac{1}{s}\int_0^\Delta e_V(u)\ud u\ll\frac{\Delta}{s}.
\end{align*}
Since $s>2\Delta$, it follows that
\begin{align*}
\int_{2\Delta}^{1-2\Delta}\Big(1+\log\frac{1}{s}\Big)|E_K(s)|\ud s\ll\Delta\int_{2\Delta}^1\frac{1+\log(1/s)}{s}\ud s\ll\Delta L_\Delta^2.
\end{align*}
Finally, suppose that $1-2\Delta<s<1$. Since $1+\log(1/s)\ll1$, using \eqref{eq:translation estimate}, we get
\begin{align*}
\int_{1-2\Delta}^1|E_K(s)|\ud s\le\int_0^1\frac{1}{r}\int_{1-2\Delta}^1|e_V(s-r)-e_V(s)|\ud s\ud r\le\int_0^1\frac{1}{r}\int_{\bR}|e_V(u-r)-e_V(u)|\ud u\ud r\ll\Delta L_\Delta.\end{align*}
Combining the three ranges, we obtain \eqref{eq:weighted E_K proof 1}.

It remains to consider \eqref{eq:weighted E_K proof 2}. Since $e_V(s)=0$, we have
\begin{align*}
E_K(s)=-\int_0^1\frac{e_V(u)}{s-u}\ud u,
\end{align*}
and 
\begin{align*}
\int_1^\infty\frac{|E_K(s)|}{s}\ud s\leq\int_0^1e_V(u)\Big(\int_1^\infty\frac{\ud s}{s(s-u)}\Big)\ud u=\int_0^1e_V(u)\frac{-\log(1-u)}{u}\ud u.
\end{align*}
Essentially, $\operatorname{supp}e_V\subset(0,\Delta)\cup(1-\Delta,1)$. The contribution from $0<u<\Delta$ is $O(\Delta)$, since $-\log(1-u)/u\ll1$.
For $1-\Delta<u<1$, one has
$-\log(1-u)/u\ll1+\log 1/(1-u)$, thus
\begin{align*}
\int_{1-\Delta}^1e_V(u)\frac{-\log(1-u)}{u}\ud u\ll\int_0^\Delta\Big(1+\log\frac{1}{v}\Big)\ud v\ll\Delta L_\Delta.
\end{align*}
Thus we get \eqref{eq:weighted E_K proof 2}, and the lemma follows.
\end{proof}

\begin{lemma}\label{lm:cutoff three product}
Define
\begin{align*} \mathcal E_1(x,y,z):=e_V(z)\one(xz)\one(y). \end{align*}
\begin{align*} \mathcal E_2(x,y,z):=\one(z)e_V(xz)\one(y). \end{align*}
\begin{align*} \mathcal E_3(x,y,z):=\one(z)\one(xz)e_V(y). \end{align*}
Then for $i=1,2,3$, we have
\begin{align*} 
\iiint_{(0,\infty)^3}\mathcal E_i(x, y, z)|K(xy)|\ud x\ud y\ud z\ll\Delta\LD^2.
\end{align*}
\end{lemma}

\begin{proof}
For $\mathcal E_1$, we put $s=xy$ and then integrate over $x$ to get
\begin{align*} 
\int_0^1e_V(z)B(z)\ud z,\qquad B(z):=\int_0^{1/z}|K(s)|\log\frac{1}{zs}\ud s.
\end{align*}
Using \eqref{eq:K low} when $0<s<1$ and \eqref{eq:K high} when $s>1$, one can show that $B(z)\ll1+\log^2(1/z)$. Finally, using Lemma \ref{lm:moment of error} with $m=2$, we get the desired bound.

For $\mathcal E_2$, we put $u=xz$ and $s=xy$. After integrating over $x$, one obtains
\begin{align*}
\int_0^1e_V(u)J(u)\ud u,\qquad J(u):=\int_0^\infty\frac{|K(s)|}{\max(u,s)}\ud s. 
\end{align*}
Using \eqref{eq:K low} and \eqref{eq:K high}, we have
\begin{align*} 
J(u)=\frac{1}{u}\int_0^u(-\log s)\ud s+\int_u^1\frac{-\log s}{s}\ud s+\int_1^\infty\frac{1}{s}\log\frac{s}{s-1}\ud s=1+\log\frac{1}{u}+\frac{1}{2}\log^2\frac{1}{u}+\zeta(2). \end{align*}
Using Lemma \ref{lm:moment of error} with $m=2$, we get the integral is $O(\Delta\LD^2)$. The term involving $\mathcal E_3$ can be estimated similarly.
\end{proof}

\subsection{An explicit formula and estimates for $c_7^*$}
In this section, we still use the notation $W$ and $W_0$ defined by \eqref{eq:W convolution} and \eqref{eq:W_0 convolution}.

\begin{lemma}\label{lm:deweight K}
For any $q\ge1$,
\begin{align}\label{eq:K deweighting} 
W(q^{-1})=W_0(q^{-1})+O(\min\{\log q,\log^+(q\Delta)+\Delta\}).
\end{align}
\end{lemma}

\begin{proof}
Define
\begin{align*}K_0(q):=\int_0^\infty V(t)V\Big(\frac{1}{qt}\Big)\frac{\ud t}{t}.\end{align*}
\begin{align*}K_1(q):=\int_0^\infty V(t)\one\Big(\frac{1}{qt}\Big)\frac{\ud t}{t}.\end{align*}
\begin{align*}K_2(q):=\int_0^\infty \one(t)\one\Big(\frac{1}{qt}\Big)\frac{\ud t}{t}.\end{align*}
Thus $K_0(q)=W(q^{-1})$ and $K_2(q)=W_0(q^{-1})=\log q$ by Lemma \ref{lm:sharp integral}. Moreover,
\begin{align} 
&K_2(q)-K_1(q)=\int_{q^{-1}}^1(1-V(t))\frac{\ud t}{t},\label{eq:outer removal}\\
&K_1(q)-K_0(q)\le\int_{q^{-1}}^1\Big(1-V\Big(\frac{1}{qt}\Big)\Big)\frac{\ud t}{t}=\int_{q^{-1}}^1(1-V(u))\frac{\ud u}{u}.\label{eq:inner removal}
\end{align}
Combining \eqref{eq:outer removal} and \eqref{eq:inner removal}, we find
\begin{align*}
W_0(q^{-1})-W(q^{-1})&\ll\int_{q^{-1}}^1(1-V(t))\frac{\ud t}{t}\notag\\
&\le\Big[\int_{q^{-1}}^{\Delta}\frac{\ud t}{t}\Big]_++\int_{1-\Delta}^1\frac{\ud t}{t}\\
&\ll\log^+(q\Delta)+\Delta\notag.
\end{align*}
Combining this estimate with  $0\le W_0(q^{-1})-W(q^{-1})\le \log q$, we prove \eqref{eq:K deweighting}.
\end{proof}

\begin{lemma}\label{lm:transition}
For $\Delta^{-1}\le q\le\Delta^{-2}$, we have
\begin{align}\label{eq:KV transition} 
W(q^{-1})=\log\frac{1}{q\Delta^2}+O(1).
\end{align}
For $\Delta^{-2}\le q\le4\Delta^{-2}$, we have
\begin{align}\label{eq:KV terminal bound} 
0\le W(q^{-1})\le\log\frac{4}{q\Delta^2}.
\end{align}
\end{lemma}

\begin{proof}
Assume first that $\dd^{-1}\le q\le\dd^{-2}$. Let $W_{\Delta}=\mathbf{1}_{[\Delta, 1]}$ and
\begin{align}\label{eq:KDelta evaluation} 
K_\Delta(q):=\int_0^\infty W_\Delta(t)W_\Delta\Big(\frac{1}{qt}\Big)\frac{\ud t}{t}=\int_\Delta^{1/(q\Delta)}\frac{\ud t}{t}=\log\frac{1}{q\Delta^2}.
\end{align}
Since $0\le V,W_\Delta\le1$,
\begin{align*}
\big|W(q^{-1})-K_\Delta(q)\big|\le\int_0^\infty\big|V(t)-W_\Delta(t)\big|\frac{\ud t}{t}+\int_0^\infty\Big|V\Big(\frac{1}{qt}\Big)-W_\Delta\Big(\frac{1}{qt}\Big)\Big|\frac{\ud t}{t}.
\end{align*}
By changing $u=1/(qt)$, the second integral equals the first.  Since $V$ and $W_\Delta$ can differ only on $[\Delta/2,\Delta]$ and $[1-\Delta,1]$, we have
\begin{align*}
|W(q^{-1})-K_\Delta(q)|&\le2\int_0^\infty\big|V(t)-W_\Delta(t)\big|\frac{\ud t}{t}\ll\int_{\Delta/2}^{\Delta}\frac{\ud t}{t}+\int_{1-\Delta}^1\frac{\ud t}{t}\ll1.
\end{align*}
Combining this with \eqref{eq:KDelta evaluation}, we get \eqref{eq:KV transition}.

Now suppose that $\Delta^{-2}\le q\le4\Delta^{-2}$.  If the integrand in \eqref{eq:KV definition} is nonzero, then we have $\dd/2<t<2/(q\dd)$. Hence,
\begin{align*}
W(q^{-1})\le\int_{\Delta/2}^{2/(q\Delta)}\frac{\ud t}{t}=\log\frac{4}{q\Delta^2}.
\end{align*}
This proves \eqref{eq:KV terminal bound}.
\end{proof}

\bibliographystyle{plainnat}

\end{document}